\documentclass[12pt]{article}
\usepackage{amssymb}
\usepackage[mathscr]{eucal}
\usepackage{amsthm,amsmath,anysize}
\def\a{\alpha}
\def\b{\beta}
\def\l{\lambda}
\def\g{\gamma}
\def\0{\bar{0}}
\def\1{\bar{1}}
\def\e{\epsilon}
\def\d{\delta}
\def\g{\mathfrak{g}}

\def\t{\underline t}

\def\g{{\mathfrak g}}

\newtheorem{lemma}{Lemma}[section]
\newtheorem{theorem}[lemma]{Theorem}

\newtheorem{proposition}[lemma]{Proposition}
\newtheorem{definition}[lemma]{Definition}
\newtheorem{corollary}[lemma]{Corollary}

\hoffset \voffset \oddsidemargin=60pt \evensidemargin=45pt
\title{ Simple modules for the generalized Jacobson-Witt Superalgebras}
\author{Chaowen Zhang
\\ School of
Mathematics,\\ China University
 of Mining and Technology,\\ Xuzhou, 221116, Jiang Su, P. R. China}

\date{ }

\begin{document}
\maketitle
\begin{abstract}In this paper the generalized Jacobson-Witt superalgebras $W(m+n, \t)$ is defined slightly different from those defined in the literature. Then the derivation algebra of $W(m+n, \t)$ under the assumption $m\geq 2$ and $n\geq 2$ is determined. Using this result a minimal $p$-envelope $\bar W$ (the restricted hull) of $W(m+n, \t)$ is determined. Then all the restricted simple modules for $\bar W$ are constructed and classified.
\end{abstract}

\par

\section{Introduction}
Let $\mathbb F$ be an algebraically closed field of characteristic $p>3$. In this paper, we first define the generalized Jacobson-Witt superalgebra  $W(m+n, \t)$ over $\mathbb F$. Then we determine all simple modules of the restricted hull $\bar W$ of $W(m+n, \t)$. The Lie superalgebra $W(m+n, \t)$ defined here  is slightly different  from the Lie superalgebra of Witt type defined in \cite{lz}. \par
The paper is organized as follows. In Section 2, we define the simple Lie superalgebras $W(m+n, \t)$. The definition we give here follows the similar idea as that used in \cite[Section 4.2]{sf}. Namely, we first define   the divided power superalgebra $A(m+n, \t)$, using which we then define the Lie superalgebra $W(m+n, \t)$.  In Section 3, we first determine the derivation algebra of $W(m+n, \t)$ under the assumption $m\geq 2$ and $n\geq 2$, using which we then determine $\bar W$.\par

In Section 4, we define the de Rham complex and the reduced de Rham complex for $W(m+n, \t)$. In Section 5, using the reduced de Rham  complex,  we construct the simple modules for the Lie superalgebra $\bar W$ with atypical weights. In Section 6, first we determine  restricted simple modules for $\bar W$ with typical weights, then we classify all restricted simple modules for $\bar W$.
 \section{Generalized Jacobson-Witt superalgebras}

In this section we define the simple Lie superalgebra $W(m+n,\underline t)$, which will also be realized as  a subalgebra of a derivation algebra. \par
\subsection{Preliminaries}
Let $V=V_{\0}\oplus V_{\1}$ be a $\mathbb Z_2$-graded vector space. An element $v\in V$ is {\sl homogeneous} if $x\in V_{\0}\cup V_{\1}$. We denote the parity of a homogeneous element $x$ by $\bar x$. The algebra $\text{End}_{\mathbb F}(V)$ consisting of the $\mathbb F$-linear transformations of $V$ becomes an associative superalgera with
$$\text{End}_{\mathbb F}(V)_{\bar i}=\{f\in \text{End}_{\mathbb F}(V)| f(V_{\bar j})\subseteq V_{\bar i+\bar j}, \bar j\in \mathbb Z_2\}, \  \bar i\in \mathbb Z_2.$$ On the vector superspace $\text{End}_{\mathbb F}(V)=\text{End}_{\mathbb F}(V)_{\0}\oplus \text{End}_{\mathbb F}(V)_{\1}$ we define the new multiplication $[ , ]$ by
$$[f, g]=: f\circ g-(-1)^{\bar f\bar g}g\circ f,\ \ f, g\in \text{End}_{\mathbb F}(V).$$ The resulting Lie superalgebra is called the general linear Lie superalgebra and denoted by $\text{gl}(V)$. In particular, if $\text{dim} V_{\0}=m$ and $\text{dim} (V_{\1})=n$, then we denote $\text{gl}(V)$ also by $\text{gl}_{m|n}$.\par
Let $L=L_{\0}\oplus L_{\1}$ be a Lie superalgebra over $\mathbb F$ with $\text{char}. \mathbb F=p>3$. $L$ is called a restricted Lie superalgebra if $L_{\0}$ is a restricted Lie algebra and $L_{\1}$ a restricted $L_{\0}$-module under the adjoint action (\cite[1.10]{bmz}). The $p$-mapping is denoted by $[p]$.\par
Example 1. For any $\mathbb F$-superspace $V=V_{\0}\oplus V_{\1}$, it is easy see that $\text{gl}(V)$ is a restricted Lie superalgebra with the $p$-mapping $$x^{[p]}=:x^p, \ x\in \text{gl}(V)_{\0}.$$\par
Example 2.
 Let $\mathcal A=\mathcal A_{\0}\oplus \mathcal A_{\1}$ be a $\mathbb F$-superalgebra. Let $D\in \text{gl}(\mathcal A)_{\0}\cup \text{gl}(\mathcal A)_{\1}$ such that $$D(xy)=(Dx)y+(-1)^{\bar D\bar x}x (Dy),\ x, y\in \mathcal A_{\0}\cup \mathcal A_{\1}.$$ Then $D$ is called a derivation of $\mathcal A$ (\cite{s}).\par
  For $\bar i\in \mathbb Z_2$, let $\text{Der}(\mathcal A)_{\bar i}$ denote the set of all derivations of $\mathcal A$ contained in $\text{gl}(\mathcal A)_{\bar i}$.  Set $$\text{Der}(\mathcal A)=\text{Der}(\mathcal A)_{\0}\oplus \text{Der}(\mathcal A)_{\1}.$$ Then $\text{Der}(\mathcal A)$, referred to as the derivation algebra of $\mathcal A$, is a subalgebra of the Lie superalgebra $\text{gl}(\mathcal A)$.  Since $D^p\in \text{Der}(\mathcal A)$ for each $D\in \text{Der}(\mathcal A)_{\0}$, the Lie superalgebra  $\text{Der}(\mathcal A)$ is a restricted subalgebra of the Lie superalgebra $\text{gl}(\mathcal A)$.\par
Let $L=L_{\0}\oplus L_{\1}$ be a restricted Lie superalgebra and let $U(L)$ be the enveloping superalgebra of $L$.
Let $I_0$ be the $\mathbb Z_2$ -graded two-sided ideal of $U(L)$ generated by elements $x^p-x^{[p]}, x\in L_{\0}$. Then the reduced enveloping superalgebra $u(L)$ of $L$ is defined to be $U(L)/I_0$. Let $e_1,\dots, e_m$ and $f_1, \dots, f_n$ be ordered bases of $L_{\0}$ and $L_{\1}$ respectively. Then $u(L)$ has the following basis (\cite[Theorem 3.2.5]{bmz}):
$$f_1^{b_1}\cdots f_n^{b_n}e_1^{a_1}\cdots e_m^{a_m}, 0\leq a_i\leq p-1; b_j=0\ \text{or}\ 1.
$$
Throughout the paper, a module $M$ of a Lie superalgebra $L=L_{\0}\oplus L_{\1}$ will always be a $\mathbb Z_2$-graded vector space
$M=M_{\0}\oplus M_{\1}$ such that $x\cdot m\in M_{\bar i+\bar j}$ if $x\in L_{\bar i}$ and $m\in M_{\bar j}$, $\bar i, \bar j\in \mathbb Z_2$. A homomorphism $f$ between two modules or two Lie superalgebras is called even if $\bar f=\0$.\par
In the following, let $\mathbf N$ denote the set of all nonnegative integers,  and for each $n\in \mathbf N$, let $\mathbf N^n$ be the set of all $n$-tuples $a=(a_1,a_2,\dots, a_n)$ with $a_i\in \mathbf N$. For each $a\in \mathbf N^n$, set $|a|=:\sum_{i=1}^n a_i$. For $a, b\in \mathbf N^n$, we write $a\leq b$ if $a_i\leq b_i$ for all $i$, and we write $a<b$ if $a\leq b$ and $a\neq b$. In particular, we denote by $\e_i$ the $n$-tuple $(0, \dots, \underset{(i)}{1}, \dots, 0)$.\par
Let $a\in \mathbf N^n$. For each $1\leq i\leq n$, we denote by $a\leq i$(resp. $a<i$) the $n$-tuple $(a_1, \dots, a_i,0,\dots,0)$(resp. $(a_1,\dots, a_{i-1},0,\dots, 0)$) in $\mathbf N^n$. Similarly we define the $n$-tuples $a\geq i$ and $a>i$.
\par
Remark: Define a homomorphism from the additive abelian group $\mathbb Z\oplus \mathbb Z_2$ to the multiplicative group $\{-1, 1\}\subseteq \mathbb F$, sending each element $r+\bar s$ to $(-1)^r(-1)^{\bar s}$, $r\in \mathbb Z, \bar s\in\mathbb Z_2$, under which the image of each $r+\bar s\in \mathbb Z\oplus \mathbb Z_2$ is denoted by $(-1)^{r+\bar s}$ throughout the paper.
\subsection{The superalgebra $U_R(L)^*$}

Let $L=L_{\0}\oplus L_{\1}$ be a Lie superalgebra and let $U(L)$ be the enveloping superalgebra of $L$. By \cite[3.2.9]{bmz}, the superalgebra $U(L)$ is a Hopf superalgebra with the unique (even) homomorphism $\Delta$: $U(L)\longrightarrow U(L)\otimes U(L)$ such that $\Delta (x)=x\otimes 1+1\otimes x$, for all $x\in L$,  and $\Delta (1)=1\otimes 1$.\par

Let $e_1, e_2,\dots, e_n$ be odd elements in $L$. For each $n$-tuple $a\in \mathbf N^n$ with  $a\leq \underline 1=:(1,1,\dots, 1)$, let $e^a$ denote the ordered product $e_1^{a_1}e_2^{a_2}\cdots e_n^{a_n}\in U(L)$.  For any $a, b\in \mathbf N^n$ with $a\leq \underline 1$ and  $b\leq \underline 1$,  let $(a,b)$ be the cardinality of the set $$\{(i, j)| i>j\ \text{and}\ a_i=b_j=1\}.$$ By convention, we let $(a, b)=0$ if $a=b=0$.
\begin{lemma} For any $a\in\mathbf N^n$ with $a\leq \underline 1$, we have $$\Delta (e^a)=\sum _{b\leq a}(-1)^{(b,\ a-b)}e^b\otimes e^{a-b}.$$
\end{lemma}
\begin{proof}
We proceed with induction on $|a|$.  The case $|a|=0$ is obvious.\par
Assume the lemma for the case $|a|<k$ for some $k\geq 1$. Now let $|a|=k$. Assume $i$ is the maximal such that $a_i=1$. Then $e^a=e^{a-\e_i} e_i$.  Since $\Delta$ is a homomorphism of algebras, using induction hypothesis we have $$
\begin{aligned}
 \Delta (e^a)&=\Delta (e^{a-\e_i})\Delta (e_i)&\\
 &=(\sum_{a'\leq a-\e_i}(-1)^{(a',\ a-\e_i-a')}e^{a'}\otimes e^{a-\e_i-a'})(e_i\otimes 1+1\otimes e_i)&\\
 &=\sum_{a'\leq a-\e_i}(-1)^{(a', a-\e_i-a')+|a-\e_i-a'|}e^{a'}e_i\otimes e^{a-\e_i-a'}\\
 &+\sum_{a'\leq a-\e_i}(-1)^{(a', a-\e_i-a')}e^{a'}\otimes e^{a-\e_i-a'}e_i.&
 \end{aligned} $$
 In the first summation, let $b=a'+\e_i$. Then we have $a-\e_i-a'=a-b$ and additionally
 $$
 \begin{aligned}
 (b,a-b)&=(a'+\e_i, a-\e_i-a')\\
 &=(a', a-\e_i-a')+(\e_i, a-\e_i-a')\\
 &=(a', a-\e_i-a')+|a-\e_i-a'|.\\
 \end{aligned}
  $$
  Thus, the first summation equals $$\sum_{b\leq a,\ b_i=1}(-1)^{(b, a-b)}e^b\otimes e^{a-b}.$$
  In the second summation, the inequality $a'\leq a-\e_i$ implies $a'_i=0$ and hence $(a', a-\e_i-a')=(a', a-a')$.
  Let $b=a'$. Then the second summation equals $$\sum_{b\leq a,\ b_i=0}(-1)^{(b, a-b)}e^b\otimes e^{a-b}.$$  It follows that
   $\Delta (e^a)=\sum_{b\leq a}(-1)^{(b, a-b)}e^b\otimes e^{a-b}$, as required.
\end{proof}

For each $a\in \mathbf N^{m+n}$, for simplicity, we denote the $(m+n)$-tuples $a\leq m$ and $a>m$ respectively by $a_{ev}$  and $a_{od}$.  Then we have $a=a_{ev}+a_{od}$.\par
 Let $L=L_{\0}\oplus L_{\1}$ be a Lie superalgebra, let  $e_1, \dots e_m\in L_{\0}$ and $e_{m+1}, \dots, e_{m+n}\in L_{\1}$.
  For each $a\in \mathbb N^{m+n}$ with $(a_{m+1}, \dots, a_{m+n})\leq \underline 1,$  set $$e^a=:e_1^{a_1}\cdots e_m^{a_m}e_{m+1}^{a_{m+1}}\cdots e_{m+n}^{a_{m+n}} \in U(L).$$ \par
 For any $a, b\in \mathbf N^m$ with $b\leq a$, let $\binom{a}{b}=\Pi_{i=1}^m\binom{a_i}{b_i}$.\par
 The following lemma follows immediately from \cite[3.5.1]{sf} and Lemma 2.1.\par
\begin{lemma} Let $a\in \mathbf N^{m+n}$ with $(a_{m+1}, \dots, a_{m+n})\leq \underline 1$. Then
$$\Delta (e^a)=\sum_{0\leq b\leq a} \binom{a_{ev}}{b_{ev}} (-1)^{(b_{od}, a_{od}-b_{od})}e^b\otimes e^{a-b}.
$$
\end{lemma}

According to \cite[3.2.9]{bmz}, the counit of the Hopf superalgebra $U(L)$ is the (even) homomorphism of superalgebras $\e: U(L)\longrightarrow \mathbb F$ such that $\e (x)=0$ for all $x\in L$. Let $R=R_{\0}\oplus R_{\1}$ be a subalgebra of $U(L)$. Then the counit $\e$ induces on $\mathbb F$ a $R$-module structure by $$r\a=\e(r)\a, \  r\in R, \  \a\in \mathbb F.$$
Viewing  $U(L)$ naturally as a (left) $R$-module, we set $$U_R(L)^*=\text{Hom}_R(U(L), \mathbb F).$$ Then each $f\in U_R(L)^*$ is a linear mapping from $U(L)$ to $\mathbb F$($=\mathbb F_{\0}$) such that $$f(rx)=\e(r) f(x) \  \text{for all}\  r\in R\ \text{and}\ x\in U(L).$$  For each  $\bar i\in \mathbb Z_2$, set $$U_R(L)^*_{\bar i}=:\{f\in U_R(L)^*| f(U(L)_{\bar i+\1})=0\}$$
\begin{lemma} $$U_R(L)^*=U_R(L)^*_{\0}\oplus U_R(L)^*_{\1}.$$
\end{lemma}
\begin{proof}
It suffices to show that $U_R(L)^*\subseteq U_R(L)^*_{\0}+ U_R(L)^*_{\1}$.
Let $f\in U_R(L)^*$. By linear algebra we have  $f=f_0+f_1$, where $f_{0}, f_{1}$ are linear mappings from $U(L)$ to $\mathbb F$ such that $f_0(U(L)_{\1})=0$ and $f_1(U(L)_{\0})=0$. Since $\mathbb F=\mathbb F_{\0}$, we see that $f_0(U(L)_{\bar i})\subseteq U(L)_{\bar i}$ for all $\bar i\in \mathbb Z_2$; therefore $f_0$ is even. Similarly we have $f_1$ is odd. It remains to show that $f_0, f_1\in U_R(L)^*$.\par
By definition we have,  for all homogeneous elements $r\in R$ and $x\in U(L)$, $f(rx)=\e (r)f(x)$  and hence $$(*) \  f_0(rx)+f_1(rx)=\e (r)f_0(x)+\e (r) f_1(x).$$
Case 1. $r\in R_{\0}$. We have $$\overline{f_0(rx)}=\overline{rx}=\bar x, \ \ \overline{\e(r)f_0(x)}=\overline{f_0(x)}=\bar x$$ and $$\overline{f_1(rx)}=\overline{rx}+\1=\bar x+\1, \  \overline{\e(r) f_1(x)}=\overline{f_1(x)}=\bar x+\1.$$ By comparing parities of terms on both sides of $(*)$,  we have, for each $i$,   $$\e(r)f_i(x)=f_i(rx).$$
Case 2. $r\in R_{\1}$. Since $U(L)_{\1}\subseteq U(L)L$, the counit $\e$ vanishes on $U(L)_{\1}$, so that $\e (r)=0$.   Using  the equation $(*)$ we obtain $$f_0(rx)+f_1(rx)=0,$$ which implies that, for every $i$,  $f_i(rx)=\e(r)f_i(x)$.\par
Summarizing, we have $f_i\in U_R(L)^*_{\bar i}$ for each $i$. It follows that $$U_R(L)^*\subseteq U_R(L)^*_{\0}+ U_R(L)^*_{\1},$$ which completes the proof.
\end{proof}
For the subalgebra $R$ of $U(L)$ as above, assume additionally  $\Delta (R)\subseteq R\otimes R$. Let $f, g\in U_R(L)^*$ be homogeneous elements. Define the $\mathbb F$-linear mapping  $$fg=:(f\otimes g)\Delta: U(L)\longrightarrow \mathbb F.$$
\begin{lemma} $fg\in U_R(L)^*$.
\end{lemma}
\begin{proof} Let $r\in R$ and $u\in U(L)$ be homogeneous elements. Assume $$\Delta (r)=\sum_j r_j\otimes r'_j,\ r_j, r'_j\in R, \ \Delta (u)=\sum_i u_i\otimes u'_i,\ u_i, u'_i\in U(L).$$ Then we have
$$
\begin{aligned}
(fg)(ru)=&(f\otimes g)\Delta (ru)\\
=&(f\otimes g)(\Delta (r)\Delta (u))\\
=&(f\otimes g)(\sum_jr_j\otimes r'_j\sum_i u_i\otimes u'_i)\\
=&\sum_{i,j}(f\otimes g)((-1)^{\bar r'_j\bar u_i} r_ju_i\otimes r'_ju'_i)\\
=&\sum_{i,j}(-1)^{\bar r'_j\bar u_i+\bar g\ \overline{r_ju_i}}f(r_ju_i)\otimes g(r'_ju'_i)\\
=&\sum_{i,j}(-1)^{\bar r'_j\bar u_i+\bar g\ \overline{r_ju_i}}\e(r_j)\e(r'_j)f(u_i)g(u'_i).\\
\end{aligned}
$$
By \cite[3.2.9]{bmz}, we have $$\e(r)=\e (id(r))=\e[(\e\otimes id)\Delta (r)]=\sum_j \e(r_j)\e(r'_j).$$
Since $\e(u)=0$ for all $u\in U(L)_{\1}$, the elements $r_j$ and  $r'_j$ with $\e (r_j)\e(r'_j)\neq 0$ must both be even elements. i.e. $\bar r_j=\bar r'_j=\0$. Then we obtain
$$
\begin{aligned}
(fg)(ru)=&\sum_{i,j}(-1)^{\bar g\bar u_i}\e(r_j)\e(r'_j)f(u_i)g(u'_i)\\
=&\e(r)\sum_i (-1)^{\bar g\bar u_i}f(u_i)g(u'_i)\\
=&\e(r)(f\otimes g)(\sum_i u_i\otimes u'_i)\\
=&\e(r)(fg)(u),
\end{aligned}
$$
implying that $fg\in U_R(L)^*$, as desired.
\end{proof}
With the product defined in the lemma $U_R(L)^*$ becomes a superalgebra.
\begin{lemma}  With  above assumptions,  the following statements hold.\par
(1) For any $v\in U(L)$ and $f\in U_R(L)^*$ the mapping $vf:   \begin{cases} U(L)\longrightarrow \mathbb F\\
                                                                 u\longrightarrow f(uv)\end{cases}$ is contained in $U_R(L)^*$.\par
(2) The mapping $$\phi: \begin{cases} U(L)\longrightarrow \text{End}_{\mathbb F}(U_R(L)^*)\\
v\longrightarrow \phi_v\end{cases}$$ such that $\phi_v(f):=vf$ is an even homomorphism of associative superalgebras.\par
(3)  $\phi_x\in \text{Der}(U_R(L)^*)$, for every homogeneous element $x\in L$.\par
(4) If $L$ is a restricted Lie superalgebra and $R$ contains the set $\{x^p-x^{[p]}|x\in L_{\0}\}$, then $\phi |_{L}: L\longrightarrow \text{gl}(U_R(L)^*)$ is a restricted homomorphism.
\end{lemma}
\begin{proof}(1) is straightforward from definition.\par
(2) A short computation shows that $\phi_{uv}=\phi_u\phi_v$ for all $u,v\in U(L)$. Thus, $\phi$ is a homomorphism of associative superalgebras. \par To prove that $\phi$ is even, let $f\in U_R(L)^*_{\bar i}$, $\bar i\in\mathbb Z_2$, and let $x\in U(L)$ be homogeneous. By Lemma 2.3, we have $f(U(L)_{\bar i+\1})=0$. It follows that, for any $u\in  U(L)_{\bar i+\bar1 +\bar x}$,  $$(xf)(u)=f(ux)\in f(U(L)_{\bar i+\1})=0$$  and hence $xf\in U_R(L)^*_{\bar i+\bar x}$, implying that $\bar \phi_x=\bar x$. Thus, we get $\bar \phi=\0$, as required.\par
(3) Let $f\in U_R(L)^*_{\bar i}$ and $g\in U_R(L)^*_{\bar j}$, $\bar i, \bar j\in \mathbb Z_2$. Assume $x\in L$ is homogeneous. For an arbitrary homogeneous element $u\in U(L)$, let $\Delta (u)=\sum_i u_i\otimes u_i'$. Since $\Delta$ is a homomorphism of superalgebras, the elements $u_i$ and $u'_i$ are homogeneous. Then we have
$$\begin{aligned}\phi_x(fg)(u)&=(f\otimes g)\Delta (ux)\\
&=(f\otimes g)(\Delta (u)\Delta(x))\\
&=(f\otimes g)((\sum_iu_i\otimes u_i')(x\otimes 1+1\otimes x))\\
&=(f\otimes g)(\sum_i(-1)^{\bar u'_i \bar x}u_ix\otimes u'_i+\sum _i u_i\otimes u'_ix)\\
&=\sum_i (-1)^{\bar u_i'\bar x+\bar g\ \overline{u_i x}}f(u_ix)g(u'_i)+\sum_i(-1)^{\bar g\bar u_i}f(u_i)g(u'_ix).
\end{aligned}
$$
Let $I_1$ and $I_2$ denote respectively the first and the second summation. Then in $I_1$ we have $g(u_i')=0$ unless $\bar g=\bar u'_i$; hence we get $$\begin{aligned}
I_1&=\sum_i(-1)^{\bar u_i'\bar x+\bar g\ \overline{u_i x}}(\phi_x f)(u_i)g(u_i')\\
&=\sum_i (-1)^{\bar g\bar x+\bar g\ \overline{u_i x}}(\phi_x f)(u_i)g(u_i')\\
&=\sum_i(-1)^{\bar g\bar u_i}(\phi_x f)(u_i)g(u_i')\\
&=(\phi_x f\otimes g)\Delta (u)\\
&=((\phi_xf)g)(u).
\end{aligned}
$$
Similarly, in $I_2$ we have $f(u_i)=0$  unless $\bar f=\bar u_i$. Then, using $\overline{\phi_x g}=\overline{\phi_x}+\bar g=\bar x+\bar g$, we have
$$\begin{aligned}I_2&=\sum_i (-1)^{\bar g\bar u_i}f(u_i)(\phi_x g)(u'_i)\\
&=(-1)^{\bar x\bar f}\sum_i(-1)^{(\bar x+\bar g)\bar u_i}f(u_i)(\phi_x g)(u'_i)\\
&=(-1)^{\bar x\bar f}(f\otimes \phi_x g)(\sum_i u_i\otimes u'_i)\\
&=((-1)^{\bar x\bar f}f (\phi_x g))(u).
\end{aligned}
$$
Summarizing, we obtain $\phi_x(fg)=(\phi_x f)g+(-1)^{\bar x\bar f}f (\phi_x g)$ and hence $\phi_x\in \text{Der}(U_R(L)^*)$.\par
(4) Since $\phi$ is even, we have $\phi(x)\in \text{gl}(U_R(L)^*)_{\0}$ for all $x\in L_{\0}$. Since the $p$-mapping on $\text{gl}(U_R(L)^*)_{\0}$ is  the $p$-th power mapping,  it suffices to show that $$\phi(x^{[p]})=\phi(x)^p$$ for all $x\in L_{\0}$. This follows from a similar argument as that in the proof of \cite[Lemma 3.5.3(4)]{sf}.
\end{proof}
\subsection{The definition of $W(m+n,\underline{t})$}
In this subsection,  we define the {\sl generalized Jacobson-Witt superalgebra} $W(m+n,\underline{t})$. \par
 Let $L=L_{\0}\oplus L_{\1}$ be a Lie superalgebra and $U(L)$ be its universal enveloping superalgebra.
 Let $L_{(0)}$ be a subalgebra of $L$ with a basis of homogeneous elements $f_1,\dots, f_l$ and a cobasis $e_1,\dots, e_m, e_{m+1},\dots, e_{m+n}$  such that $e_1,\dots, e_m\in L_{\0}$ and $e_{m+1}, \dots, e_{m+n}\in L_{\1}$. Thus, the elements $e_1,\dots, e_{m+n}, f_1,\dots, f_l$ are a basis of $L$.\par

 For each integer $t\geq 0$,  set $U(L)_{(t)}=:\langle x_1\dots x_k\in U(L)|x_i\in L, k\leq t\rangle;$ for each integer $t<0$, set $U(L)_{t}=\{0\}$. Then the sequence $$U(L)_{-1}\subseteq U(L)_{(0)}\subseteq U(L)_{(1)}\subseteq \cdots \subseteq U(L)_{(n)}\subseteq \cdots $$ is a filtration of $U(L)$.
 \begin{definition}
  A superalgebra $\mathbf A=\mathbf A_{\0}\oplus \mathbf A_{\1}$ is called {\sl supercommutative} if $ab=(-1)^{\bar a\bar b}ba$ for any homogeneous elements $a, b\in \mathbf A$.\par
 \end{definition}
  By \cite[3.2.8]{bmz}, the $\mathbb Z$-graded superalgebra $\oplus_{i=0}^{\infty} U(L)_{(i+1)}/U(L)_{(i)}$ is a supercommutative polynomial algebra in variables the images of the elements $$ e_1,\dots,  e_{m+n},  f_1,\dots,  f_l.$$

 Set $$C(U(L))=:\{x\in U(L)_{\0}|xu=ux \ \text{for all} \ u\in U(L)\}.$$  Let $(k_1, \dots, k_{m+n})\in \mathbf N^{m+n}$ such that
  $e_i^{k_i}=v_i+z_i$, where  $v_i\in U(L)_{(k_i-1)}$ and $z_i\in C(U(L))$.   For each $(m+n)$-tuple $c=(c_1, \dots, c_{m+n})\in \mathbf N^{m+n}$, let $e^c=:\Pi_{i=1}^{m+n} e_i^{c_i}$, in which the $e_i's$ are arranged in the increasing order of $i$. Similarly we define the notation $z^a=\Pi_{i=1}^{m+n}z_i^{a_i}$, for  $a=(a_1,\dots, a_{m+n})\in \mathbf N^{m+n}$,  and $f^b=\Pi_{i=1}^l f_i^{b_i}$, for  $b=(b_1, \dots, b_l)\in \mathbf N^l$.
\begin{lemma}With above assumptions, the set $$B=\{z^af^be^c\in U(L)| a,c\in \mathbf N^{m+n}, b\in \mathbf N^l, c_i<k_i\ \text{for} \ \ 1\leq i\leq m+n\}$$ is a basis of $U(L)$.
\end{lemma}
\begin{proof} For each $t\in \mathbf N$, let $$B_t=\{z^af^be^c|\sum_{i=1}^{m+n} a_ik_i+|b|+|c|\leq t, c_i<k_i\}.$$ Then it suffices to show that $B_t$ is a basis of $U(L)_{(t)}$.\par
For  $1\leq i\leq m+n$,  since $z_i\equiv e_i^{k_i}$ $\text{mod} (U(L)_{(k_i-1)})$, we have $$z_i^{a_i}\equiv e_i^{a_ik_i}\ \text{mod} (U(L)_{(a_ik_i-1)}),$$ which implies that $$z^af^be^c\equiv \Pi_{i=1}^{m+n}e_i^{a_ik_i+c_i}\Pi_{j=1}^l f_j^{b_j}\  \text{mod} (U(L)_{(t-1)})$$ for each $z^af^be^c\in B_t$.\par For each $1\leq i\leq m+n$, if $$a_ik_i+c_i=a'_ik_i+c'_i,$$ then, since $0\leq c_i, c'_i<k_i$, we obtain  $a_i=a'_i$ and $c_i=c'_i$. Then using \cite[Proposition 1.9.1]{sf}, which also holds for Lie superalgebras with the adaption that the ordered basis consisting of {\sl homogeneous} elements,   we obtain that  $B_t$ is linearly independent.\par
For each  $f^be^c\in U(L)_{(t)}$, using the assumption $e^{k_i}=z_i+v_i$,  $1\leq i\leq m+n$, we obtain  $a,c'\in \mathbf N^{m+n}$  with $c'_i<k_i$ for all $i$,  such that $$f^be^c\equiv z^af^be^{c'} \ \text{mod} (U(L)_{(t-1)}).$$ Then  an induction on $t$ shows  that $U(L)_{(t)}$ is spanned by $B_t$, which completes the proof.
\end{proof}
Let $\t=(t_1,\dots, t_m)\in \mathbf N^m$. To define the Lie supealgebra $W(m+n, \t)$,   we need to specialize the subalgebra $R\subseteq U(L)$. From above we have $$L=L_{(0)}\oplus (\oplus_{i=1}^{m+n} \mathbb Fe_i).$$ For $1\leq i\leq m$, assume $e_i^{p^{t_i}}=z_i+v_i$ such that $z_i\in C(U(L))$, $v_i\in L_{\0}$; for $i>m$, assume $e_i^2=z_i+v_i=0$, where $z_i=1\in C(U(L))$ and $v_i=-1\in U(L)_{(1)}$.
In addition, we assume  $R$ is the subalgebra of $U(L)$ with unity generated by $$L_{(0)}\cup \{z_1,\dots, z_{m+n}\}.$$
By a similar argument as that used in the proof of \cite[Lemma 3.5.6]{sf}, we have $\Delta (R)\subseteq R\otimes R$.\par
Since $z_{m+1}=\cdots =z_{m+n}=1$, we see that $R$ is generated by $U(L_{(0)})$ and $z_1,\dots, z_m$. By the above lemma,  $U(L)$ is a free left $R$-module with basis $$\{e^a|a\in \mathbf N^{m+n}, 0\leq a\leq \tau\},$$ where $\tau =(p^{t_1}-1,\dots, p^{t_m}-1, 1,\dots, 1)\in \mathbf N^{m+n}$.\par
For each $0\leq a\leq \tau$, define $x^{(a)}\in U_R(L)^*$ by $x^{(a)}(re^b)=\e (r)\delta_{a,b}$ for  $r\in R$ and $0\leq b\leq \tau$, where $\delta_{a,b}=\begin{cases} 1, &\text{if $a=b$}\\
0, &\text{otherwise.}\\
\end{cases}$\par Recall the notation $a_{od}$ for $a\in \mathbf N^{m+n}$.  Since  $U_R(L)^*=\text{Hom}_{R}(U(L), \mathbb F)$, $\mathbb F=\mathbb F_{\0}$, and $x^{(a)}(e^b)=\delta_{a,b}$, the parity of $x^{(a)}$
is $$\overline{x^{(a)}}=\overline{e^a}=(-1)^{|a_{od}|}\in \mathbb Z_2.$$
\begin{lemma} Under above assumptions,
 $(x^{(a)})_{0\leq a\leq \tau}$ is a basis of $U_R(L)^*$.
\end{lemma}
\begin{proof} By the definition of $x^{(a)}$,  we see that $(x^{(a)})_{0\leq a\leq \tau}$ is linearly independent. For every $f\in U_R(L)^*$, it is easy to see that $f=\sum_{0\leq a\leq \tau} f(e^a) x^{(a)}$. This completes the proof.
\end{proof}
Set $\underline 1=(1,\dots, 1)\in\mathbf N^n$.
\begin{lemma} Let $a, b\in \mathbf N^n$ with $a\leq \underline 1$ and $b\leq \underline 1$ such that $a+b\leq \underline 1$. Then
$$(-1)^{(a,b)}=(-1)^{(b,a)+|a||b|}.$$
\end{lemma}
\begin{proof}It is no loss of generality to assume  $a+b=\underline 1$. We proceed with induction on $|a|$.\par
If $|a|=1$, let $a=\e_i$ for some $1\leq i\leq n$. Then we have $$b=\e_1+\cdots +\e_{i-1}+\e_{i+1}+\cdots +\e_n,$$ and hence,  $(a, b)=i-1$ and $(b, a)=n-i$, implying that
$(-1)^{(a,b)}=(-1)^{(b,a)+|a||b|}$.\par
Assume the lemma for $|a|<k$ and consider the case $|a|=k$. If $a_n=1$,  set $a'=:a-\e_n$, then we have $(b, a)=(b, a')$, using which and induction hypothesis we have $$\begin{aligned}
(-1)^{(a,b)}&=(-1)^{(a'+\e_n, b)}\\
            &=(-1)^{(a', b)+|b|}\\
            &=(-1)^{(b,a')+|b||a'|+|b|}\\
            &=(-1)^{(b,a)+|b||a|}.\end{aligned}
$$
The case $b_n=1$ can be treated similarly. Then the lemma follows.
\end{proof}

 Set $\mathcal S=:\{a\in \mathbf N^{m+n}| a\leq \tau \}$. Then the superalgebra $U_R(L)^*$ has a basis $\{x^{(a)}\}_{a\in \mathcal S}$ by Lemma 2.8. We now determine the product formula for these basis elements.

\begin{lemma} (1) Let $a, b\in \mathcal S$.  Then  $$ x^{(a)}x^{(b)}=\begin{cases} (-1)^{(a_{od},\ b_{od})+|a_{od}||b_{od}|}\binom{a_{ev}+b_{ev}}{a_{ev}} x^{(a+b)}, &\text{if $a+b\leq \tau$}\\0, &\text{otherwise.}\end{cases}$$
(2) $U_R(L)^*$ is an associative and supercommutative superalgebra.
\end{lemma}
\begin{proof}
(1)
Let $c\in \mathcal S$.  Using Lemma 2.2 we have
$$
\begin{aligned}
(x^{(a)}x^{(b)})(e^c)&=(x^{(a)}\otimes x^{(b)})\Delta (e^c)\\
&=(x^{(a)}\otimes x^{(b)})(\sum_{0\leq f\leq c} (-1)^{(f_{od},\ c_{od}-f_{od})}\binom{c_{ev}}{f_{ev}} e^f\otimes e^{c-f})\\
&=\sum_{0\leq f\leq c}(-1)^{(f_{od}, c_{od}-f_{od})+|b_{od}||f_{od}|}\binom{c_{ev}}{f_{ev}} x^{(a)}(e^f)x^{(b)}(e^{c-f})\\
&=\sum_{0\leq f\leq c}(-1)^{(f_{od}, c_{od}-f_{od})+|b_{od}||f_{od}|}\delta_{a,f}\delta_{b,c-f}\binom{c_{ev}}{f_{ev}}.
\end{aligned}
$$
The summation equals zero unless $a=f$,  $b=c-f$, and $\binom{c_{ev}}{f_{ev}}\neq 0$, which implies that $c=a+b$ with $\binom{a_{ev}+b_{ev}}{a_{ev}}\neq 0$. Then by \cite[Lemma 3.5.8]{sf}, we must have
$a+b\leq \tau$; hence the summation equals $$(-1)^{(a_{od}, b_{od})+|a_{od}||b_{od}|}\binom{a_{ev}+b_{ev}}{a_{ev}}$$ and   (1) follows.\par
(2) Let $a, b\in\mathcal S$. By (1) we may assume $a+b\leq \tau$. Using the preceding lemma we have $$\begin{aligned} x^{(a)}x^{(b)}&=(-1)^{(a_{od}, b_{od})+|a_{od}||b_{od}|}\binom{a_{ev}+b_{ev}}{a_{ev}}x^{(a+b)}\\ &=(-1)^{(b_{od}, a_{od})}\binom{a_{ev}+b_{ev}}{a_{ev}}x^{(a+b)}\\
&=(-1)^{|a_{od}||b_{od}|}(-1)^{|a_{od}||b_{od}|+(b_{od},a_{od})}\binom{a_{ev}+b_{ev}}{a_{ev}}x^{(a+b)}\\
&=(-1)^{|a_{od}||b_{od}|}x^{(b)}x^{(a)};\end{aligned}$$ therefore, $U_R(L)^*$ is supercommmutative.\par
 Let $a, b, c\in \mathcal S$. To show that $$(*)\ \ (x^{(a)}x^{(b)})x^{(c)}=x^{(a)}(x^{(b)}x^{(c)}),$$ it suffices to assume that $a+b+c\leq  \tau$.  From (1) we obtain
$$(x^{(a)}x^{(b)})x^{(c)}=(-1)^{n_L}\binom{a_{ev}+b_{ev}}{b_{ev}}\binom{a_{ev}+b_{ev}+c_{ev}}{a_{ev}+b_{ev}}x^{(a+b+c)}$$ and $$x^{(a)}(x^{(b)}x^{(c)})=(-1)^{n_R}\binom{b_{ev}+c_{ev}}{b_{ev}}\binom{a_{ev}+b_{ev}+c_{ev}}{b_{ev}+c_{ev}}x^{(a+b+c)},$$
where $$\begin{aligned}
n_L&=(a_{od}, b_{od})+|a_{od}||b_{od}|+(a_{od}+b_{od}, c_{od})+|a_{od}+b_{od}||c_{od}|,\\
n_R&=(b_{od}, c_{od})+|b_{od}||c_{od}|+(a_{od}, b_{od}+c_{od})+|a_{od}||b_{od}+c_{od}|.
\end{aligned}$$ A short computation shows that
$$\binom{a_{ev}+b_{ev}}{b_{ev}}\binom{a_{ev}+b_{ev}+c_{ev}}{a_{ev}+b_{ev}}=\binom{b_{ev}+c_{ev}}{b_{ev}}\binom{a_{ev}+b_{ev}+c_{ev}}{b_{ev}+c_{ev}}.$$ Besides, since $$
\begin{aligned}
&(a_{od}+b_{od}, c_{od})=(a_{od}, c_{od})+(b_{od}, c_{od}), & |a_{od}+b_{od}|=|a_{od}|+|b_{od}|,\\
 &(a_{od}, b_{od}+c_{od})=(a_{od}, c_{od})+(b_{od}, c_{od}), &|b_{od}+c_{od}|=|b_{od}|+|c_{od}|,\\
  \end{aligned}
  $$
  we have $n_L=n_R$. Then the identity $(*)$ follows and hence  $U_R(L)^*$ is associative.

\end{proof}
In the remainder of the paper, we denote the superalgebra $U_R(L)^*$ in the lemma  by $A(m+n, \t)$.
 For each $1\leq i\leq m+n$, the element $x^{(\e_i)}\in A(m+n, \t)$ will be denoted simply by $x_i$.
\par
 Let $A(m+n, \mathbb F)$ be the set of all formal infinite sums $$\sum_{a\in \mathbf N^{m+n},\ (a_{m+1},\dots, a_{m+n})\leq \underline 1} \a(a) x^{(a)}, \ \a(a)\in \mathbb F$$ and define the multiplication by $$
 \begin{aligned}
& [\sum \a (a)x^{(a)}][\sum \b (b) x^{(b)}]\\
&=\sum_{c}[\sum_{a+b=c}\a(a)\b (b)(-1)^{(a_{od},b_{od})+|a_{od}||b_{od}|}\binom{c_{ev}}{a_{ev}}]x^{(c)}.\\
\end{aligned}
$$
 Then $A(m+n,\mathbb F)$ is an infinite dimensional superalgebra, associative and supercommutative, having $A(m+n, \t)$ as a subalgebra. \par

For $1\leq i\leq m+n$,
  define the linear mapping $d_i\in \text{Der}(A(m+n,\underline t))$  by $$d_i x^{(a)}=\begin{cases} x^{(a-\e_i)}, &\text{if $i\leq m$}\\
   (-1)^{|a>i|}x^{(a-\e_i)}, &\text{if $i>m$.}\\
 \end{cases}$$ Then it is easy  to see that $d_i\in  \text{Der}(A(m+n,\underline t))_{\0}$ for $1\leq i\leq m$.
 Besides, we have $$\bar d_i=\begin{cases} \0, &\text{if $i\leq m$}\\
 \1, &\text{if $i>m$.}\\
 \end{cases}
 $$

Remark: For $m<i\leq m+n$, the mapping $d_i$  defined here is different from the one given in \cite{sz, lz}. Thus, the
Generalized Jacobson-Witt superalgebra defined in the following is different with the Lie superalgebra denoted $W(m,n,\underline{t})$ in \cite{sz, lz}.

\begin{lemma} (1) Let $m+1\leq i\leq m+n$. Then $d_i\in  \text{Der}(A(m+n,\underline t))_{\1}$.\par
(2) $[d_i,d_j]=0$,  $1\leq i, j\leq m+n.$
\end{lemma}
\begin{proof} (1) It suffices to show that $d_i\in  \text{Der}(A(m+n,\underline t))$. i.e.,
$$d_i(x^{(a)}x^{(b)})=(d_i x^{(a)})x^{(b)}+(-1)^{|a_{od}|}x^{(a)}(d_i x^{(b)})$$ for any $x^{(a)}, x^{(b)}\in A(m+n,\underline t)$.\par
We may assume  either $a+b\leq \tau$ or $a+b\leq \tau+\e_i$ with $a_i=b_i=1$.  \par
Case 1. $a+b\leq \tau$. Without loss of generality we assume $a_i=1$. By definition, we have $$LS=(-1)^{(a_{od}, b_{od})+|a_{od}||b_{od}|+|(a+b)>i|}\binom{a_{ev}+b_{ev}}{a_{ev}} x^{(a+b-\e_i)}$$ and, using $b_i=0$ and hence $d_ix^{(b)}=0$, $$RS=(d_ix^{(a)})x^{(b)}=(-1)^{|a>i|+((a-\e_i)_{od}, b_{od})+|(a-\e_i)_{od}||b_{od}|}\binom{a_{ev}+b_{ev}}{a_{ev}}x^{(a+b-\e_i)}.$$ Using $$
\begin{aligned}
|(a+b)>i|&=|a>i|+|b>i|,\\
 ((a-\e_i)_{od}, b_{od})&=(a_{od}, b_{od})-|b_{od}<i|,\\
 |b_{od}|&=|b_{od}<i|+|b>i|,\\
 \end{aligned}
 $$  and $|(a-\e_i)_{od}|=|a_{od}|-1$, we obtain $LS=RS$.\par
Case 2. $a+b\leq \tau$ and $a_i=b_i=1$. By Lemma 2.10 we have $LS=0$ and $$\begin{aligned}
RS&=(-1)^{|a>i|}x^{(a-\e_i)}x^{(b)}+(-1)^{|a_{od}|+|b>i|}x^{(a)}x^{(b-\e_i)}\\ &=[(-1)^{|a>i|+((a-\e_i)_{od}, b_{od})+|(a-\e_i)_{od}||b_{od}|}+(-1)^{|a_{od}|+|b>i|+(a_{od},(b-\e_i)_{od})+|a_{od}||(b-\e_i)_{od}|}]\\
&\cdot\binom{a_{ev}+b_{ev}}{a_{ev}} x^{(a+b-\e_i)}.\\
\end{aligned}$$
Since $$
\begin{aligned}
((a-\e_i)_{od}, b_{od})&=(a_{od}, b_{od})-|b_{od}<i|,\\
(a_{od}, (b-\e_i)_{od})&=(a_{od}, b_{od})-|a>i|,\\
|b_{od}|&=|b_{od}<i|+|b>i|+1,\\
\end{aligned}
$$ we obtain $RS=0$.\par This completes the proof of (1).\par
(2) We only prove the case $m<i< j\leq m+n$ and leave the remaining cases,  following from similar proofs as those in the non-super case, to the interested reader.\par To show that $[d_i,d_j](x^{(a)})=0$ for all $x^{(a)}\in A(m+n,\underline t)$, it suffices to assume $a_i=a_j=1$, in which case we have
 $$
     \begin{aligned}
  \ [d_i,d_j](x^{(a)})&=(d_i d_j+d_jd_i)(x^{(a)})\\
                    &=(-1)^{|a>j|}d_i (x^{(a-\e_j)})+(-1)^{|a>i|}d_j(x^{(a-\e_i)})\\ &=[(-1)^{|a>j|+|(a-\e_j)>i|}+(-1)^{|a>i|+|(a-\e_i)>j|}]x^{(a-\e_i-\e_j)}.
     \end{aligned}
$$
Since $i<j$, we have $|(a-\e_j)>i|=|a>i|-1$ and $|(a-\e_i)>j|=|a>j|$, implying  that $$(-1)^{|a>j|+|(a-\e_j)>i|}+(-1)^{|a>i|+|(a-\e_i)>j|}=0;$$ hence (2) follows.
\end{proof}
 Let $\delta\in \text{Der}(A(m+n, \underline t))$ and $f\in A(m+n, \t)$.  Define a linear mapping $$f\delta: A(m+n, \t)\longrightarrow A(m+n, \t)$$ by $(f\delta)(g)=f\delta (g)$ for $g\in A(m+n, \t)$. Then a short computation shows that $f\delta \in \text{Der}(A(m+n, \underline t))$.\par Let $$W(m+n,\t)=:\sum_{i=1}^{m+n} A(m+n, \t) d_i\subseteq \text{Der}(A(m+n, \underline t)).$$
The following lemma follows from a similar argument as that used in the proof of \cite[Lemma 4.2.1(1)]{sf}.
\begin{lemma} For homogenous elements $f, g\in A(m+n,\t)$ and $d, D\in W(m+n,\t)$, we have
$$[fd, gD]=fd(g)D-(-1)^{\overline{fd}\ \overline{gD}}gD(f)d+(-1)^{\bar d\bar g}fg[d, D].
$$
In particular, we have
$$[fd_i, gd_j]=fd_i(g)d_j-(-1)^{\overline {fd_i}\ \overline {gd_j}}gd_j(f)d_i, \ 1\leq i, j\leq m+n.$$
\end{lemma}
By this lemma $W(m+n, \t)$ is a subalgebra of the Lie superalgebra $\text{Der} (A(m+n, \underline t))$. We call
$W(m+n,\t)$ the {\sl generalized Jacobson-Witt superalgebra}. \par
For each $i\geq 0$, let $$A(m+n, \underline t)_i=:\langle x^{(a)}\in A(m+n, \t)| |a|=i \rangle$$
and  $$W(m+n, \underline t)_{i-1}=\sum _{k=1}^{m+n}A(m+n, \underline t)_id_k.$$
Then $$W(m+n, \underline t)=\oplus_{i=-1}^s W(m+n, \underline t)_i$$ is $\mathbb Z$-graded with $s=|\tau|-1$. It is easy to see that (Ref. \cite[Lemma 2.2]{sz}) $$W(m+n, \underline t)_0\cong \text{gl}_{m|n}$$ and, in addition, $W(m+n, \t)_{-1}$ is a simple $W(m+n, \t)_0$-module with the adjoint action.
\begin{theorem}  $W(m+n,\underline{t})$ is a simple Lie superalgebra.
\end{theorem}
\begin{proof} Let $d=\sum_{j=1}^{m+n} f_jD_j\in W(m+n,\underline t)$ such that $[d, W(m+n,\underline t)_{-1}]=0$. Then we have, for all $1\leq i\leq m+n$, $$0=[d_i, d]=\sum_{j=1}^{m+n}d_i(f_j)d_j$$ and hence $d_i(f_j)=0$ for each $j$,  implying that $f_j\in \mathbb F$,  and whence $d\in W(m+n, \underline t)_{-1}$.\par
  Assume $I=I_{\0}\oplus I_{\1}$ is a nonzero ideal of $W(m+n,\underline t)$.  Let $x$ be a nonzero element in $I$. By applying  an appropriate sequence of  $\text{ad} d_i$'s to $x$, we obtain a nonzero element $d\in I\cap W(m+n,\underline t)_{-1}$. Since $W(m+n, \underline t)_{-1}$ is a simple $W(m+n, \underline t)_0$-module with the adjoint action, we have $W(m+n, \underline t)_{-1}\subseteq I$.\par
 Let $s=|\tau|-1$ as above. For every $i<s$,  it is easy to see that $$W(m+n, \underline t)_i=[W(m+n, \t)_{-1}, W(m+n, \t)_{i+1}],$$ which implies that $W(m+n,\underline t)_i\subseteq I$.\par
 It is easy to see that $$W(m+n, \underline t)_s=\langle x^{(\tau)}d_i|1\leq i\leq m+n\rangle$$ is a simple $W(m+n, \underline t)_0$-module with the adjoint action. Then we have $$[W(m+n, \underline t)_0, W(m+n, \underline t)_s]=W(m+n, \underline t)_s,$$ implying that $W(m+n, \underline t)_s\subseteq I$ and hence $I=W(m+n, \underline t)$. Thus, the Lie superalgebra $W(m+n,\underline t)$ is simple.
\end{proof}
\section{Restricted hull of $W(m+n, \t)$}
In this section we determine a minimal $p$-envelope, the restricted hull,  of $W(m+n, \t)$. For this purpose, we need to determine the derivation algebra of $W(m+n, \t)$.
\begin{lemma} $W(m+n, \t)=\text{Der} (A(m+n,\t))$ if and only if $\t=\underline 1$.
\end{lemma}
\begin{proof} If $W(m+n, \t)=\text{Der} (A(m+n,\t))$, then $W(m+n, \t)_{\0}$ is closed under the $p$-th power mapping; hence we have $d_i^p\in W(m+n, \t)_{\0}$ for all $1\leq i\leq m$. Let $1\leq i\leq m$. Write  $$d_i^p=\sum_{k=1}^{m+n}f_k d_k, \ f_k\in A(m+n,\t).$$ Since $d_i^p(x_k)=0$ for all $k$, we obtain $f_k=0$ for  $k$, \ implying that $d_i^p=0$. Then we have $0=d_i^p (x^{(\tau)})=x^{(\tau-p\e_i)}$, so that $t_i=1$. Thus,  we have $\t=\underline 1$.\par
Assume $\t=\underline 1$. By Lemma 2.10,  each element $x^{(a)}\in A(m+n, \t)$ can be written as $$x^{(a)}=\pm (\Pi_{i=1}^m a_i!)^{-1}\Pi_{i=1}^{m+n} x_i^{a_i},$$ where the
sign $\pm$ is determined by  $a_{od}$; hence every $d\in \text{Der}(A(m+n, \underline 1))$ is completely determined by its effect on $x_i, 1\leq i\leq m+n$, implying that $d=\sum_{k=1}^{m+n} d(x_k)d_k$ and hence $d\in W(m+n, \underline 1)$. Thus, we have $$\text{Der}(A(m+n, \underline 1))\subseteq W(m+n, \underline 1),$$ which completes the proof.
\end{proof}
 Let $\varphi\in \text{Der}(W(m+n, \t))$. If there is an integer $q$ such that $$\varphi (W(m+n, \t)_i)\subseteq W(m+n, \t)_{i+q}$$ for all $i\in \mathbb Z$, we say that $\varphi$ has degree $q$.
\begin{corollary} The Lie superalgebra $W(m+n, \underline t)$ is restricted if and only if $\underline t=\underline 1$.
\end{corollary}
\begin{proof} If $\t=\underline 1$, then  $W(m+n, \t)$ is restricted by the above lemma.\par
If $W(m+n, \t)$ is restricted, then, for each $1\leq i\leq m$, the mapping $\text{ad} d_i^{[p]}=(\text{ad} d_i)^p$ has degree $-p$, implying that $d_i^{[p]}\in W(m+n, \t)_{-p}=0$.  It follows that $$0=(\text{ad} d_i)^p x^{(\tau)} d_i=x^{(\tau-p\e_i)}d_i,$$ implying that $t_i=1$ and hence $\t=\underline 1$.
\end{proof}
\subsection{The derivation algebra of $W(m+n, \t)$}
In this subsection,  we determine the derivation algebra of the Lie superalgebra $W(m+n, \t)$ for $m\geq 2$ and $n\geq 2$.\par
 For $1\leq i\leq m+n$, define the  linear mapping $\theta_i: A(m+n, \t)\longrightarrow A(m+n, \t)$ such that $$\theta_i (x^{(a)})=\begin{cases} x^{(a+\e_i)},&\text{if $i\leq m$ and $a+\e_i\leq \tau$}\\ (-1)^{|a>i|}x^{(a+\e_i)},&\text{if $i>m$ and $a+\e_i\leq \tau$}\\0, &\text{otherwise.}\end{cases}$$
\begin{lemma}
(1) Let $h\in A(m+n, \t)$. If $d_i^{p^{t_i}-1} (h)=0$ for $i\leq m$ or $d_i(h)=0$ for $i>m$, then $d_i\theta_i (h)=h$.\par
(2) For $i\neq j$, we have $d_i\theta_j-(-1)^{\bar d_i\bar d_j}\theta_j d_i=0$.
\end{lemma}
\begin{proof}(1) follows from a straightforward computation.\par
(2) We only prove the case $m<i<j\leq m+n$ and leave the remaining cases to the interested reader.\par
It suffices to show that $(d_i\theta_j-(-1)^{\bar d_i\bar d_j}\theta_j d_i)(x^{(a)})=0$ for all $0\leq a\leq \tau$. We may assume $a+\e_i\leq \tau$ and $a+\e_j\leq\tau$; that is, $a_i=a_j=0$. Then we have
$$
\begin{aligned}
(d_i\theta_j-(-1)^{\bar d_i\bar d_j}\theta_j d_i)(x^{(a)})=&(-1)^{|a>j|}d_i(x^{(a+\e_j)})+(-1)^{|a>i|}\theta_j(x^{(a-\e_i)})\\
=&(-1)^{|a>j|+|(a+\e_j)>i|}x^{(a-\e_i+\e_j)}+(-1)^{|a>i|+|(a-\e_i)>j|}x^{(a-\e_i+\e_j)}\\
=&[(-1)^{|a>j|+|a>i|+1}+(-1)^{|a>i|+|a>j|}]x^{(a-\e_i+\e_j)}\\
=&0,\\
\end{aligned}
$$
where the second last equality follows from the fact that the $(m+n)$-tuple $(a-\e_i)>j$ equals $a>j$. \end{proof}
\begin{lemma} Assume $1\leq k\leq m+n$.  Let $h_1, \dots, h_k$ be homogeneous elements in $A(m+n, \t)$ such that \par
(1) $d_i(h_j)-(-1)^{\bar d_i\bar d_j}d_j(h_i)=0$, $i\neq j$,\par
(2) $d_i^{p^{t_i}-1}(h_i)=0$ for $i\leq m$ and $d_i(h_i)=0$ for $i>m$.\par
Then there exists a homogeneous element $h\in A(m+n, \t)$ such that $d_i(h)=h_i$ for all $1\leq i\leq k$.
\end{lemma}
\begin{proof} We proceed with induction on $k$. For $k=1$, assume $h_1$ satisfies $$d_1^{p^{t_1}-1}(h_1)=0.$$ Let $h=\theta_1(h_1)$. Then we have $d_1(h)=d_1\theta_1(h_1)=h_1$ by the above lemma.\par
For $k>1$, by induction hypothesis, there is a homogeneous element $$f\in A(m+n, \t)$$ such that $d_i(f)=h_i$ for all $1\leq i\leq k-1$. Set $h=f+\theta_k (h_k-d_k(f))$. Then we have, for $1\leq i\leq k-1$,
$$\begin{aligned} d_i(h)=& h_i+d_i\theta_k(h_k-d_k(f))\\
=&h_i+(-1)^{\bar d_i\bar d_k}\theta_kd_i(h_k-d_k(f))\\
=&h_i+(-1)^{\bar d_i\bar d_k}\theta_k(d_i(h_k)-(-1)^{\bar d_i\bar d_k}d_kd_i(f))\\
=&h_i+(-1)^{\bar d_i\bar d_k}\theta_k(d_i(h_k)-(-1)^{\bar d_i\bar d_k}d_k(h_i))\\
=&h_i.
\end{aligned}
$$
Meanwhile, using assumption we obtain  $d_k^{p^{t_k}-1}(h_k-d_k(f))=0$ if $k\leq m$, and,  $d_k(h_k-d_k(f))=0$ if $k>m$. Then,  by the preceding lemma, we have $$d_k\theta_k(h_k-d_k(f))=h_k-d_k(f),$$ which gives $$d_k(h)=d_k(f)+d_k\theta_k(h_k-d_k(f))=d_k(f)+h_k-d_k(f)=h_k,$$ as desired.\par
To show that $h$ is homogeneous if $k>m$, we use assumption (1) to get $$d_1(h_k)-d_k(h_1)=0,$$ which implies that
$\bar h_k=\bar h_1+\bar 1$. Since $d_1(f)=h_1$, we have $\bar f=\bar h_1$. Thus, we obtain
$$\bar h_k=\bar h_1+\bar 1=\bar f+\bar 1=\overline{d_k(f)};
$$
therefore, $h_k-d_k(f)$ is a homogeneous element such that $\overline{h_k-d_k(f)}=\bar f+\bar 1$. It follows that
$h=f+\theta_k (h_k-d_k(f))$ is homogeneous. This completes the proof.
\end{proof}

\begin{proposition} Let $\varphi\in \text{Der}(W(m+n,\t))$ be a homogeneous element  of degree $q\geq 0$. Then there is a homogeneous element $e\in W(m+n, \t)_q$ such that $\varphi=\text{ad} e$.
\end{proposition}
\begin{proof} For each $1\leq k\leq m+n$,  write $\varphi (d_k)=\sum_{i=1}^{m+n} f_{ik} d_i$ with $f_{ik}\in A(m+n, \t)$. Since $\varphi$ is homogeneous, so is each $f_{ik}$.
 Then we have, for $1\leq k, l\leq m+n$,  $$\begin{aligned}
0=&\varphi([d_k, d_l])\\
=&[\varphi (d_k), d_l]+(-1)^{\bar\varphi\bar d_k}[d_k, \varphi (d_l)]\\
=&[\sum_{i=1}^{m+n} f_{ik} d_i, d_l]+(-1)^{\bar \varphi\bar d_k}[d_k, \sum_{i=1}^{m+n}f_{il}d_i]\\
=&\sum_{i=1}^{m+n}-(-1)^{\overline{\varphi (d_k)}\bar d_l}d_l(f_{ik})d_i+\sum_{i=1}^{m+n}(-1)^{\bar \varphi\bar d_k}d_k(f_{il})d_i\\
=&\sum_{i=1}^{m+n}[(-1)^{\bar \varphi\bar d_k}d_k(f_{il})-(-1)^{\bar \varphi\bar d_l+\bar d_k\bar d_l}d_l(f_{ik})]d_i,
\end{aligned}$$
 from which we obtain, for each $1\leq i\leq m+n$, $$(-1)^{\bar \varphi\bar d_k}d_k(f_{il})-(-1)^{\bar d_k\bar d_l}(-1)^{\bar \varphi\bar d_l}d_l(f_{ik})=0$$ and hence $$d_k((-1)^{\bar \varphi\bar d_l}f_{il})-(-1)^{\bar d_k\bar d_l}d_l((-1)^{\bar \varphi\bar d_k}f_{ik})=0;$$ therefore,  the elements $(-1)^{\bar \varphi\bar d_1}f_{i1}, \dots, (-1)^{\bar \varphi\bar d_{m+n}}f_{i,m+n}$ satisfy Lemma 3.4(1).\par
 We claim that these elements also satisfies Lemma 3.4(2). If $k\leq m$, since $\bar d_k=\overline{\text{ad} d_k}=\0$, we obtain $[\varphi, \text{ad} d_k]=\text{ad} \varphi(d_k)$,    using which and $(\text{ad} d_k)^{p^{t_k}}=0$ we have $$\begin{aligned}
0=&-[(\text{ad} d_k)^{p^{t_k}}, \varphi]\\
=&-\underset{p^{t_k}\ \text{times}}{\underbrace{[\text{ad} d_k, [\text{ad} d_k,\dots, [\text{ad} d_k}}, \varphi]\dots ]]\\
=&\underset{p^{t_k}-1\ \text{times}}{\underbrace{[\text{ad} d_k, \dots, [\text{ad} d_k}}, \text{ad} \varphi(d_k)]\dots ]\\
=&\text{ad}[(\text{ad} d_k)^{p^{t_k}-1} (\varphi (d_k))].
\end{aligned}$$
Since the Lie superalgebra $W(m+n, \t)$ is simple, we obtain $(\text{ad} d_k)^{p^{t_k}-1} (\varphi (d_k))=0$, implying that $d_k^{p^{t_k}-1}(f_{ik})=0$ for each $i$. \par
If $k>m$, we have $$\begin{aligned}
0=&\varphi ([d_k, d_k])\\
=&[\varphi(d_k), d_k]+(-1)^{\bar \varphi\bar d_k}[d_k, \varphi (d_k)]\\
=&[\varphi(d_k), d_k]-(-1)^{\bar\varphi\bar d_k+\bar d_k\overline{\varphi(d_k)}}[\varphi (d_k), d_k]\\
=&(1-(-1)^{\bar d_k})[\varphi (d_k), d_k]\\
=&2[\varphi (d_k), d_k].
\end{aligned}$$
Thus, we have $[\varphi (d_k), d_k]=0$ and hence $$0=[d_k, \sum_{i=1}^{m+n} f_{ik}d_i]=\sum_{i=1}^{m+n} d_k(f_{ik})d_i,$$ implying that $d_k(f_{ik})=0$ for each $i$. This establishes the claim.\par
By Lemma 3.4, for each $1\leq i\leq m+n$, there is a homogeneous element  $g_i\in A(m+n, \t)$ such that $d_k(g_i)=(-1)^{\bar \varphi\bar d_k}f_{ik}$ for all $k$. Then we have $$
\begin{aligned} \varphi (d_k)=&\sum_{i=1}^{m+n} f_{ik}d_i\\ =&\sum_{i=1}^{m+n}(-1)^{\bar \varphi\bar d_k}d_k(g_i)d_i\\ =&(-1)^{\bar\varphi\bar d_k}[d_k, \sum_{i=1}^{m+n} g_id_i].\end{aligned}$$ Set $e'=:-\sum_{i=1}^{m+n} g_id_i$. Note that, for each $i$,  $$\bar g_i+\bar d_i=(\bar f_{ik}-\bar d_k)+\bar d_i=(\bar f_{ik}+\bar d_i)-\bar d_k=\overline{\varphi (d_k)}-\bar d_k=\bar \varphi.$$ Then $e'$ is homogeneous and $\bar e'=\bar \varphi$. From above we have $$\varphi (d_k)=-(-1)^{\bar\varphi\bar d_k}[d_k, e']=-(-1)^{\bar e'\bar d_k}[d_k, e']=[e', d_k]$$ for all $1\leq k\leq m+n$.\par
We decompose $e'=\sum_{j=-1}^s e'_j$, $e'_j\in W(m+n, \t)_j$, where $s=|\tau|-1$. Then $[e'_j, d_k]\in W(m+n, \t)_{j-1}$. Since $\varphi (d_k)\in W(m+n, \t)_{q-1}$, we obtain $\varphi (d_k)=[e'_q, d_k]$, $1\leq k\leq m+n$. \par

 Put $\psi=:\varphi-\text{ad} e$, $e=:e'_q$. Then $\psi (W(m+n, \t)_{-1})=0$. Let $$j=\text{max}\{k|\psi (W(m+n, \t)_i)=0 \ \text{for all}\  -1\leq i\leq k\}.$$
 If $j<|\tau|-1$, then we have $$0=\psi ([W(m+n, \t)_{-1}, W(m+n, \t)_{j+1}])=[W(m+n, \t)_{-1}, \psi (W(m+n, \t)_{j+1})].$$ From the proof of Theorem 2.13, we obtain $\psi (W(m+n, \t)_{j+1})\subseteq W(m+n, \t)_{-1}$. Since $\psi$ is of the degree $q$, we have $\psi (W(m+n, \t)_{j+1})\subseteq W(m+n, \t)_{j+1+q}$. Then we get $j+1+q=-1$ and as $q\geq 0$ we have reached a contradiction.  Thus, we must have $j=|\tau|-1$ and hence $\varphi=ad e$, as desired. This completes the proof.
\end{proof}
Let $$\mathfrak h=\langle x_id_i|1\leq i\leq m+n\rangle\subseteq W(m+n, \t)_0.$$ Then $\mathfrak h\subseteq W(m+n, \t)_{\0}$ and $\mathfrak h$ is a torus (\cite[Section 2.4]{sf}).   Since $$\text{ad} \mathfrak h\subseteq \text{Der} (W(m+n, \t))_{\0},$$ and $[\delta , \text{ad} x]=\text{ad} \delta (x)$ for any homogeneous elements $\delta \in\text{Der} (W(m+n, \t))$ and $x\in W(m+n, \t)$,  we have $$[\text{ad} \mathfrak h, \text{Der}(W(m+n, \t))_{\bar i}]\subseteq \text{Der} (W(m+n, \t))_{\bar i}\ \text{for each }\  \bar i\in \mathbb Z_2.$$
\begin{lemma}
For every $x\in \mathfrak h$, the adjoint action of $\text{ad} x$ on $\text{Der} (W(m+n, \t))$ is semisimple.
\end{lemma}
\begin{proof} Since  $\text{ad} x$ acts  semisimplely  on $W(m+n, \t)$, it also acts semisimplely  on $W(m+n, \t)^*$ with the induced action. By \cite[Ex 3. Section 1.2]{sf}, we have an isomorphism of modules for the Lie algebra $\text{ad} \mathfrak h$: $$\text{Hom}_{\mathbb F}(W(m+n, \t), W(m+n, \t))\cong W(m+n, \t)^*\otimes W(m+n, \t).$$  Then $\text{ad} x$ acts semisimplely on  $\text{Hom}_{\mathbb F}(W(m+n, \t), W(m+n, \t))$ and,  with this action, $\text{Der}(W(m+n, \t))$ is an invariant subspace;  hence the lemma follows.
\end{proof}

Note that if $\underline t'<\t$, the Lie superalgebra $W(m+n, \underline t')$ is a subalgebra of the Lie superalgebra $W(m+n, \t)$. Then the following lemma follows almost verbatim from the proof of \cite[Lemma 5.2.6 (1)]{st}.
\begin{lemma} Let $M=M_{\0}\oplus M_{\1}$ be a subalgebra of the Lie superalgebra $W(m+n, \t)$ with $\underline 1< \t$, and let $\underline 1\leq \underline t'<\t$. If $W(m+n, \underline t')+\mathbb Fx^{(p^{t'_i}\e_i)}d_j\subseteq M$ for some $i\leq m$ and some $j$, then $W(m+n, \underline t'+\e_i)\subseteq W(m+n, \t)$.
\end{lemma}

 Since $\text{ad}\mathfrak h$ is abelian, by Lemma 3.6 we obtain, for each $\bar i\in \mathbb Z_2$,  $$\text{Der}(W(m+n, \t))_{\bar i}=\oplus _{\mu\in (\text{ad} \mathfrak h)^*} \text{Der} (W(m+n, \t))_{\bar i, \mu},$$
 where $$\text{Der}  (W(m+n, \t))_{\bar i, \mu}=\{\delta\in \text{Der} (W(m+n, \t))_{\bar i}|[\text{ad} x, \delta]=\mu (\text{ad} x)\delta \ \text{for all} \ x\in \mathfrak h\}.$$
 If $\mu=0$, then $[\text{ad} \mathfrak h, \d]=0$ for every $\d\in \text{Der} (W(m+n, \t))_{\bar i, \mu}$.  If $\mu\neq 0$, there is $x\in \mathfrak h$ such that $\mu (\text{ad} x)\neq 0$, then we have $[\text{ad} x, \d]=\mu (\text{ad} x) \d$ and hence $$\d\in [\text{ad}\mathfrak h, \text{Der} (W(m+n, \t))_{\bar i}].$$ Thus, we obtain the following conclusion.
 \begin{lemma}
 $$\text{Der} (W(m+n, \t))_{\bar i}=C_{\text{Der}(W(m+n, \t))_{\bar i}}(\text{ad} \mathfrak h)+[\text{ad}\mathfrak h, \text{Der}(W(m+n, \t))_{\bar i}].$$
 \end{lemma}
 \begin{lemma}$$[\text{ad} \mathfrak h, \text{Der} (W(m+n, \t))_{\bar i}]\subseteq (\text{ad} W(m+n, \t))_{\bar i}\subseteq \text{ad} W(m+n, \t)_{\bar i}.$$ \end{lemma}
 \begin{proof} It suffices to prove the last inclusion. Let $x\in W(m+n, \t)$ such that $$\text{ad} x\in (\text{ad}W(m+n, \t))_{\bar i}$$ for some $\bar i\in \mathbb Z_2$. Write $x=x_{\bar i}+x_{\bar i+\bar 1}$. Then we have
  $$[x, y]=[x_{\bar i}, y]+[x_{\bar i+\bar 1}, y]\in W(m+n, \t)_{\bar i+\bar j}$$ for all $y\in W(m+n, \t)_{\bar j}$ and $\bar j\in \mathbb Z_2$. Thus, we have $[x_{\bar i+\bar 1}, y]=0$ for all $y\in W(m+n, \t)_{\bar j}$ and $\bar j\in\mathbb Z_2$, implying that $[x_{\bar i+\bar 1}, W(m+n, \t)]=0$. Since the Lie superalgebra $W(m+n, \t)$ is simple, we have $x_{\bar i+\bar 1}=0$; therefore, we have $x\in W(m+n, \t)_{\bar i}$.\par
  \end{proof}
Since $W(m+n, \t)$ is $\mathbb Z$-graded, so is the derivation algebra $\text{Der}(W(m+n, \t))$.
\begin{lemma}Let $\varphi\in  \text{Der} (W(m+n, \t))_{\bar i}$ be a derivation of degree $k$. Then there is a homogeneous element $e\in W(m+n, \t)_k$ with $\bar e=\bar i$ such that  $\varphi (x)=[e_k, x]$ for all $x\in \mathfrak h$.
\end{lemma}
\begin{proof}
By Lemma 3.8 and Lemma 3.9, there is $e'\in W(m+n, \t)_{\bar i}$ such that $$[\varphi -\text{ad} e', \text{ad} \mathfrak h]=0.$$ Thus, we have $[\varphi -\text{ad} e', \text{ad} x]=0$, and hence $\text{ad} \varphi (x)-\text{ad} [e', x]=0$ for every $x\in \mathfrak h$. Since the Lie superalgebra $W(m+n, \t)$ is simple, we obtain $\varphi (x)=[e', x]$. Write $e'=\sum _{j=-1}^s e'_i$ with $e'_j\in W(m+n, \t)_j\cap W(m+n, \underline t)_{\bar i}$. Let $e=e'_k$.  Then we have $\varphi (x)=[e, x]$ for all $x\in \mathfrak h$.
\end{proof}
For a $\mathbb Z$-graded Lie superalgebra  $L=\oplus _{i=-r}^s L_i$,\ $r,s>0$, set $$L^+=:\sum_{i>0} L_i, \ \ L^-=:\sum_{i<0}L_i.$$
\begin{lemma} Let $L=\oplus _{i=-r}^s L_i$ be a finite dimensional $\mathbb Z$-graded simple Lie superalgebra. Then $C_{L_{s-1}}(L_1)=0$.
\end{lemma}
\begin{proof} Put $V=C_{L_{s-1}}(L_1)$. For any $x\in L_0$, since $[x, L_1]\subseteq L_1$,  we have $$[[x, V], L_1]\subseteq [[x, L_1], V]+[x, [V, L_1]]=0,$$ and hence, $[x, V]\subseteq V$, so that $[L_0, V]\subseteq V$. If $i>1$, then  $[L_i, V]=0$. Hence, together with $[L_1, V]=0$,  we obtain $[L_0+L^+, V]\subseteq V$. Since $U(L^-)V\subseteq \sum_{j\leq s-1}L_j$,  we have $U(L)V\subseteq \sum_{j\leq s-1}L_j$. If $V\neq 0$, then $U(L)V$ is a nonzero ideal of $L$, contradicting the simplicity of $L$. Thus, we get $V=0$.

\end{proof}
\begin{lemma} Let $L=\oplus _{i=-r}^s L_i$ be a  finite dimensional $\mathbb Z$-graded simple Lie superalgebra. Assume $L_i=[L_{-1}, L_{i+1}]$ for all $-1\leq i\leq s-1$. Let $M$ be a  subalgebra of $L$ generated by $L_{-1}\oplus L_1$. If $M\cap L_{s-1}\neq 0$, then $M=L$.
\end{lemma}
\begin{proof}First, we claim that $L_s$ is a simple $L_0$-module with the adjoint action. Let $V\subseteq L_s$ be a nonzero $L_0$-submodule. Then by a similar argument as that used in the above lemma, we obtain that $U(L^-)V$ is a nonzero ideal of $L$ such that $U(L^-)V\cap L_s=V$. Then the simplicity of $L$ shows that $U(L^-)V =L$, implying that $V=L_s$ and hence $L_s$ is simple as $L_0$-module.\par
Since $C_{L_{s-1}}(L_1)=0$ by the preceding lemma, we have $$0\neq [M\cap L_{s-1}, L_1]\subseteq M\cap L_s.$$  Then $M\cap L_s$ is a $L_0$-submodule of $L_s$ and hence equals $L_s$. This gives $L_s\subseteq M$, implying that $L=M$, as desired.
\end{proof}
\begin{lemma} Assume $m\geq 2$ and $n\geq 2$. Then the Lie superalgebra $W(m+n, \underline 1)$ is generated by $W(m+n, \underline 1)_{-1}\oplus W(m+n, \underline 1)_1$.
\end{lemma}
\begin{proof} We denote $W(m+n,\underline 1)$ with $m=0$ by $W(n)$. For $n\geq 2$, a similar argument as that used in the proof of Theorem 2.13 shows that $W(n)$ is simple Lie superalgebra. \par
We claim that $W(n)$ is generated by $W(n)_{-1}\oplus W(n)_1$. For $n=2$, since $W(2)=\oplus_{i=-1}^1 W(2)_i$, the claim  clearly holds.  Assume $n\geq 3$.  Let $M\subseteq W(n)$ be the subalgebra generated by $W(n)_{-1}\oplus W(n)_1$. If $n=3$, we have $$x^{(\e_1+\e_2)}d_n\in W(n)_1\subseteq M.$$ If $n>3$, since $x^{(\e_1+\e_2)}d_n, x^{(\e_3+\e_n)}d_n\in W(n)_1$, we have $$[x^{(\e_1+\e_2)}d_n, x^{(\e_3+\e_n)}d_n]=x^{(\e_1+\e_2+\e_3)}d_n\in M,$$ and hence $x^{(\e_1+\e_2+\cdots +\e_{n-1})}d_n\in M$ by induction.
 Note that $s=n-1$ is the maximal integer such that $W(n)_s\neq 0$. Then we have $M\cap W(n)_{s-1}\neq 0$. By Lemma 3.12, we obtain $M=W(n)$,  as claimed.\par
Since $m\geq 2$, by \cite[Theorem 4.7.4]{sf}, the Lie algebra  $W(m+0, \underline 1)$ is generated by $W(m+0, \underline 1)_{-1}\oplus W(m+0, \underline 1)_1$.\par
Both $W(n)$ and $W(m+0, \underline 1)$ may be viewed as subalgebras of $W(m+n, \underline 1)$. In particular, every element $x^{(\e_{i_1}+\cdots+\e_{i_s})}d_i\in W(n)$, $1\leq i_1<\cdots <i_s\leq n$, $1\leq i\leq n$, is viewed as the element
$x^{(\e_{m+i_1}+\cdots +\e_{m+i_s})}d_{m+i}\in W(m+n, \underline 1)$; every element $x^{(a)}d_j\in W(m+0, \underline 1)$, $a=(a_1, \dots, a_m), 0\leq a_i\leq p-1, 1\leq j\leq m$, is viewed as $x^{(a'_{ev})}d_j\in W(m+n, \underline 1)$, where $a'=(a_1, \dots, a_m, 0,\dots, 0)\in \mathbf N^{m+n}$.
  \par
 Now let $V$ be the subalgebra of the Lie superalgebra $W(m+n, \underline 1)$ generated by $W(m+n, \underline 1)_{-1}\oplus W(m+n, \underline 1)_1$. By above discussion, we have $W(n)\subseteq V$ and $W(m+0, \underline 1)\subseteq V$. \par
 For each $0\leq a\leq \tau$, since $x^{(a_{od})} d_{m+n}\in W(n)\subseteq  V$ and $$x_{m+n}d_i\in W(m+n, \underline 1)_0\subseteq V$$ for any $i\leq m$,    we have $x^{(a_{od})}d_i=[x^{(a_{od})}d_{m+n}, x_{m+n}d_i]\in V\  \text{for any}\ \ i\leq m$.
   Then we obtain $$[x^{(\tau_{od})}d_1, x^{(\tau_{ev})} d_1]=x^{(\tau-\e_1)}d_1\in V\cap W(m+n, \underline 1)_{|\tau|-2},$$ and hence $V\cap W(m+n, \underline 1)_{|\tau|-2}\neq 0$,  implying  $V=W(m+n, \underline 1)$ by Lemma 3.12.
   This completes the proof.
\end{proof}
Now we are ready to prove the following theorem.
\begin{theorem} Assume $m\geq 2$ and $n\geq 2$. Then we have
$$\text{Der} (W(m+n, \t))\cong W(m+n, \t)\oplus \sum_{i=1}^m\sum_{0<j_i<t_i} {\mathbb F} d_i^{p^{j_i}}.$$
\end{theorem}
\begin{proof}
Let $\varphi\in \text{Der} (W(m+n, \t))_{\bar i}$, $\bar i\in \mathbb Z_2$. Since $W(m+n, \t)$ is $\mathbb Z$-graded, so is $\text{Der}(W(m+n, \t))$. Thus, we may assume $\varphi$ is of degree $q\in \mathbb Z$. The case $q\geq 0$ follows immediately from Proposition 3.5. \par
Assume  $q<0$. By Lemma 3.10, there is a homogeneous element $$e_q\in W(m+n, \t)_q,\  \overline{e_q}=\bar\varphi,$$  such that $(\varphi -ad e_q)(\mathfrak h)=0$. Set $\tilde \varphi=:\varphi -\text{ad} e_q$. Then $$\tilde\varphi (W(m+n, \t)_{-1})\subseteq W(m+n, \t)_{q-1}=0.$$
For every $x\in W(m+n,\underline 1)\subseteq W(m+n, \t)$, we have $(\text{ad} d_i)^p(x)=0$ for all $i\leq m$. It follows that $$W(m+n, \underline 1)=\cap_{i=1}^m \text{ker} (\text{ad} d_i)^p.$$ Since $\tilde\varphi (W(m+n, \t)_{-1})=0$, we have for all $x\in W(m+n, \underline t)$ and $i\leq m$  that $$\tilde\varphi ([d_i, x])=(-1)^{\bar d_i\bar{\varphi}}[d_i, \tilde\varphi(x)]=[d_i, \tilde\varphi(x)],$$ and hence $$(\text{ad} d_i)^p\tilde\varphi (x)=[d_i,\dots, [d_i, \tilde\varphi (x)]\dots ]=\tilde\varphi([d_i, \dots [d_i, x]\dots ])=\tilde\varphi ((\text{ad} d_i)^p(x)),$$ implying that $\tilde\varphi (\text{ker}(\text{ad} d_i)^p)\subseteq \text{ker}(\text{ad} d_i)^p$ and hence $\tilde\varphi (W(m+n, \underline 1))\subseteq W(m+n, \underline 1)$; therefore,  the restriction of $\tilde\varphi$ on $W(m+n, \underline 1)$ is a derivation.\par
Let $\hbar=:\sum_{k=1}^{m+n}x_kd_k\in \mathfrak h$. It is easy to see that $[\hbar, x]=ix$ for any $$x\in W(m+n, \t)_i,\ -1\leq i\leq |\tau|-1.$$ Since $\tilde\varphi (\hbar)=0$, we have $$i\tilde\varphi (x)=\tilde\varphi ([\hbar, x])=[\hbar, \tilde\varphi (x)]=(i+q)\tilde\varphi (x)$$ for any $x\in W(m+n, \t)_i$.  Thus, if $\tilde\varphi \neq 0$, then we get $i\cong i+q (\text{mod} p)$,  so that $q$ is divisible by $p$. Since $W(m+n, \t)_i=0$ for $i<-1$ and $\tilde\varphi$ is of degree $q$, we have $\tilde\varphi (W(m+n, \t)_i)=0$ for $i\leq p-2$.
 Then we get $\tilde\varphi (W(m+n, \underline 1))=0$ by Lemma 3.13.\par
 Let $\underline 1\leq \underline k\leq \t$ be a maximal $m$-tuple such that $W(m+n, \underline k)\subseteq \text{ker}\tilde\varphi$. If $\underline k=\t$, then the lemma follows.\par
  Suppose $\underline k<\t$. Let $i\leq m$  such that $k_i<t_i$ and let $u=:x^{(p^{k_i}\e_i)}d_i$. Then Lemma 3.7 shows that $u\notin \text{ker}\tilde\varphi$.
 Since $$[u, W(m+n, \underline 1)_{-1}]\subseteq W(m+n, \underline k)\subseteq \text{ker} \tilde\varphi, $$ together with $\tilde\varphi (W(m+n, \underline 1))=0$, we have $[\tilde\varphi (u), W(m+n, \underline 1)_{-1}]=0$. By the proof of Theorem 2.13, we obtain  $\tilde\varphi (u)\in W(m+n, \underline t)_{-1}$.\par
  Assume $\tilde\varphi (u)=\sum_{j=1}^{m+n} c_j d_j,\ c_i\in\mathbb F$. Since $\tilde\varphi (\mathfrak h)=0$ and $\mathfrak h\subseteq W(m+n, \t)_{\0}$,  we have $$\tilde\varphi ([h, u])=[h, \tilde\varphi (u)]=[h, \sum_{j=1}^{m+n} c_j d_j] \ \text{for all} \ h\in \mathfrak h.$$  A straightforward  computation shows that $$[h, u]=-\bar\e_i (h) u\ \text{for all} \ h\in \mathfrak h, $$   where $\bar\e_i\in \mathfrak h^*$ is defined by $\bar\e_i (x_jd_j)=\delta_{ij}$, $1\leq j\leq m+n$,  which implies that $c_j=0$ for $j\neq i$ and hence $\tilde\varphi (u)=c_id_i$.\par
Set $\tilde\varphi_1=:\tilde\varphi-c_i\text{ad} d_i^{p^{k_i}}$. Then we have $\tilde\varphi_1(W(m+n, \underline k))=0$ and also $\tilde\varphi_1 (u)=0$;  hence we obtain $W(m+n, \underline k+\e_i)\subseteq \text{ker} \tilde\varphi _1$ by Lemma 3.7.\par Note that $\tilde\varphi _1(\mathfrak h+W(m+n, \t)_{-1})=0$. Thus, continue this process, ultimately we will have $\tilde \varphi_s$ for some $s\geq 1$ such that $W(m+n, \t)\subseteq \text{ker}\tilde\varphi_s$. In addition, $\tilde \varphi_s$ can be written as  $$\tilde\varphi_s=\tilde\varphi-\sum_{i\leq m, 1\leq l_i<t_i} c_{i, l_i}\text{ad} d_i^{p^{l_i}}, c_{i, l_i}\in \mathbb F,$$
which implies that $$\varphi=\text{ad} e_q+\sum_{i\leq m, 1\leq l_i<t_i} c_{i, l_i}\text{ad} d_i^{p^{l_i}}.$$ This completes the proof.
\end{proof}

\subsection{$p$-envelops of $W(m+n, \t)$}
In this subsection, we determine the restricted hull of $W(m+n, \t)$ with the assumption $m\geq 2$ and $n\geq 2$.\par
Let $L=L_{\0}\oplus L_{\1}$ be a restricted Lie superalgebra and  $L'=L'_{\0}\oplus L'_{\1}$ be a subalgebra of $L$. The intersection of all restricted subalgebras of $L$ containing $L'$ is denoted by $L'_p$ and referred to as the $p$-subalgebra generated by $L'$. Let $(L'_{\0})_p$ denote the $p$-subalgebra of  $L_{\0}$ generated by $L'_{\0}$ (see \cite[Section 2.1]{sf}). Then it is easy to see that $L'_p=(L'_{\0})_p\oplus L'_{\1}$.
\begin{definition} Let $L=L_{\0}\oplus L_{\1}$ be a Lie superalgebra. A triple $(G, [p], \iota)$ consisting of a restricted Lie superalgebra $(G, [p])$ and an even  homomorphism of Lie superalgebras $\iota: L\longrightarrow G$ is called a $p$-envelope of $L$ if $\iota$ is injective and $\iota(L)_p=G$.
\end{definition}
If $L$ is finite dimensional,  a finite dimensional $p$-envelope  of $L$ with the minimal dimension is called a minimal $p$-envelope of $L$.\par Let $L$ be a finite dimensional Lie superalgebra and  let $(G, [p], \iota)$ be a $p$-envelope of $L$. By \cite[Theorem 2.5.8]{sf}, $G_{\0}$ contains a minimal $p$-envelope of $L_{\0}$, denoted $G_{\0}'$. Since each $x\in G'_{\0}$ can be written as  $$x=\sum_{ k_i\geq 0} x_i^{[p]^{k_i}}, \  x_i\in \iota (L_{\0}),$$  it follows that $G_{\0}'\oplus\iota (L_{\1})$ is a restricted subalgebra of  $G$ containing $\iota(L)$.\par We claim that $G_{\0}'\oplus \iota(L_{\1})$ is a minimal $p$-envelope of $L$. Let $H=H_{\0}+H_{\1}$ be a minimal $p$-envelope of $L$. Then $H_{\0}$ is a $p$-envelope of $L_{\0}$, hence we have $\text{dim} H_{\0}\geq \text{dim} G_{\0}'$ by \cite[Theorem 2.5.8(2)]{sf}, implying that $\text{dim}H\geq \text{dim}(G_{\0}'\oplus \iota (L_{\1}))$, forcing $\text{dim}H=\text{dim}(G_{\0}'\oplus \iota (L_{\1})$), which establishes the claim.\par Thus, each finite dimensional $p$-envelope of $L$ contains a minimal $p$-envelope of $L$.\par

Set $$\bar W=:W(m+n, \t)\oplus \sum_{i=1}^m\sum_{1\leq j_i<t_i} \mathbb F d_i^{p^{j_i}}\subseteq \text{Der} (A(m+n, \t)).$$  Assume $m\geq 2$ and $n\geq 2$. By Theorem 3.14, $$\text{ad}: \bar W\longrightarrow \text{Der}(W(m+n, \underline t))$$ is an epimorphism of Lie superalgebras. It is clear that the mapping $\text{ad}$ is even. Since the Lie superalgebra $W(m+n, \t)$ is simple, the restriction of $\text{ad}$ to $W(m+n, \underline t)$:
$$\text{ad}: W(m+n, \t)\longrightarrow \text{Der} (W(m+n, \t))$$ is an even monomorphism.  Then $\text{Der} (W(m+n, \t))$ contains a $p$-envelope and hence a minimal $p$-envelope $G$ of $W(m+n, \t)$.  It follows that $$\text{dim} G\leq \text{dim}\text{Der}(A(m+n, \t))\leq \text{dim} \bar W.$$  \par
\begin{lemma} Let $\delta\in \text{Der}(A(m+n, \underline t))_{\bar i}$ for some $\bar i\in \mathbb Z_2$, and let $x^{(a)}d_j\in W(m+n, \underline t)$. Then we have
$$ [\delta , x^{(a)}d_j]=\delta (x^{(a)})d_j +(-1)^{\bar \delta \overline{x^{(a)}}}x^{(a)}[\delta, d_j].
$$
\end{lemma}
\begin{proof} For any $u\in A(m+n,\underline t)$, we have
$$
\begin{aligned}
&[\delta, x^{(a)}d_j](u)\\
=&(\delta\circ x^{(a)}d_j-(-1)^{\bar\delta\overline{x^{(a)}d_j}}x^{(a)}d_j\circ \delta)(u)\\
=&\delta(x^{(a)}d_j(u))-(-1)^{\bar\delta\overline{x^{(a)}d_j}}x^{(a)}d_j(\delta (u))\\
=&\delta (x^{(a)})d_j(u)+(-1)^{\bar\delta\overline{x^{(a)}}}x^{(a)}\delta (d_j(u))-(-1)^{\bar \delta\overline{x^{(a)}d_j}}x^{(a)}d_j(\delta (u))\\
=&\delta (x^{(a)})d_j(u)+(-1)^{\bar\delta\overline{x^{(a)}}}x^{(a)}[\delta, d_j](u)\\
=&(\delta (x^{(a)})d_j+(-1)^{\bar\delta\overline{x^{(a)}}}x^{(a)}[\delta, d_j])(u).
\end{aligned}
$$
Then the lemma follows.
\end{proof}
Recall that the $p$-mapping in $\text{Der}(A(m+n, \underline t))$ is the $p$-th power.
Let $W_p$ be the $p$-subalgebra of the Lie superalgebra  $\text{Der}(A(m+n, \underline t))$ generated by $W(m+n, \underline t)$. Then $W_p$ is a $p$-envelope of $W(m+n, \underline t)$; hence $W_p$ contains a minimal $p$-envelope $(W', [p]')$ of $W(m+n, \underline t)$.\par
 For any $x\in W(m+n, \underline t)_{\0}$, we have $\text{ad} x^{[p]'}=(\text{ad} x)^p=\text{ad} x^p$, implying that $[x^{[p]'}-x^p, W(m+n, \underline t)]=0$. Let $\delta=x^{[p]'}-x^p\in \text{Der}(A(m+n, \underline t))_{\0}$. By Lemma 3.16, we obtain $\delta (x^{(a)})d_j=0$ for any $a\leq \tau$ and $1\leq j\leq m+n$, implying that
$\delta=0$. It follows that $d_i^{p^k}\in W'$ for all $i\leq m$ and $k<t_i$. Thus, we get $\bar W\subseteq W'$. Since $\text{dim}W'=\text{dim}G\leq \text{dim}\bar W$, we obtain $W'=\bar W$; therefore,
$\bar W$ is a minimal $p$-envelope of $W(m+n, \underline t)$ contained in $\text{Der}(A(m+n, \underline t))$. We call $\bar W$ the {\sl restricted hull} of $W(m+n, \t)$.\par
 Keeping the assumption $m\geq 2$ and $n\geq 2$, in the following we will study the restricted simple modules for the restricted Lie superalgebra $\bar W$. For brevity,  we denote the Lie superalgebra $W(m+n, \t)$  by $W$ and the superalgebra $A(m+n, \t)$  by $A$.
\section{de Rham complexes}
In this section, we  define the de Rham complex and the reduced de Rham complex, which are complexes of $\bar W$-modules. In particular, the reduced de Rham complex is  used to construct simple $\bar W$-modules in the next section.\par
\subsection{The exterior superalgebra $\wedge_A ^s(\Omega_1)$}
In this subsection,  we  define the superalgebra of differential forms on the superalgebra $A$ following \cite[p. 125]{bw}.  \par
Let $\Omega_1=\Omega_{1, \0}\oplus \Omega_{1, \1}$ such that, for $\bar i\in \mathbb Z_2$,
$$\Omega_{1, \bar i}=\{f\in \text{Hom}_{\mathbb F}(W, A)_{\bar i}| f(aD)=(-1)^{\bar a\bar f}a f(D), a\in A, D\in W\}.$$
 Then $\Omega_1$ is a left $A$-module defined by $(af)(D)=af(D)$, $a\in A, D\in W$. In fact, for any homogeneous elements $a, b\in A$ and $D\in W$, we have $$(af)(bD)=af(bD)=(-1)^{\bar b\bar f}abf(D)=(-1)^{\bar b\bar f+\bar b\bar a}b(af(D))=(-1)^{\bar b\ \overline{af}}b(af)(D),$$ implying that $af\in \Omega_1$.\par
 Note that $\Omega_1$ is  also a right $A$-module defined by $$(fa)(D)=f(aD),\  a\in A, f\in \Omega_1.$$ It follows that  $fa=(-1)^{\bar f\bar a}af$ for any homogeneous elements $a\in A$ and $f\in \Omega_1$. Since $(af)b=a(fb)$ for $a, b\in A$ and $f\in \Omega_1$,   $\Omega_1$ an $A$-bimodule.\par
Generally, since $A$ is supercommutative, each left $A$-module $M$ is a right $A$-module defined by $$ma=(-1)^{\bar a\bar m}am, a\in A, m\in M.$$ Besides, $M$ is then also an $A$-bimodule. Similarly, a right $A$-module is also a left $A$-module and hence an $A$-bimodule.  Thus, we do not distinguish left $A$-modules, right $A$-modules and  $A$-bimodules. Note that the right $A$-module $\Omega_1$ defined above agrees with the one induced from the left $A$-module $\Omega_1$.\par

 Note that $\text{Hom}_{\mathbb F}(W, A)$ is a $W$-module defined by (Ref. \cite[p. 40]{s})
$$(x\cdot f)(w)=x(f(w))-(-1)^{\bar x\bar f}f([x, w]),\  x, w\in W, f\in \text{Hom}_{\mathbb F}(W, A).$$
\begin{lemma} $\Omega_1$ is a $W$-submodule of $\text{Hom}_{\mathbb F}(W, A)$.
\end{lemma}
\begin{proof} Take homogeneous elements $x, D\in W, a\in A$, and $\varphi \in \Omega_1$. We have, by an argument similar to that used in the proof of Lemma 3.16,
$$[x, aD]=(x(a))D+(-1)^{\bar x\bar a}a[x, D],$$
using which we have
 $$
\begin{aligned}
(x\cdot \varphi)(aD)=&x(\varphi (aD))-(-1)^{\bar x\bar \varphi}\varphi ([x, aD])\\
=&x[(-1)^{\bar a\bar\varphi}a\varphi (D)]-(-1)^{\bar x\bar\varphi}\varphi((x(a))D+(-1)^{\bar x\bar a}a[x, D])\\
=&(-1)^{\bar a\bar\varphi}(x(a))\varphi (D)+(-1)^{\bar a\bar\varphi+\bar x\bar a}ax(\varphi (D))\\ &-(-1)^{\bar x\bar \varphi+\bar\varphi\ \overline{x(a)}}(x(a))\varphi (D)-(-1)^{\bar x\bar\varphi+\bar x\bar a+\bar a\bar\varphi}a\varphi ([x, D])\\
=&(-1)^{\bar a\ \overline{x\cdot\varphi}}ax(\varphi (D))-(-1)^{\bar a\ \overline{x\cdot\varphi}+\bar x\bar\varphi}a\varphi ([x, D])\\
=&(-1)^{\bar a\ \overline{x\cdot \varphi}}a(x(\varphi(D))-(-1)^{\bar x\bar\varphi}\varphi ([x, D]))\\
=&(-1)^{\bar a\ \overline{x\cdot \varphi}}a (x\cdot \varphi)(D),
\end{aligned}
$$
implying that $x\cdot \varphi\in \Omega_1$, as desired.

\end{proof}
Define the linear mapping $d: A\longrightarrow \Omega_1$ by $$(dx)(D)=(-1)^{\bar x\bar D}D(x), x\in A, D\in W.$$
For any homogeneous element $D\in W$, since $\overline{(dx)(D)}=\overline{D(x)}=\bar x+\bar D$,  we have $\overline{dx}=\bar x$. Thus,  $d$ is even.\par
 For any homogeneous elements $x,a\in A$ and $D\in W$, we have
$$ \begin{aligned}(dx)(aD)=&(-1)^{\bar x\overline{aD}}aD(x)\\=&(-1)^{\bar x\bar a}a(-1)^{\bar x\bar D}D(x)\\
=&(-1)^{\bar x\bar a}a(dx)(D)\\=&(-1)^{\overline{dx}\ \bar a}a(dx)(D),
\end{aligned}
$$
implying that $dx\in \Omega_1$, and hence $d$ is well defined.\par

By definition we have $(dx_i)(d_j)=(-1)^{\bar x_i\bar d_j}\delta _{ij}=(-1)^{\bar x_i}\delta_{ij}$.
\begin{proposition} $\Omega_1$ is a free $A$-module with basis $\{dx_1,\dots, dx_{m+n}\}$.
\end{proposition}
\begin{proof} Step 1: The  set $\{dx_1,\dots, dx_{m+n}\}$ is $A$-linearly independent.\par
Assume $\sum_{i=1}^{m+n} a_idx_i=0$, $a_i\in A$. Then we have $$0=(\sum_{i=1}^{m+n}a_idx_i)(d_j)=(-1)^{\bar x_j}a_j,$$ and hence $a_j=0$ for all $1\leq j\leq m+n$.\par
Step 2: $\Omega_1$ is generated by $dx_1,\dots, dx_{m+n}$ as an $A$-module.\par
For any homogeneous $f\in \Omega_1$, let $$f'=\sum_{i=1}^{m+n}(-1)^{\bar d_i}f(d_i)dx_i.$$ Since $\bar d_i=\bar x_i\in \mathbb Z_2$,  $f'$ is also homogenous with $\bar f=\bar f'$. Since $f(d_j)=f'(d_j)$ for all $1\leq j\leq m+n$,  we have $f(ad_j)=(-1)^{\bar a\bar f}af(d_i)=f'(ad_j)$ for every homogeneous element $a\in A$, and hence, $f(x)=f'(x)$ for every $x\in W$,  implying that $f=f'$.
\end{proof}
\begin{lemma} For $x^{(a)}d_i\in W$ and $1\leq j\leq m+n$, we have
$$
x^{(a)}d_i \cdot dx_j=\delta_{ij}\sum_{k=1}^{m+n}(-1)^{(|a_{od}|+1)\bar d_k}d_k(x^{(a)})dx_k.
$$
\end{lemma}

\begin{proof} Since  $\overline{x^{(a)}d_i}=(-1)^{|a_{od}|+\bar d_i}\in \mathbb Z_2$,  we have, for $1\leq k\leq m+n$,
$$
\begin{aligned}
(x^{(a)}d_i\cdot dx_j)(d_k)=&(x^{(a)}d_i\circ dx_j-(-1)^{(|a_{od}|+\bar d_i)\bar x_j}dx_j\circ \text{ad} x^{(a)} d_i)(d_k)\\
&(\text{using Lemma 2.12})\\
=&(-1)^{\bar x_j}\delta_{jk}x^{(a)}d_i(1)-(-1)^{(|a_{od}|+\bar d_i)\bar x_j}dx_j(-(-1)^{(|a_{od}|+\bar d_i)\bar d_k}d_k (x^{(a)})d_i)\\
=&(-1)^{(|a_{od}|+\bar d_i)(\bar x_j+\bar d_k)}dx_j(d_k(x^{(a)})d_i)\\
&(\text{using $(-1)^{\overline{d_kx^{(a)}}}=(-1)^{\bar d_k+\overline{x^{(a)}}}=(-1)^{\bar d_k+\overline{|a_{od}|}}=(-1)^{\bar d_k+|a_{od}|}$})\\
=&(-1)^{(|a_{od}|+\bar d_i)(\bar x_j+\bar d_k)+(\bar d_k+|a_{od}|)\bar x_j}d_k(x^{(a)})dx_j(d_i)\\
=&\delta_{ij}(-1)^{(|a_{od}|+\bar d_i)(\bar x_j+\bar d_k)+(\bar d_k+|a_{od}|)\bar x_j+\bar x_j}d_k (x^{(a)})\\
=&\delta_{ij}(-1)^{|a_{od}|\bar d_k}d_k (x^{(a)}).
\end{aligned}
$$
  For every homogeneous $f\in \Omega_1$, we have, from  the proof of Proposition 4.2,   $$f=\sum_{k=1}^{m+n} (-1)^{\bar d_k}f(d_k)dx_k.$$ Then the lemma follows.
\end{proof}
\begin{lemma}
For homogeneous elements $a\in A$, $f\in \Omega_1$ and $D\in W$, we have \par
(1) $D\cdot (af)=D(a)f+(-1)^{\bar a\bar D}a(D\cdot f)$.\par
(2) $D\cdot (fa)=(D\cdot f)a+(-1)^{\bar D\bar f}f D(a)$.
\end{lemma}
\begin{proof} (1) For any $w\in W$,  we have
$$
\begin{aligned}
&[D\cdot (af)](w)\\
=& D(af(w))-(-1)^{\bar D\overline{af}}(af)([D, w])\\
=&D(a)f(w)+(-1)^{\bar D\bar a}aD(f(w))-(-1)^{\bar D\overline{af}}af([D,w])\\
=&D(a)f(w)+(-1)^{\bar D\bar a}a(D(f(w))-(-1)^{\bar D\bar f}f([D,w]))\\=&(D(a)f)(w)+(-1)^{\bar D\bar a}a(D\cdot f)(w).\\
\end{aligned}
$$
Then (1) follows.\par
(2) follows from (1) and the identity $fa=(-1)^{\bar f\bar a}af$.
\end{proof}

\begin{definition}Let $L=L_{\0}\oplus L_{\1}$ be a Lie superalgebra, and let $R=R_{\0}\oplus R_{\1}$ be a $L$-module
which is also a supercommutative superalgebra. A $R$-module $V=V_{\0}\oplus V_{\1}$ is called a $(L, R)$-module if
it is also a $L$-module such that $$x(rv)=(xr)v+(-1)^{\bar x\bar r}r(xv), \ v\in V$$ for all homogeneous elements $x\in L$ and $r\in R$.
\end{definition}
If $V$ is a $(L, R)$-module, then it is easy to see that
 $$x(vr)=(xv)r+(-1)^{\bar x\bar v}v(xr), \ v\in V$$ for all homogeneous elements $x\in L$ and $r\in R$.
\begin{lemma} Let $L=L_{\0}\oplus L_{\1}$ be a Lie superalgebra and $R=R_{\0}\oplus R_{\1}$ be a super-commutative superalgebra.  If $M$ and $N$ are both $(L, R)$-modules, then $M\otimes _R N$ is also a $(L, R)$-module.
\end{lemma}
\begin{proof}
 Note that $M\otimes _{\mathbb F} N$ is a $L$-module and also a left $R$-module induced by $M$.  But this $R$-module structure need not agree with the one induced from $N$ as a right module.\par
 By definition, $M\otimes _R N$ is the quotient of $R$-module $M\otimes _{\mathbb F} N$ over the $R$-submodule $I=I_{\0}\oplus I_{\1}$ generated by elements of the form $vr\otimes w-v\otimes rw$ with $v\in M$, $r\in R$ and $w\in N$ all homogeneous.\par
Let  $vr\otimes w-v\otimes rw$ be a generator of $I$ as above. For any homogeneous element $d\in L$,  we have
$$
\begin{aligned}& d(vr\otimes w-v\otimes rw)\\
=&(dv)r\otimes w-dv\otimes rw+(-1)^{\bar d\bar v}(v(dr)\otimes w-v\otimes (dr)w)\\
  &+(-1)^{\bar d\ \overline{vr}}(vr\otimes dw-v\otimes r(dw))\in I.\\
  \end{aligned}
  $$
  It follows that $I$, and hence
 $M\otimes _R N$,  is a $L$-module. \par
 It is easy to see that the $R$-module structure of $M\otimes _R N$, unlike that of $M\otimes_{\mathbb F} N$,   agrees with the one induced from the right $R$-module structure of $N$. \par
To show that $M\otimes _R N$ is a $(L, R)$-module, it suffices to show that $M\otimes _{\mathbb F} N$ is so.
For any homogeneous elements $x\in L$, $r\in R$, $v\in M$, and $w\in N$, we have
$$
\begin{aligned}
x(rv\otimes w)=&x(rv)\otimes w+(-1)^{\bar x\overline{rv}}rv\otimes xw\\
=&(xr)v\otimes w+(-1)^{\bar x\bar r}r(xv)\otimes w+(-1)^{\bar x\overline{rv}}rv\otimes xw\\
=&(xr)(v\otimes w)+(-1)^{\bar x\bar r}r(xv\otimes w+(-1)^{\bar x\bar v}v\otimes xw)\\
=&(xr)(v\otimes w)+(-1)^{\bar x\bar r} r(x(v\otimes w)).
\end{aligned}
$$
Thus, $M\otimes _{\mathbb F} N$ is a $(L, R)$-module and the lemma follows.
\end{proof}
Since $\Omega_1$ is, by Lemma 4.4,  a $(W, A)$-module,  Lemma 4.6 shows that
  $\Omega_1\otimes_A \Omega_1$ is  a $(W, A)$-module.   Inductively, for  $k\geq 2$, each $\otimes^k _A \Omega_1$ is a $(W, A)$-module. Moreover,  each $\otimes^k _A \Omega_1$ is a free $A$-module, since $\Omega_1$ is so.\par
We now define the tensor superalgebra of $\Omega_1$ over $A$ by $$T_A(\Omega_1)=\oplus _{i=0}^{\infty}T_A(\Omega_1)_i,$$ where  $T_A(\Omega_1)_0=A$,  $T_A(\Omega_1)_1=\Omega_1$, and $ T_A(\Omega_1)_k=\otimes ^k_A\Omega_1$ for $k\geq 2$.\par
 For homogeneous elements $a\in A, v, w\in \Omega_1$,  since
 $$0=va\otimes w-v\otimes aw=(-1)^{\bar a\bar v}(av\otimes w-(-1)^{\bar a\bar v}v\otimes aw)$$ in $T_A(\Omega_1)$, we have $av\otimes w=(-1)^{\bar a\bar v}va\otimes w=(-1)^{\bar a\bar v}v\otimes aw$.\par

Since the free $A$-module $\Omega_1$ has basis $dx_1,\dots, dx_{m+n}$,  the free $A$-module $T_A(\Omega_1)_k$, for  $k\geq 1$, has basis $dx_{i_1}\otimes \cdots\otimes dx_{i_k}$, $1\leq i_1, \dots, i_k\leq m+n$.  It is clear that $T_A(\Omega_1)_0=A$ is a $(W, A)$-module.  Then $T_A(\Omega_1)$ is also a $(W, A)$-module.  \par

 Let $\frak J_A$ be the $\mathbb Z$-graded ideal of $T_A(\Omega_1)$ generated by homogeneous elements $$v\otimes w+(-1)^{\bar v\bar w}w\otimes v, \  v, w\in \Omega_1.$$ Since $A=T_A(\Omega_1)_0$,  it follows that $\frak J_A$, as a $\mathbb Z$-graded ideal of $T_A(\Omega_1)$, is also generated by elements $$dx_i\otimes dx_j+(-1)^{\bar x_i\bar x_j} dx_j\otimes dx_i, \  1\leq i, j\leq m+n.$$  In particular, we have $\frak J_A=\oplus_{k\geq 2} \frak J_{A, k}$, where $\frak J_{A, k}=\frak J_A\cap T_A(\Omega_1)_k$.\par
 For homogeneous elements $v, w\in \Omega_1$,  $a\in A$, and $d\in W$, we have
 $$
   \begin{aligned}
   d(v\otimes w+(-1)^{\bar v\bar w}w\otimes v)&=(dv\otimes w+(-1)^{\overline{dv}\ \bar w}w\otimes dv)\\
   &+(-1)^{\bar d\bar v}(v\otimes dw+(-1)^{\bar v\ \overline{dw}}dw\otimes v)\in \frak J_A.\\
   \end{aligned}
   $$  Then $\frak J_A$ is a $W$-submodule, hence a $(W, A)$-submodule, of $T_A(\Omega_1)$.\par

 Let $V$ be the $\mathbb F$-subspace of $\Omega_1$ spanned by $dx_1, \dots, dx_{m+n}$ and let $T_{\mathbb F}(V)$ be the tensor algebra of $V$ over $\mathbb F$. Since $$\overline{dx_i}=\begin{cases} \0, &\text{if $i\leq m$}\\
 \1, &\text{if $i>m$,}\\
 \end{cases}$$  writing $V=V_{\0}\oplus V_{\1}$ with $V_{\0}=\langle dx_1,\dots, dx_m\rangle$ and $V_{\1}=\langle dx_{m+1}, \dots, dx_{m+n}\rangle$, we see that $T_{\mathbb F}(V)$ is also a superalgebra, which may be identified with its canonical image in $T_A(\Omega_1)$.\par
 Let $\frak J_{\mathbb F}$ be the $\mathbb Z$-graded ideal of $T_{\mathbb F}(V)$ generated by elements $$dx_i\otimes dx_j+(-1)^{\bar x_i\bar x_j} dx_j\otimes dx_i.$$ Then we have  left $A$-module isomorphisms $T_A(\Omega_1)\cong A\otimes_{\mathbb F} T_{\mathbb F}(V)$ and $\frak J_A\cong A\otimes _{\mathbb F} \frak J_{\mathbb F}$.\par
Define the exterior superalgebra of $\Omega_1$ over $A$ as  $$\wedge_A^s (\Omega_1)=:T_A(\Omega_1)/\frak J_A\cong A\otimes _{\mathbb F} (T_{\mathbb F}(V)/\frak J_{\mathbb F}).$$ Then clearly $\wedge_A^s (\Omega_1)$ is a free $A$-module sharing the same basis with the exterior superalgebra $\wedge_{\mathbb F} ^s(V)=:T_{\mathbb F}(V)/\frak J_{\mathbb F}$.\par
   Regard the tensor algebras  $T_{\mathbb F}(V_{\0})$ and $T_{\mathbb F}(V_{\1})$ as the subalgebras of $T_{\mathbb F}(V)$. By definitions of the exterior algebra $\wedge (V_{\0})$ and the symmetric algebra $S(V_{\1})$ (Ref. \cite[3.6.1, 3.7.1]{bo}),  we obtain isomorphisms  $$T_{\mathbb F}(V_{\0})/(T_{\mathbb F}(V_{\0})\cap \frak J_{\mathbb F})\cong \wedge (V_{\0}), \ T_{\mathbb F}(V_{\1})/(T_{\mathbb F}(V_{\1})\cap \frak J_{\mathbb F})\cong S(V_{\1}).$$
Remark: With the assumption $p>3$ in the present paper, the above definition of $\wedge (V_{\0})$ coincides with that in \cite[3.6.1]{bo}.\par
 Thus, both $\wedge (V_{\0})$ and $S(V_{\1})$ may be viewed as  subalgebras of the superalgebra $\wedge_{\mathbb F}^s(V)$. By definition, both $\wedge (V_{\0})=\oplus_{k\geq 0} \wedge(V_{\0})_k$ and $S(V_{\1})=\oplus_{k\geq 0} S(V_{\1})_k$ are $\mathbb Z$-graded algebras such that $\wedge(V_{\0})_0=S(V_{\1})_0=\mathbb F$ and,  for each $k>0$, $$
 \begin{aligned}
 \wedge (V_{\0})_k=&\langle dx_{i_1}\wedge\cdots \wedge dx_{i_k}|1\leq i_1<\cdots <i_k\leq m\rangle,\\  S(V_{\1})_k=&\langle dx_{i_1}\cdots dx_{i_k}|m+1\leq i_1\leq \cdots \leq i_k\leq m+n\rangle.\\
 \end{aligned}
 $$
 For each $x\in \wedge (V_{\0})_k$ or $x\in S(V_{\1})_k$, denote the $\mathbb Z$-degree $k$ of $x$ by $\partial x$.
Define the multiplication on the tensor product $\wedge (V_{\0})\otimes_{\mathbb F} S(V_{\1})$ by $$(x\otimes y)(x_1\otimes y_1)=(-1)^{\partial y\partial x_1}x\wedge x_1\otimes yy_1,\  x, x_1\in \wedge (V_{\0}), \  y, y_1\in S(V_{\1}).$$ Then it is easy to see that $\wedge (V_{\0})\otimes_{\mathbb F} S(V_{\1})$ is  an associative superalgebra.
\begin{lemma}  $\wedge_{\mathbb F}^s(V)\cong \wedge (V_{\0})\otimes_{\mathbb F} S(V_{\1})$.
\end{lemma}
\begin{proof} Regarding $\wedge(V_{\0})$ and $S(V_{\1})$ as subalgebras of $\wedge_{\mathbb F}^s(V)$, we define the linear mapping $$\psi: \wedge (V_{\0})\times S(V_{\1})\longrightarrow \wedge_{\mathbb F}^s(V)$$ such that $\psi (u, v)=uv$, $u\in \wedge (V_{\0}), v\in S(V_{\1})$. Then $\psi$ induces a linear mapping $$\bar\psi: \wedge (V_{\0})\otimes_{\mathbb F} S(V_{\1})\longrightarrow \wedge_{\mathbb F}^s(V)$$ such that $\bar\psi (u\otimes v)=uv$.\par Let $u\in \wedge (V_{\0})$ and $v\in S(V_{\1})$ be elements homogeneous with the $\mathbb Z$-gradation. It is easy to see that $$uv=(-1)^{\partial v\partial u}vu\in \wedge_{\mathbb F}^s(V),$$ using which we have
$$
\begin{aligned}
\bar\psi ((x\otimes y)(x_1\otimes y_1))=&(-1)^{\partial y\partial x_1}\bar\psi(x\wedge x_1\otimes yy_1)\\
=&(-1)^{\partial y\partial x_1}(x\wedge x_1) (y y_1)\\=&(x y) (x_1 y_1)\\=&\bar\psi (x\otimes y)\bar\psi (x_1\otimes y_1),\\
\end{aligned}
$$
for elements $x, x_1\in \wedge (V_{\0})$ and $y, y_1\in S(V_{\1})$ homogeneous with the $\mathbb Z$-gradation;
therefore,  $\bar\psi$ is an even homomorphism of superalgebras.\par
 By definition,  the exterior superalgebra $\wedge_{\mathbb F}^s (V)$ has the universal property. Namely, for any superalgebra $B$ together with an even $\mathbb F$-linear mapping $f: V\longrightarrow B$ such that $f(x)f(y)=-(-1)^{\bar x\bar y}f(y)f(x)$ for any homogeneous elements $x, y\in V$, there is a unique even homomorphism of superalgebras $\bar f: \wedge_{\mathbb F}^s(V)\longrightarrow B$ such that $\bar f_{|V}=f$.\par
Now let $$f: V\longrightarrow \wedge(V_{\0})\otimes_{\mathbb F} S(V_{\1})$$ be the linear mapping sending $v\in V_{\0}$ to $v\otimes 1$ and $v\in V_{\1}$ to $1\otimes v$. For any homogeneous elements $x, y\in V$, using $\partial x=\partial y=1$, we obtain  $$f(x)f(y)=-(-1)^{\bar x\bar y}f(y)f(x).$$  By the universal property of $\wedge_{\mathbb F} ^s(V)$, there is an even homomorphism of superalgebras $$\eta: \wedge_{\mathbb F}^s(V)\longrightarrow \wedge (V_{\0})\otimes_{\mathbb F} S(V_{\1})$$ such that $\eta(v_0+v_1)=f(v_0)+f(v_1)=v_0\otimes 1+1\otimes v_1$ for any $v_0\in V_{\0}$ and $v_1\in V_{\1}$.\par
It is  easy to see that $\eta\bar \psi$ and $\bar\psi \eta$ are identity mappings on $\wedge(V_{\0})\otimes_{\mathbb F} S(V_{\1})$ and $\wedge_{\mathbb F}^s (V)$ respectively. Then the lemma follows.
\end{proof}
By the lemma, the superalgebra $\wedge^s_{\mathbb F}(V)$ has a basis $$dx_{i_1}\wedge \cdots \wedge dx_{i_s}dx_{m+1}^{c_{m+1}}\cdots dx_{m+n}^{c_{m+n}}, 1\leq i_1<\cdots <i_s\leq m, c_{m+1}, \dots, c_{m+n}\in \mathbf N,$$
which, as mentioned earlier,  is also a basis for the free $A$-module $\wedge_A^s(\Omega_1)$.\par
Let $\Gamma$ denote the set of all $(m+n)$-tuples  $c\in\mathbf N^{m+n}$ such that $c_i\leq 1$ for all $i\leq m$.
For each $k\geq 0$, put $\Gamma_k=:\{c\in \Gamma| |c|=k\}$.
Then we have $\Gamma=\cup_{k=0}^{\infty} \Gamma_k$. For each $c\in \Gamma$,   let $dx_c$ denote the product
$$dx_1^{c_1}\cdots dx_{m+n}^{c_{m+n}}\in \wedge_{\mathbb F}^s(V).$$  By convention, we let
$dx_c=0$ if $c\notin \Gamma$.\par

 Set $\wedge_{\mathbb F}^s(V)_k=\langle dx_c|c\in \Gamma_k\rangle$. Then $$\wedge_{\mathbb F}^s(V)=\oplus _{k=0}^{\infty} \wedge_{\mathbb F}^s(V)_k$$ is a $\mathbb Z$-graded superalgebra. \par Recall that we have a (left) $A$-module isomorphism $\wedge_A^s (\Omega_1)\cong A\otimes_{\mathbb F} \wedge_{\mathbb F} ^s(V)$. Then
  the set $\{dx_c| c\in \Gamma_k\}$  is a basis for the free $A$-module $\wedge_A^s(\Omega_1)_k$, and the set $\{dx_c| c\in \Gamma\}$  is a basis for the free $A$-module  $\wedge_A^s(\Omega_1)$.\par

  Since $\bar W$ is a restricted subalgebra of the Lie superalgebra $\text{Der} (A)$, it follows that $A$ is a restricted $\bar W$-module. Meanwhile,    with the adjoint action, $W$ is also a restricted $\bar W$-module.   Then, by \cite[Theorem 5.2.7 (1)]{sf},  $\text{Hom}_{\mathbb F}(W, A)$ is again a restricted $\bar W$-module.\par
   Note that any $W$-submodule of a restricted $\bar W$-module is also a $\bar W$-submodule. Then $\Omega_1$,  a $W$-submodule of $\text{Hom}_{\mathbb F}(W, A)$,  is a restricted $\bar W$-submodule. By \cite[Theorem 5.2.7 (1)]{sf} once again we see that the tensor products of $\Omega_1$ and their quotients over $W$-submodules are all restricted $\bar W$-modules. Thus,  each $\wedge_A ^s(\Omega_1)_k$ is  a restricted $\bar W$-module.\par
 Henceforth, we denote the $\bar W$-module $\wedge_A ^s(\Omega_1)_k$ simply by $\Omega_k$, $k\geq 0$, and accordingly, we denote $\wedge_A^s(\Omega_1)$ by $\Omega$. Thus, we have $\Omega=\oplus_{k\geq 0} \Omega_k$.
\subsection{Definition of $\delta$}

 Since $$
 \overline{dx_i}=\bar d_i=\begin{cases} \0, &\text{$i\leq m$}\\
                                        \1, &\text{$m<i\leq m+n$,}\\
                                        \end{cases}$$
 the parity of the monomial $dx_c\in \Omega$ is $(-1)^{|c_{od}|}\in\mathbb Z_2$.\par

 For each $1\leq l\leq m+n$, we define the linear mapping $\check{l}: \ \wedge_{\mathbb F}^s(V)\longrightarrow \wedge_{\mathbb F}^s(V)$
 such that  $\check{l}( dx_c)=dx_{c_{ev}} dx_l dx_{c_{od}}$.\par
Define the linear mapping $\delta:\  \Omega\longrightarrow \Omega$ by $$
\begin{aligned}
\delta (x^{(b)} dx_c)=&\sum_{l=1}^{m+n}(-1)^{(|b_{od}|+1)\bar d_l+|c_{od}|} d_l(x^{(b)}) \check{l}(dx_c)\\
=&\sum_{l=1}^{m+n}(-1)^{(|b_{od}|+1)\bar d_l+|c_{od}|} d_l(x^{(b)}) dx_{c_{ev}}dx_ldx_{c_{od}}.\\
\end{aligned}
$$
Then we have $\delta (\Omega_k)\subseteq \Omega_{k+1}$ for all $k\geq 0$.
 \begin{lemma} Let $c, c'\in \Gamma$ and $x^{(b)}\in A$. Then we have (in $\Omega$)
 $$(1) \sum_{k\leq m, l\leq m} d_kd_l(x^{(b)})dx_c dx_kdx_ldx_{c'}=0.$$
 $$ (2) \sum_{l\leq m, k>m}d_ld_k(x^{(b)}) dx_cdx_ldx_kdx_{c'}-\sum_{l>m,k\leq m} d_kd_l(x^{(b)}) dx_cdx_kdx_ldx_{c'}=0.$$
  $$(3) \sum_{l>m,k>m}d_kd_l(x^{(b)}) dx_cdx_kdx_ldx_{c'}=0.
 $$
 \end{lemma}
 \begin{proof}(1) Since $l\leq m$ and $k\leq m$, we have  that $$0=[d_k, d_l]=d_kd_l-d_ld_k\in U(W)$$ and hence $d_kd_l=d_ld_k$.
 Together with  $dx_kdx_l=-dx_ldx_k\in \Omega$, we obtain $$
\begin{aligned}
LS=&\sum_{1\leq k,l\leq m, k\neq l} d_kd_l(x^{(b)}) dx_c dx_kdx_ldx_{c'}\\
=&\sum_{1\leq k<l\leq m} d_kd_l(x^{(b)}) dx_c (dx_ldx_k+dx_kdx_l)dx_{c'}\\
=&0.
\end{aligned}$$
(2) Interchanging the indices $l$ and $k$ in the second summation,  immediately we have
 $LS=0$.\par
(3)For $k>m$ and $l>m$, since $\bar d_k=\bar x_k=\bar d_l=\bar x_l=\1$, we have  $$0=[d_k, d_l]=d_kd_l-(-1)^{\bar d_k\bar d_l}d_ld_k=d_kd_l+d_ld_k\in U(W),$$ and similarly $0=dx_kdx_l-dx_ldx_k\in\Omega$, using which and, if $k=l$,  $$d_kd_l (x^{(b)})=d_k^2(x^{(b)})=0,$$  we obtain $$\begin{aligned}
LS=&\sum_{m<k\neq l\leq m+n}d_kd_l(x^{(b)}) dx_c dx_kdx_ldx_{c'}\\
=&\sum_{m<k<l\leq m+n}d_kd_l(x^{(b)}) dx_c dx_kdx_ldx_{c'}+\sum_{m<l<k\leq m+n}d_kd_l(x^{(b)}) dx_c dx_kdx_ldx_{c'}\\
&(\text{interchanging indices $k$ and $l$ in the second summation})\\
=&\sum_{m<k<l\leq m+n}(d_kd_l+d_ld_k)(x^{(b)}) dx_c dx_kdx_ldx_{c'}=0.\\
\end{aligned}$$
 \end{proof}

   Let $c\in \Gamma$ and let $1\leq l\leq m+n$. If $l\leq m$, we have
   $$
   \begin{aligned}
   \check{l}(dx_c)=&dx_{c_{ev}}dx_ldx_{c_{od}}\\
   =&(-1)^{|c_{ev}>l|}dx_{c_{ev}+\e_l}dx_{c_{od}}\\
   =&(-1)^{|c_{ev}>l|}dx_{c+\e_l}.\\
   \end{aligned}
   $$
   If $l>m$, we have $\check{l}(dx_c)=dx_{c_{ev}}dx_ldx_{c_{od}}=dx_{c_{ev}}dx_{c_{od}+\e_l}=dx_{c+\e_l}$.\par
   Let $1\leq k\leq m+n$. Then we have, if $l\leq m$, $$\check{k}(dx_{c_{ev}}dx_ldx_{c_{od}})=(-1)^{|c_{ev}>l|}dx_{c_{ev}+\e_l}dx_kdx_{c_{od}}= dx_{c_{ev}}dx_ldx_kdx_{c_{od}}
   $$
   and, if $l>m$,
   $$\check{k}(dx_{c_{ev}}dx_ldx_{c_{od}})=dx_{c_{ev}}dx_kdx_{c_{od}+\e_l}=dx_{c_{\0}}dx_kdx_ldx_{c_{\1}}.$$
 These will be used in the proof of the following lemma.

\begin{lemma} $\delta^2=0$.
\end{lemma}
\begin{proof} Let $x^{(b)} dx_c\in \Omega$. Then
$$
\begin{aligned}
&\delta^2 (x^{(b)} dx_c)\\
&=\sum_{l=1}^{m+n}(-1)^{(|b_{od}|+1)\bar d_l+|c_{od}|}\delta (d_l (x^{(b)}) dx_{c_{ev}}dx_l dx_{c_{od}})\\
&=\sum_{l=1}^{m+n}\sum_{k=1}^{m+n}(-1)^{(|b_{od}|+1)\bar d_l+|c_{od}|+(|b_{od}|-\bar d_l+1)\bar d_k +|(c+\e_l)_{od}|}d_kd_l(x^{(b)}) \check{k}(dx_{c_{ev}}dx_ldx_{c_{od}}).\\
\end{aligned}
$$
Using $(c+\e_l)_{od}=c_{od}$ for $l\leq m$ and $|(c+\e_l)_{od}|=|c_{od}|+1$ for $l>m$, we write the above summation
as $S_1+S_2+S_3$,
where $$S_1=\sum_{l\leq m, k\leq m} d_kd_l(x^{(b)}) dx_{c_{ev}}dx_ldx_kdx_{c_{od}},$$ $$\begin{aligned}S_2=&\sum_{l\leq m, k>m}(-1)^{|b_{od}|+1}d_kd_l(x^{(b)}) dx_{c_{ev}}dx_ldx_kdx_{c_{od}}\\ &+\sum_{l>m,k\leq m} (-1)^{|b_{od}|}d_kd_l(x^{(b)}) dx_{c_{ev}}dx_kdx_ldx_{c_{od}}\end{aligned}$$ and $$S_3=\sum_{l>m,k>m}d_kd_l(x^{(b)}) dx_{c_{ev}}dx_kdx_ldx_{c_{od}}.$$
Using Lemma 4.8 we have  $S_1=S_2=S_3=0$,
which completes the proof.
\end{proof}

\begin{lemma}  (1) Let $c\in\Gamma_l$ with $l\geq 1$. If $i\leq m$, then $$x^{(a)}d_i\cdot dx_c=c_i\sum_{k=1}^{m+n}(-1)^{(|a_{od}|+1)\bar d_k}d_k(x^{(a)}) dx_{c<i}dx_kdx_{c>i}.$$
(2)  If $i>m$, then $$x^{(a)}d_i\cdot dx_i^q=q\sum_{k=1}^{m+n}(-1)^{(|a_{od}|+1)\bar d_k}d_k(x^{(a)}) dx_kdx_i^{q-1}, \ \text{for} \ q\geq 0.$$
(3)  If $i>m$, then
$$
x^{(a)}d_i\cdot dx_c
=c_i\sum_{k=1}^{m+n}(-1)^{(1+\bar d_k)|c_{od}<i|+(|a_{od}|+1)\bar d_k} d_k(x^{(a)}) dx_{c<i}dx_k dx_{(c\geq i)-\e_i}.$$
\end{lemma}
\begin{proof} (1) If $c_i=0$, then we have $x^{(a)}d_i\cdot dx_c=0$ by Lemma 4.3. Suppose $c_i\neq 0$; that is, $c_i=1$.  Since $\overline{dx_{c<i}}=\0$, using Lemma 4.3 we have
 $$\begin{aligned}
 x^{(a)}d_i\cdot dx_c=&x^{(a)}d_i\cdot (dx_{c<i}dx_idx_{c>i})\\
 =&dx_{c<i}(x^{(a)}d_i\cdot dx_i)dx_{c>i}\\
 =&dx_{c<i}(\sum_{k=1}^{m+n}(-1)^{(|a_{od}|+1)\bar d_k}d_k(x^{(a)}) dx_k)dx_{c>i}\\
 =&\sum_{k=1}^{m+n}(-1)^{(|a_{od}|+1)\bar d_k}dx_{c<i} d_k (x^{(a)})dx_kdx_{c>i}\\
 =&\sum_{k=1}^{m+n}(-1)^{(|a_{od}|+1)\bar d_k} d_k(x^{(a)})dx_{c<i}dx_kdx_{c>i},\\
 \end{aligned}
 $$
 as desired.\par
(2) We proceed with induction on $q$. If $q=0$, then (2) trivially holds. Assume the case $q\geq 1$.
Using $\overline{x^{(a)}d_i}=(-1)^{|a_{od}|-1}$ and $\overline{dx_i}=\bar x_i=\1$,  we have
$$\begin{aligned}
x^{(a)}d_i\cdot dx_i^{q+1}=&(x^{(a)}d_i\cdot dx_i) dx_i^q+(-1)^{(|a_{od}|-1)\overline{dx_i}}dx_i (x^{(a)}d_i\cdot dx_i^q)\\
=&\sum_{k=1}^{m+n}(-1)^{(|a_{od}|+1)\bar d_k}d_k(x^{(a)})dx_k dx_i^q\\
&+(-1)^{|a_{od}|-1}dx_i(q\sum_{k=1}^{m+n}(-1)^{(|a_{od}|+1)\bar d_k}d_k (x^{(a)})dx_k dx_i^{q-1}).\\
\end{aligned}
$$
Since $\overline{dx_i}=\1$ and $\overline{d_k(x^{(a)})}=(-1)^{|a_{od}|-\bar d_k}$, we have $$dx_i d_k(x^{(a)})=(-1)^{|a_{od}|-\bar d_k}d_k(x^{(a)})dx_i\  \text{and}\ dx_idx_k=(-1)^{\bar d_k +1}dx_kdx_i,$$ using which we obtain
$$
\begin{aligned}
&(-1)^{|a_{od}|-1}dx_i(q\sum_{k=1}^{m+n}(-1)^{(|a_{od}|+1)\bar d_k}d_k (x^{(a)})dx_k dx_i^{q-1})\\
&= q\sum_{k=1}^{m+n}(-1)^{(|a_{od}|+1)\bar d_k} d_k(x^{(a)})dx_kdx_i^q,\\
\end{aligned}
$$
and hence $$x^{(a)}d_i\cdot dx_i^{q+1}= (q+1)\sum_{k=1}^{m+n}(-1)^{(|a_{\1}|+1)\bar d_k}d_k(x^{(a)})dx_kdx_i^q.
$$
This completes the proof of (2).\par
(3) Using (2), $\overline{x^{(a)}d_i}=(-1)^{|a_{od}|-1}$,  and $\overline{dx_{c<i}}=(-1)^{|c_{od}<i|}$,  we have
$$
\begin{aligned}
 &x^{(a)}d_i\cdot dx_c\\
 =&(-1)^{(|a_{od}|-1)|c_{od}<i|}dx_{c<i}(x^{(a)}d_i\cdot dx_i^{c_i})dx_{c>i}\\
=&c_i(-1)^{(|a_{od}|-1)|c_{od}<i|}dx_{c<i}(\sum_{k=1}^{m+n}(-1)^{(|a_{od}|+1)\bar d_k}d_k(x^{(a)})dx_kdx_i^{c_i-1})dx_{c>i}\\
=&c_i\sum_{k=1}^{m+n}(-1)^{(|a_{od}|-1)|c_{od}<i|+(|a_{od}|+1)\bar d_k}dx_{c<i} d_k(x^{(a)})dx_kdx_i^{c_i-1}dx_{c>i}\\
=& c_i\sum_{k=1}^{m+n}(-1)^{(|a_{od}|-1)|c_{od}<i|+(|a_{od}|+1)\bar d_k+(|a_{od}|-\bar d_k)|c_{od}<i|}d_k(x^{(a)}) dx_{c<i}dx_kdx_{(c\geq i)-\e_i}\\
=&c_i\sum_{k=1}^{m+n}(-1)^{(1+\bar d_k)|c_{od}<i|+(|a_{od}|+1)\bar d_k}d_k(x^{(a)})dx_{c<i}dx_k dx_{(c\geq i)-\e_i},\\
\end{aligned}
$$
which completes the proof.
\end{proof}
\subsection{The $\bar W$-homomorphism $\delta$}
In this subsection, we prove the following theorem.
\begin{theorem} $\delta: \Omega\longrightarrow \Omega$ is a homomorphism of $\bar W$-modules.
\end{theorem}
Since  $\Omega$ is a restricted $\bar W$-module, it suffices to prove that  $\delta$ is  a homomorphism of $W$-modules. Let $x^{(a)}d_i\in W$ and $x^{(b)}dx_c\in \Omega$. We need only show that $$(*)\  \ \delta(x^{(a)}d_i\cdot x^{(b)} dx_c)=x^{(a)}d_i\cdot \delta (x^{(b)} dx_c),$$
of which the proof splits into  two cases.\par
\subsubsection{Case 1. $i>m$}
Let $c\in \mathbf N^{m+n}$. For any $1\leq k<l\leq  m+n$, denote the $(m+n)$-tuples $(c\leq l)-(c\leq k)$ by $k<c\leq l$
and $(c<l)-(c\leq k)$ by $k<c<l$.
\par
Since $\Omega$ is a $(W, A)$-module and $\overline{x^{(a)}d_i}=(-1)^{|a_{od}|-1}$, we have
$$x^{(a)}d_i\cdot x^{(b)}dx_c=x^{(a)}d_i(x^{(b)})dx_c+(-1)^{|b_{od}|(|a_{od}|-1)}x^{(b)}(x^{(a)}d_i\cdot dx_c).
$$
Then, using $\overline{x^{(a)}d_i(x^{(b)})}=\overline{|a_{\1}|+|b_{\1}|-1}\in \mathbb Z_2$ and $$d_l(x^{(a)}d_i(x^{(b)}))=d_l(x^{(a)})d_i(x^{(b)})+(-1)^{|a_{od}|\bar d_l}x^{(a)}d_ld_i(x^{(b)}),
$$ we write
$\delta (x^{(a)}d_i\cdot x^{(b)} dx_c)=I_1+I_2+I_3$, where $$I_1=\sum_{l=1}^{m+n}(-1)^{(|a_{od}|+|b_{od}|)\bar d_l+|c_{od}|+|a_{od}|\bar d_l}x^{(a)}d_ld_i(x^{(b)}) dx_{c_{ev}}dx_l dx_{c_{od}},$$
$$I_2=\sum_{l=1}^{m+n}(-1)^{(|a_{od}|+|b_{od}|)\bar d_l+|c_{od}|}d_l(x^{(a)})d_i(x^{(b)}) dx_{c_{ev}}dx_l dx_{c_{od}},$$
 and $I_3=(-1)^{|b_{od}|(|a_{od}|-1)}\delta (x^{(b)} (x^{(a)}d_i\cdot dx_c))$.\par

By Lemma 4.10 (3),  we have
$$
\begin{aligned}
I_3=&(-1)^{|b_{od}|(|a_{od}|-1)}\delta (c_ix^{(b)}\sum_{k=1}^{m+n} (-1)^{(1+\bar d_k)|c_{od}<i|+(|a_{od}|+1)\bar d_k} d_k(x^{(a)}) dx_{c<i}dx_kdx_{(c\geq i)-\e_i})\\
=&c_i\sum_{k=1}^{m+n}(-1)^{|b_{od}|(|a_{od}|-1)+(1+\bar d_k)|c_{od}<i|+(|a_{od}|+1)\bar d_k}\delta (x^{(b)} d_k(x^{(a)}) dx_{c<i} dx_k dx_{(c\geq i)-\e_i})\\
=&c_i\sum_{k=1}^{m+n}\sum_{l=1}^{m+n}(-1)^{|b_{od}|(|a_{od}|-1)+(1+\bar d_k)|c_{od}<i|+(|a_{od}|+1)\bar d_k+(|b_{od}|+|a_{od}|-\bar d_k+1)\bar d_l+|(c-\e_i+\e_k)_{od}|}\\
&d_l(x^{(b)}d_k(x^{(a)}))\check{l}(dx_{c<i} dx_k dx_{(c\geq i)-\e_i}),\\
\end{aligned}
$$
in which, for $k\leq m$ and $c_k=0$, we have $$dx_{c<i}dx_k dx_{(c\geq i)-\e_i}=(-1)^{|k<c <i|} dx_{(c+\e_k)<i}dx_{(c\geq i)-\e_i}$$ and hence $$\check{l}(dx_{c <i} dx_k dx_{(c\geq i)-\e_i})=(-1)^{|k<c<i|}dx_{c_{ev}+\e_k} dx_l dx_{c_{od}-\e_i},$$  holding as well for $k\leq m$ and $c_k\neq 0$ because, in which case, both sides are $0$'s, and, for $k>m$, we have $dx_{c<i} dx_k dx_{(c\geq i)-\e_i}=dx_{c-\e_i+\e_k}$ and hence $$\check{l}(dx_{c<i} dx_k dx_{(c\geq i)-\e_i})=dx_{c_{ev}} dx_l dx_{c_{od}-\e_i+\e_k}.$$
 Note that $c_{ev}$ is $c\leq m$. Then, for $k\leq m$, since $\bar d_k=\0$, we have $$(-1)^{(1+\bar d_k)|c_{od}<i|+|k<c<i|}=(-1)^{|k<c\leq m|}=(-1)^{|c_{ev}>k|}$$ and $(c-\e_i+\e_k)_{od}=(c-\e_i)_{od}=c_{od}-\e_i$. It follows that
$$
\begin{aligned}
&I_3=\\
&c_i\sum_{k\leq m}\sum_{l=1}^{m+n}(-1)^{|b_{od}|(|a_{od}|-1)+|c_{ev}>k|+(|b_{od}|+|a_{od}|+1)\bar d_l+|(c-\e_i)_{od}|}d_l(x^{(b)}d_k(x^{(a)})) dx_{c_{ev}+\e_k}dx_ldx_{c_{od}-\e_i}\\
+&c_i\sum_{k>m}\sum_{l=1}^{m+n}(-1)^{|b_{od}|(|a_{od}|-1)+|a_{od}|+1+(|b_{od}|+|a_{od}|)\bar d_l+|(c-\e_i+\e_k)_{od}|}d_l(x^{(b)}d_k(x^{(a)})) dx_{c_{ev}} dx_l dx_{c_{od}-\e_i+\e_k}.\\
\end{aligned}
$$
 Using $$d_l(x^{(b)}d_k(x^{(a)}))=d_l(x^{(b)})d_k(x^{(a)})+(-1)^{|b_{od}|\bar d_l}x^{(b)} d_ld_k(x^{(a)}),$$ we write
 $I_3=I_3'+I_3''$, where
$$
\begin{aligned}
I_3'=&c_i\sum_{k\leq m}\sum_{l=1}^{m+n}(-1)^{|b_{od}|(|a_{od}|-1)+|c_{ev}>k|+(|b_{od}|+|a_{od}|+1)\bar d_l+|(c-\e_i)_{od}|}\\
&\cdot (-1)^{|b_{od}|\bar d_l}x^{(b)}d_ld_k(x^{(a)}) dx_{c_{ev}+\e_k}dx_ldx_{c_{od}-\e_i}\\
+&c_i\sum_{k>m}\sum_{l=1}^{m+n}(-1)^{|b_{od}|(|a_{od}|-1)+|a_{od}|+1+(|b_{od}|+|a_{od}|)\bar d_l+|(c+\e_k-\e_i)_{od}|}\\
&\cdot (-1)^{|b_{od}|\bar d_l}x^{(b)}d_ld_k(x^{(a)}) dx_{c_{ev}} dx_l dx_{c_{od}+\e_k-\e_i}\\
\end{aligned}
$$
and
$$
\begin{aligned}
I_3''=&c_i\sum_{k\leq m}\sum_{l=1}^{m+n}(-1)^{|b_{od}|(|a_{od}|-1)+|c_{ev}>k|+(|b_{od}|+|a_{od}|+1)\bar d_l+|(c-\e_i)_{od}|}\\
&\cdot d_l(x^{(b)})d_k(x^{(a)}) dx_{c_{ev}+\e_k}dx_ldx_{c_{od}-\e_i}\\
+&c_i\sum_{k>m}\sum_{l=1}^{m+n}(-1)^{|b_{od}|(|a_{od}|-1)+|a_{od}|+1+(|b_{od}|+|a_{od}|)\bar d_l+|(c+\e_k-\e_i)_{od}|}\\
&\cdot d_l(x^{(b)})d_k(x^{(a)}) dx_{c_{ev}} dx_l dx_{c_{od}+\e_k-\e_i}.\\
\end{aligned}
$$
We are now ready to prove the equation $(*)$ for $i>m$.\par
Step 1: $I_3'=0$.\par
Using $dx_{c_{ev}+\e_k}=(-1)^{|c_{ev}>k|}dx_{c_{ev}}dx_k$ for $k\leq m$ and $dx_{c_{od}+\e_k-\e_i}=dx_kdx_{c_{od}-\e_i}$ for $k>m$, together with Lemma 4.8 (1), (2) and (3), we have $I_3'=0$. The details are left to the interested reader.\par
Then  we obtain $I_3=I_3''=I_{31}+I_{32}+I_{33}+I_{34}$, where
$$
\begin{aligned}
I_{31}=:&c_i\sum_{k\leq m}\sum_{l>m}(-1)^{|b_{od}|(|a_{od}|-1)+|c_{ev}>k|+|b_{od}|+|a_{od}|+1+|(c-\e_i)_{od}|}\\
&\cdot d_l(x^{(b)})d_k(x^{(a)}) dx_{c_{ev}+\e_k}dx_ldx_{c_{od}-\e_i},\\
I_{32}=:&c_i\sum_{k>m}\sum_{l\leq m}(-1)^{|b_{od}|(|a_{od}|-1)+|a_{od}|+1+|(c+\e_k-\e_i)_{od}|}d_l(x^{(b)})d_k(x^{(a)}) dx_{c_{ev}}dx_ldx_{c_{od}+\e_k-\e_i},\\
I_{33}=:&c_i\sum_{k\leq m}\sum_{l\leq m}(-1)^{|b_{od}|(|a_{od}|-1)+|c_{ev}>k|+|(c-\e_i)_{od}|}d_l(x^{(b)})d_k(x^{(a)}) dx_{c_{ev}+\e_k}dx_ldx_{c_{od}-\e_i},\\
I_{34}=:&c_i\sum_{k>m}\sum_{l>m}(-1)^{|b_{od}|(|a_{od}|-1)+|b_{od}|+1+|(c+\e_k-\e_i)_{od}|}d_l(x^{(b)})d_k(x^{(a)}) dx_{c_{ev}}dx_ldx_{c_{od}+\e_k-\e_i}.\\
\end{aligned}
$$
On the other hand, we have
$$\begin{aligned}
x^{(a)}d_i\cdot \delta (x^{(b)}dx_c)=&x^{(a)}d_i\cdot\sum_{l=1}^{m+n}(-1)^{(|b_{od}|+1)\bar d_l+|c_{od}|}d_l(x^{(b)}) dx_{c_{ev}} dx_ldx_{c_{od}}\\
=&\sum_{l=1}^{m+n}(-1)^{(|b_{od}|+1)\bar d_l+|c_{od}|}x^{(a)}d_id_l(x^{(b)}) dx_{c_{ev}}dx_ldx_{c_{od}}\\
+&\sum_{l=1}^{m+n}(-1)^{(|b_{od}|+1)\bar d_l+|c_{od}|+(|a_{od}|-1)(|b_{od}|-\bar d_l)}d_l(x^{(b)})(x^{(a)}d_i\cdot dx_{c_{ev}}dx_ldx_{c_{od}})\\
=J_1+J_2+J_3,\\
\end{aligned}
$$
where $J_1=:\sum_{l=1}^{m+n}(-1)^{(|b_{od}|+1)\bar d_l+|c_{od}|}x^{(a)}d_id_l(x^{(b)}) dx_{c_{ev}} dx_ldx_{c_{od}}$,
$$\begin{aligned}
&(\text{using $\overline{dx_{c_{ev}}}=\0$ and $x^{(a)}d_i\cdot dx_l=0$ unless $l=i$})\\
J_2=:&(-1)^{|b_{od}|+1+|c_{od}| +(|a_{od}|-1)(|b_{od}|-1)}d_i(x^{(b)})dx_{c_{ev}}(x^{(a)}d_i\cdot dx_i)dx_{c_{od}}\\
=&(-1)^{(|b_{od}|-1)|a_{od}|+|c_{od}|}d_i(x^{(b)})dx_{c_{ev}}(\sum_{k=1}^{m+n}(-1)^{(|a_{od}|+1)\bar d_k}d_k(x^{(a)}) dx_k)dx_{c_{od}}\\
&(\text{using $dx_{c_{ev}}d_k(x^{(a)})=d_k(x^{(a)})dx_{c_{ev}}$, given by $\overline{dx_{c_{ev}}}=\0$})\\
=&\sum_{k=1}^{m+n}(-1)^{(|b_{od}|-1)|a_{od}|+|c_{od}| +(|a_{od}|+1)\bar d_k}d_i(x^{(b)})d_k(x^{(a)})dx_{c_{ev}}dx_kdx_{c_{od}},\\
\end{aligned}
$$
and
$$
\begin{aligned}
J_3&=:\sum_{l=1}^{m+n}(-1)^{(|b_{od}|+1)\bar d_l+|c_{od}|+(|a_{od}|-1)(|b_{od}|-\bar d_l)+(|a_{od}|-1)\bar d_l}d_l(x^{(b)})dx_{c_{ev}}dx_l(x^{(a)}d_i\cdot dx_{c_{od}})\\
&=\sum_{l=1}^{m+n}(-1)^{(|b_{od}|+1)\bar d_l+|c_{od}|+(|a_{od}|-1)|b_{od}|}d_l(x^{(b)})dx_{c_{ev}}dx_l(x^{(a)}d_i\cdot dx_{c_{od}}).
\end{aligned}
$$

Step 2: $I_1=J_1, \ I_2=J_2$.\par
Since $i>m$, we have $d_ld_i=(-1)^{\bar d_l\bar d_i}d_id_l=(-1)^{\bar d_l}d_id_l\in U(W)$, which implies that
$$\begin{aligned}
I_1=&\sum_{l=1}^{m+n}(-1)^{|b_{od}|\bar d_l+|c_{od}|}x^{(a)}d_ld_i(x^{(b)})dx_{c_{ev}}dx_ldx_{c_{od}}\\
=&\sum_{l=1}^{m+n}(-1)^{(|b_{od}|+1)\bar d_l+|c_{od}|}x^{(a)}d_id_l(x^{(b)})dx_{c_{ev}}dx_ldx_{c_{od}}\\
=&J_1.
\end{aligned}
$$
  Since $d_i(x^{(b)})d_k(x^{(a)})=(-1)^{(|b_{od}|-1)(|a_{od}|-\bar d_k)}d_k(x^{(a)})d_i(x^{(b)})$, we have
$$
\begin{aligned}
J_2=&\sum_{k=1}^{m+n}(-1)^{(|b_{od}|-1)|a_{od}|+|c_{od}| +(|a_{od}|+1)\bar d_k+(|b_{od}|-1)(|a_{od}|-\bar d_k)}d_k(x^{(a)})d_i(x^{(b)})dx_{c_{ev}}dx_k dx_{c_{od}}\\
=&\sum_{k=1}^{m+n}(-1)^{(|a_{od}|-|b_{od}|)\bar d_k+|c_{od}|}d_k(x^{(a)})d_i(x^{(b)})dx_{c_{ev}}dx_kdx_{c_{od}}\\
=&I_2.\\
\end{aligned}
$$
Step 3: $I_3=J_3$. \par
Since $\overline{x^{(a)}d_i}=\overline{|a_{od}|-1}\in \mathbb Z_2$ and $\overline{dx_{c_{od}<i}}=\overline{|c_{od}<i|}\in \mathbb Z_2$,   we have
$$
\begin{aligned}
 x^{(a)}d_i\cdot dx_{c_{od}}=&x^{(a)}d_i\cdot (dx_{c_{od}<i}dx_i^{c_i}dx_{c>i})\\
=&(-1)^{(|a_{od}|-1)|c_{od}<i|}dx_{c_{od}<i}(x^{(a)}d_i \cdot dx_i^{c_i})dx_{c>i}\\
&(\text{using Lemma 4.10 (2)})\\
=&c_i(-1)^{(|a_{od}|-1)|c_{od}<i|}dx_{c_{od}<i}(\sum_{k=1}^{m+n}(-1)^{(|a_{od}|+1)\bar d_k}d_k(x^{(a)}) dx_k dx_i^{c_i-1})dx_{c>i}\\
=&c_i\sum_{k=1}^{m+n}(-1)^{(|a_{od}|-1)|c_{od}<i|+(|a_{od}|+1)\bar d_k}dx_{c_{od}<i}d_k(x^{(a)})dx_k dx_i^{c_i-1}dx_{c>i}\\
&(\text{using $\overline{d_k(x^{(a)})}=\overline{|a_{od}|}-\bar d_k\in \mathbb Z_2$})\\
=&c_i\sum_{k=1}^{m+n}(-1)^{(|a_{od}|-1)|c_{od}<i|+(|a_{od}|+1)\bar d_k+(|a_{od}|-\bar d_k)|c_{od}<i|}\\
 &\cdot d_k(x^{(a)}) dx_{c_{od}<i} dx_kdx_i^{c_i-1}dx_{c>i}\\
=&c_i\sum_{k=1}^{m+n}(-1)^{(1+\bar d_k)|c_{od}<i|+(|a_{od}|+1)\bar d_k} d_k(x^{(a)}) dx_{c_{od}<i} dx_kdx_i^{c_i-1}dx_{c>i},\\
\end{aligned}
$$
from which we obtain
$$
\begin{aligned}
J_3=&c_i\sum_{l=1}^{m+n}(-1)^{(|b_{od}|+1)\bar d_l+|c_{od}|+(|a_{od}|-1)|b_{od}|}d_l(x^{(b)})dx_{c_{ev}}dx_l\\
&\cdot(\sum_{k=1}^{m+n}(-1)^{(1+\bar d_k)|c_{od}<i|+(|a_{od}|+1)\bar d_k} d_k(x^{(a)}) dx_{c_{od}<i} dx_kdx_i^{c_i-1}dx_{c>i})\\
=&c_i\sum_{l=1}^{m+n}\sum_{k=1}^{m+n}(-1)^{(|b_{od}|+1)\bar d_l+|c_{od}|+(|a_{od}|-1)|b_{od}|+(1+\bar d_k)|c_{od}<i|+(|a_{od}|+1)\bar d_k}\\
&\cdot d_l(x^{(b)})dx_{c_{ev}}dx_l d_k(x^{(a)})dx_{c_{od}<i} dx_kdx_i^{c_i-1} dx_{c>i}\\
&(\text{using $\overline{dx_{c_{ev}}}=\0$,  $\overline{dx_l}=\bar d_l$, and $\overline{d_k(x^{(a)})}=\overline{|a_{od}|}-\bar d_k$})\\
=&c_i\sum_{l=1}^{m+n}\sum_{k=1}^{m+n}(-1)^{(|b_{od}|+1)\bar d_l+|c_{od}| +(|a_{od}|-1)|b_{od}|+(1+\bar d_k)|c_{od}<i|+(|a_{od}|+1)\bar d_k+\bar d_l(|a_{od}|-\bar d_k)}\\
&\cdot d_l (x^{(b)})d_k(x^{(a)})dx_{c_{ev}}dx_ldx_{c_{od}<i}dx_k dx_i^{c_i-1}dx_{c>i}.\\
\end{aligned}
$$
We decompose this summation into the sum of four summations $J_{31}, J_{32}, J_{33}$, and $J_{34}$,  to which correspond respectively the indices $(l>m, k\leq m)$, $(l\leq m, k>m)$, $(l\leq m, k\leq m)$, and $(l>m, k>m)$.\par
Then $$
\begin{aligned}
J_{31}=&c_i\sum_{l>m}\sum_{k\leq m}(-1)^{|b_{od}|+1+|c_{od}| +(|a_{od}|-1)|b_{od}|+|c_{od}<i|+|a_{od}|}\\
&d_l(x^{(b)})d_k(x^{(a)})dx_{c_{ev}}dx_ldx_{c_{od}<i} dx_k dx_i^{c_i-1} dx_{c>i},\\
\end{aligned}
$$
in which, using $$
\begin{aligned}
dx_{c_{od}<i}dx_k=&(-1)^{|c_{od}<i|}dx_k dx_{c_{od}<i},\\
dx_ldx_k=&-dx_kdx_l,\\
\end{aligned}
$$ and $dx_{c_{ev}}dx_k=(-1)^{|c_{ev}>k|}dx_{c_{ev}+\e_k}$,   we have $$ \begin{aligned}
dx_{c_{ev}}dx_ldx_{c_{od}<i}  dx_kdx_i^{c_i-1} dx_{c>i}=&(-1)^{|c_{ev}>k|+|c_{od}<i|+1}\\
&dx_{c_{ev}+\e_k}dx_ldx_{c_{od}-\e_i}.\\
\end{aligned}
$$
Recall the notation $I_{31}$, $I_{32}$, and $I_{33}$.
Then we have $$\begin{aligned}
J_{31}=&c_i\sum_{l>m}\sum_{k\leq m}(-1)^{|b_{od}|+|c_{od}|+(|a_{od}|-1)|b_{od}|+|a_{od}|+|c_{ev}>k|}d_l(x^{(b)})d_k(x^{(a)})dx_{c_{ev}+\e_k}dx_l dx_{c_{od}-\e_i}\\
&(\text{using $|(c-\e_i)_{od}|=|c_{od}|-1$})\\
=&I_{31}.
\end{aligned}
$$
 Since
$$
\begin{aligned}
J_{32}=&c_i\sum_{l\leq m}\sum_{k>m}(-1)^{|c_{od}|+(|a_{od}|-1)|b_{od}|+|a_{od}|+1}d_l(x^{(b)})d_k(x^{(a)})dx_{c_{ev}}dx_ldx_{c_{od}<i} dx_k dx_i^{c_i-1}dx_{c>i}\\
=&c_i\sum_{l\leq m}\sum_{k>m}(-1)^{|c_{od}|+(|a_{od}|-1)|b_{od}|+|a_{od}|+1}d_l(x^{(b)})d_k(x^{(a)})dx_{c_{ev}}dx_ldx_{c_{od}+\e_k-\e_i}\\
\end{aligned}
$$
and $|c_{od}+\e_k-\e_i|=|c_{od}|$, we have $J_{32}=I_{32}$.\par
 Since $$
J_{33}=c_i\sum_{k\leq m}\sum_{l\leq m}(-1)^{|c_{od}|+(|a_{od}|-1)|b_{od}|+|c_{od}<i|}
d_l(x^{(b)})d_k(x^{(a)})dx_{c_{ev}}dx_ldx_{c_{od}<i} dx_k dx_i^{c_i-1}dx_{c>i},
$$
in which, using $dx_{c_{od}<i}dx_k=(-1)^{|c_{od}<i|}dx_kdx_{c_{od}<i}$, we have
$$
\begin{aligned}
dx_{c_{ev}}dx_ldx_{c_{od}<i} dx_k dx_i^{c_i-1}dx_{c>i}=&(-1)^{|c_{od}<i|}dx_{c_{ev}}dx_ldx_kdx_{c_{od}-\e_i}\\
=&(-1)^{|c_{od}<i|+1}dx_{c_{ev}}dx_kdx_ldx_{c_{od}-\e_i}\\
&(\text{using $dx_{c_{ev}}dx_k=(-1)^{|c_{ev}>k|}dx_{c_{ev}+\e_k}$})\\
=&(-1)^{|c_{ev}>k|+|c_{od}<i|+1}dx_{c_{ev}+\e_k}dx_ldx_{c_{od}-\e_i},
\end{aligned}
$$
we obtain
$$\begin{aligned}
J_{33}=&c_i\sum_{k\leq m}\sum_{l\leq m}(-1)^{|c_{od}|+(|a_{od}|-1)|b_{od}|+|c_{ev}>k|+1} d_l(x^{(b)})d_k(x^{(a)})dx_{c_{ev}+\e_k}dx_ldx_{c_{od}-\e_i}\\
&(\text{using $|c_{od}-\e_i|=|c_{od}|-1$})\\
&=I_{33}.\\
\end{aligned}
$$
For $l>m$ and $k>m$, since $\bar d_l=\bar d_k=\1$, $|(c+\e_k-\e_i)_{od}|=|c_{od}|$, and $dx_ldx_j=dx_jdx_l$,  $dx_kdx_j=dx_jdx_k$ for all $j>m$, we see that $J_{34}$ and $I_{34}$ are both equal to
$$c_i\sum_{l>m}\sum_{k>m}(-1)^{|a_{\1}||b_{\1}|+1+|c_{od}|}(d_lx^{(b)})(d_kx^{(a)})dx_{c+\e_l+\e_k-\e_i}.
$$
Thus, we obtain $J_3=I_3$, which completes the proof of the equation $(*)$ for the case $i>m$.
\subsubsection{Case 2. $i\leq m$}
Using Lemma 4.10 (1), together with $\overline{x^{(a)}d_i}=\overline{x^{(a)}}=\overline{|a_{od}|}\in\mathbb Z_2$,  we have
$$
\begin{aligned}
x^{(a)}d_i\cdot x^{(b)}dx_c=&x^{(a)}d_i(x^{(b)})dx_c+(-1)^{|a_{od}||b_{od}|}x^{(b)}(x^{(a)}d_i\cdot dx_c)\\
=&x^{(a)}d_i(x^{(b)})dx_c\\
+&c_i\sum_{k=1}^{m+n}(-1)^{|a_{od}||b_{od}|+(|a_{od}|+1)\bar d_k}x^{(b)}d_k(x^{(a)})dx_{c<i}dx_kdx_{c>i},\\
\end{aligned}
$$
and hence, using $\overline{x^{(a)}d_i(x^{(b)})}=\overline{|a_{od}|+|b_{od}|}$, $dx_{c<i}dx_kdx_{c>i}=\alpha dx_{c-\e_i+\e_k}$ for some $\alpha\in \{1, -1\}$,  and $\overline{x^{(b)}d_k(x^{(a)})}=\overline{|a_{od}|}+\overline{|b_{od}|}-\bar d_k$,
$$
\begin{aligned}
\delta (x^{(a)}d_i\cdot x^{(b)}dx_c)=&\sum_{l=1}^{m+n}(-1)^{(|a_{od}|+|b_{od}|+1)\bar d_l+|c_{od}|}d_l(x^{(a)} d_i(x^{(b)}))dx_{c_{ev}}dx_ldx_{c_{od}}\\
&+c_i\sum_{k=1}^{m+n}\sum_{l=1}^{m+n}(-1)^{|a_{od}||b_{od}|+(|a_{od}|+1)\bar d_k+(|a_{od}|+|b_{od}|-\bar d_k+1)\bar d_l+|(c-\e_i+\e_k)_{od}|}\\
&d_l(x^{(b)}d_k(x^{(a)}))\check{l}(dx_{c<i}dx_kdx_{c>i})\\
=&I_1+I_2+I_3+I_4,\\
\end{aligned}
$$
where, using $$d_l(x^{(a)}d_i(x^{(b)}))=d_l(x^{(a)})d_i(x^{(b)})+(-1)^{|a_{od}|\bar d_l}x^{(a)}d_ld_i(x^{(b)})$$ and the similar formula for $d_l(x^{(b)}d_k(x^{(a)}))$,
$$
\begin{aligned}
I_1=&:\sum_{l=1}^{m+n}(-1)^{(|a_{od}|+|b_{od}|+1)\bar d_l+|c_{od}|+|a_{od}|\bar d_l}x^{(a)}d_ld_i(x^{(b)})dx_{c_{ev}}dx_ldx_{c_{od}}\\
=&\sum_{l=1}^{m+n}(-1)^{(|b_{od}|+1)\bar d_l+|c_{od}|}x^{(a)}d_ld_i(x^{(b)})dx_{c_{ev}}dx_ldx_{c_{od}},
\end{aligned}
$$
$$I_2=:\sum_{l=1}^{m+n}(-1)^{(|a_{od}|+|b_{od}|+1)\bar d_l+|c_{od}|}d_l(x^{(a)})d_i(x^{(b)})dx_{c_{ev}}dx_ldx_{c_{od}},$$

$$
\begin{aligned}
I_3=:&c_i\sum_{k=1}^{m+n}\sum_{l=1}^{m+n}(-1)^{|a_{od}||b_{od}|+(|a_{od}|+1)\bar d_k+(|a_{od}|+|b_{od}|-\bar d_k+1)\bar d_l+|(c-\e_i+\e_k)_{od}|}\\
&\cdot d_l(x^{(b)})d_k(x^{(a)})\check{l}(dx_{c<i}dx_kdx_{c>i}),\\
\end{aligned}
$$
and
$$
\begin{aligned}
I_4=:&c_i\sum_{k=1}^{m+n}\sum_{l=1}^{m+n}(-1)^{|a_{od}||b_{od}|+(|a_{od}|+1)\bar d_k+(|a_{od}|+|b_{od}|-\bar d_k+1)\bar d_l+|(c-\e_i+\e_k)_{od}|+|b_{od}|\bar d_l}\\
&\cdot x^{(b)}d_ld_k(x^{(a)})\check{l}(dx_{c<i}dx_kdx_{c>i}).\\
\end{aligned}
$$
We are now ready to prove the equation $(*)$ for $i\leq m$.\par
Step 1:  $I_4=0$.\par
We write $I_4=I_{41}+I_{42}+I_{43}+I_{44}$,  where $I_{41}, I_{42}, I_{43}$, and $I_{44}$ are the sums of terms in $I_4$ respectively corresponding to the indices $(k\leq m, l\leq m)$, $(k>m, l>m)$, $(k\leq m, l>m)$, and $(k>m, l\leq m)$.\par
For $k\leq m$, set $$ick=:\begin{cases} i<c<k, &\text{if $i\leq k$}\\
 k<c<i, &\text{if $k<i$,}\\
 \end{cases}$$ where $ick$, if $i=k$, is by convention the $0$-tuple in $\mathbf N^{m+n}$.\par
 Let $k\leq m$. Since $dx_{c<i}dx_kdx_{c>i}=(-1)^{|ic k|}dx_{c-\e_i+\e_k}$, we have $$
\begin{aligned}
\check{l}(dx_{c<i}dx_kdx_{c>i})=&(-1)^{|ic k|}\check{l}(dx_{c-\e_i+\e_k})\\
=&(-1)^{|ic k|}dx_{(c-\e_i+\e_k)_{ev}}dx_ldx_{c_{od}}\\
=&(-1)^{|ic k|+|(c-\e_i)_{ev}>k|}dx_{(c-\e_i)_{ev}}dx_kdx_ldx_{c_{od}}.\\
\end{aligned}
$$
 If $(c-\e_i)_k=0$, we claim that $$(1)\ \ (-1)^{|ic k|+|(c-\e_i)_{ev}>k|}=(-1)^{|c_{ev}>i|}.$$
The claim is clear for $i=k$. For $i<k$, we have    $$
\begin{aligned}
(-1)^{|ic k|+|(c-\e_i)_{ev}>k|}&=(-1)^{|i<c<k|+|k<(c-\e_i)\leq m|}\\
&=(-1)^{|i<c<k|+|k<c\leq m|}\\
&(\text{using $(c-\e_i)_k=c_k=0$})\\
&=(-1)^{|i<c<k|+|k\leq c\leq m|}\\
&=(-1)^{|i<c\leq m|}\\
&=(-1)^{|c_{ev}>i|};\\
\end{aligned}
$$
for $i>k$, the claim may be verified similarly.\par
  If $(c-\e_i)_k=1$, then $k\neq i$ and hence $c_k=1$; therefore, we have $$(2)\ \ dx_{c<i}dx_kdx_{c>i}=0=dx_{(c-\e_i)_{ev}}dx_kdx_ldx_{c_{od}}.$$ From the formulas $(1)$ and $(2)$, we obtain
$$(3)\ \ \check{l}(dx_{c<i}dx_kdx_{c>i})=(-1)^{|c_{ev}>i|}dx_{(c-\e_i)_{ev}}dx_kdx_ldx_{c_{od}}.$$

Then, using $|(c-\e_i+\e_k)_{od}|=|c_{od}|$ for $k\leq m$,  we have $$I_{41}=c_i\sum_{k\leq m}\sum_{l\leq m}(-1)^{|a_{od}||b_{od}|+|c_{od}| +|c_{ev}>i|}x^{(b)}d_ld_k(x^{(a)})dx_{(c-\e_i)_{ev}}dx_kdx_ldx_{c_{od}}=0,
$$
 by Lemma 4.8 (1).
\par
For $k>m$ and $l>m$,  since
$$\begin{aligned}
\check{l}(dx_{c<i}dx_kdx_{c>i})=&\check{l}((-1)^{|c_{ev}>i|}dx_{c-\e_i+\e_k})\\
=&(-1)^{|c_{ev}>i|}dx_{(c-\e_i)_{ev}}dx_ldx_kdx_{c_{od}},\\
\end{aligned}
$$
 we have
$$
\begin{aligned}
I_{42}=&c_i\sum_{k>m}\sum_{l>m}(-1)^{|a_{od}|b_{od}|+|a_{od}|+1+|a_{od}|+|b_{od}|+|(c-\e_i+\e_k)_{od}|+|b_{od}|}\\
&\cdot x^{(b)}d_ld_k(x^{(a)})\check{l}(dx_{c<i} dx_kdx_{c >i})\\
=&c_i\sum_{k>m}\sum_{l>m}(-1)^{|a_{od}||b_{od}|+|c_{od}| +|c_{ev}>i|}x^{(b)}d_ld_k(x^{(a)})dx_{(c-\e_i)_{ev}}dx_ldx_kdx_{c_{od}}\\
=&0
\end{aligned}
$$
by Lemma 4.8 (3).\par
Using the formula $(3)$  and $\bar d_k=\0$ for $k\leq m$, we have
$$
\begin{aligned}
I_{43}&=c_i\sum_{k\leq m}\sum_{l>m}(-1)^{|a_{od}||b_{od}|+|a_{od}|+1+|c_{od}|+|c_{ev}>i|}x^{(b)}d_ld_k(x^{(a)})dx_{(c-\e_i)_{ev}}dx_kdx_ldx_{c_{od}}\\
&(\text{using $d_kd_l=d_ld_k\in U(W)$})\\
&=-c_i\sum_{k\leq m}\sum_{l>m}(-1)^{|a_{od}||b_{od}|+|a_{od}|+|c_{od}|+|c_{ev}>i|}x^{(b)}d_kd_l(x^{(a)})dx_{(c-\e_i)_{ev}}dx_kdx_ldx_{c_{\1}}\\
\end{aligned}
$$

For $k>m$ and $l\leq m$, since $dx_{c<i}dx_kdx_{c>i}=(-1)^{|c_{ev}>i|}dx_{c-\e_i+\e_k}$, $\bar d_k=\1$, $\bar d_l=\0$, and $|(c-\e_i+\e_k)_{od}|=|c_{od}|+1$,  we have
$$
\begin{aligned}
I_{44}=&c_i\sum_{k>m}\sum_{l\leq m}(-1)^{|a_{od}||b_{od}|+|a_{od}|+|c_{od}|}x^{(b)}d_ld_k(x^{(a)})
\check{l}(dx_{c<i}dx_kdx_{c>i})\\
=&c_i\sum_{k>m}\sum_{l\leq m}(-1)^{|a_{od}||b_{od}|+|a_{od}|+|c_{od}|+|c_{ev}>i|}x^{(b)}d_ld_k(x^{(a)})dx_{(c-\e_i)_{ev}}dx_ldx_kdx_{c_{od}}.\\
\end{aligned}
$$
Then we get $I_{43}+I_{44}=0$, which completes  Step 1.\par

Thus, we have  $\delta(x^{(a)}d_i\cdot x^{(b)}dx_c)=I_1+I_2+I_3$.\par
On the other hand, we have
$$
\begin{aligned}
x^{(a)}d_i\cdot \delta (x^{(b)}dx_c)=&x^{(a)}d_i\cdot \sum_{l=1}^{m+n}(-1)^{(|b_{od}|+1)\bar d_l+|c_{od}|}d_l(x^{(b)})dx_{c_{ev}}dx_ldx_{c_{od}}\\
=&\sum_{l=1}^{m+n}(-1)^{(|b_{od}|+1)\bar d_l+|c_{od}|}x^{(a)}d_id_l(x^{(b)})dx_{c_{ev}}dx_ldx_{c_{od}}\\
&+\sum_{l=1}^{m+n}(-1)^{(|b_{od}|+1)\bar d_l+|c_{od}|+(|b_{od}|-\bar d_l)|a_{od}|} d_l(x^{(b)})x^{(a)}d_i\cdot (dx_{c_{ev}}dx_ldx_{c_{od}})\\
&(\text{using Lemma 4.10 (1)})\\
=&\sum_{l=1}^{m+n}(-1)^{(|b_{od}|+1)\bar d_l+|c_{od}|}x^{(a)}d_id_l(x^{(b)})dx_{c_{ev}}dx_ldx_{c_{od}}\\
&+c_i\sum_{l=1}^{m+n}(-1)^{(|b_{od}|+1)\bar d_l+|c_{od}|+(|b_{od}|-\bar d_l)|a_{od}|}\\
&\cdot  d_l(x^{(b)})(\sum_{k=1}^{m+n}
(-1)^{(|a_{od}|+1)\bar d_k}d_k(x^{(a)})dx_{c_{ev}<i}dx_kdx_{c_{ev}>i})dx_ldx_{c_{od}}\\
&(\text{using $\overline{dx_{c_{ev}}}=\0$})\\
&+\sum_{l=1}^{m+n}(-1)^{(|b_{od}|+1)\bar d_l+|c_{od}|+(|b_{od}|-\bar d_l)|a_{od}|} d_l(x^{(b)})dx_{c_{ev}}
(x^{(a)}d_i\cdot dx_l)dx_{c_{od}}\\
=&J_1+J_3+J_2,\\
\end{aligned}
$$
where
$$J_1=:\sum_{l=1}^{m+n}(-1)^{(|b_{od}|+1)\bar d_l+|c_{od}|}x^{(a)}d_id_l(x^{(b)})dx_{c_{ev}}dx_ldx_{c_{od}},
$$
$$
\begin{aligned}
&(\text{applying Lemma 4.3 to $x^{(a)}d_i\cdot dx_l$,  and using $\bar d_l=\0$ for $l=i$})\\
J_2&=:\sum_{k=1}^{m+n}(-1)^{|c_{od}|+|a_{od}||b_{od}|+(|a_{od}|+1)\bar d_k}d_i(x^{(b)})d_k(x^{(a)})dx_{c_{ev}}dx_kdx_{c_{od}},\\
\end{aligned}
$$
and
$$
\begin{aligned}
J_3=:&c_i\sum_{l=1}^{m+n}\sum_{k=1}^{m+n}(-1)^{(|b_{od}|+1)\bar d_l+|c_{od}|+(|b_{od}|-\bar d_l)|a_{od}|+(|a_{od}|+1)\bar d_k}\\
& d_l(x^{(b)})d_k(x^{(a)})dx_{c_{ev}<i}dx_kdx_{c_{ev}>i}dx_ldx_{c_{od}}.\\
\end{aligned}
$$
Step 2: $J_i=I_i,  i=1, 2, 3$.\par
Recall that $I_1=\sum_{l=1}^{m+n}(-1)^{(|b_{od}|+1)\bar d_l+|c_{od}|}x^{(a)}d_ld_i(x^{(b)})dx_{c_{ev}}dx_ldx_{c_{od}}$.
Since $$d_ld_i=d_id_l\in U(W),$$  we have $J_1=I_1$.\par

Recall that $I_2=\sum_{l=1}^{m+n}(-1)^{(|a_{od}|+|b_{od}|+1)\bar d_l+|c_{od}|}d_l(x^{(a)})d_i(x^{(b)})dx_{c_{ev}}dx_ldx_{c_{od}}$.
Since $$d_l(x^{(a)})d_i(x^{(b)})=(-1)^{(|a_{od}|-\bar d_l)|b_{od}|}d_i(x^{(b)})d_l(x^{(a)}),$$ we obtain
$$
\begin{aligned}
I_2=&\sum_{l=1}^{m+n}(-1)^{(|a_{od}|+|b_{od}|+1)\bar d_l+|c_{od}|+(|a_{od}|-\bar d_l)|b_{od}|}
d_i(x^{(b)})d_l(x^{(a)})dx_{c_{ev}}dx_ldx_{c_{od}}\\
=&\sum_{l=1}^{m+n}(-1)^{|a_{od}||b_{od}|+(|a_{od}|+1)\bar d_l+|c_{od}|} d_i(x^{(b)})d_l(x^{(a)})dx_{c_{ev}}dx_ldx_{c_{od}}\\
=&J_2.\\
\end{aligned}
$$
Recall that
$$
\begin{aligned}
I_3=&c_i\sum_{k=1}^{m+n}\sum_{l=1}^{m+n}(-1)^{|a_{od}||b_{od}|+(|a_{od}|+1)\bar d_k+(|a_{od}|+|b_{od}|-\bar d_k+1)\bar d_l+|(c-\e_i+\e_k)_{od}|}\\
&\cdot d_l(x^{(b)})d_k(x^{(a)})\check{l}(dx_{c<i}dx_kdx_{c>i}).\\
\end{aligned}
$$
To prove $I_3=J_3$, we write $I_3=I_{3,\ k\leq m}+I_{3,\ k>m}$, where $I_{3,\ k\leq m}$ and $I_{3,\ k>m}$ are the sums of the terms in $I_3$ correspond respectively to the indices $k\leq m$ and $k>m$. Similarly we write
$J_3=J_{3,\ k\leq m}+J_{3,\ k>m}$. \par
If $c_i=0$, then clearly we have $I_3=J_3$. Thus, we assume $c_i=1$.\par
For $k\leq m$, since $dx_{c<i}dx_kdx_{c>i}=(-1)^{|kc i|}dx_{c-\e_i+\e_k}$, we have
$$
\begin{aligned}
\check{l} (dx_{c<i}dx_k dx_{c>i})=&(-1)^{|kc i|}\check{l} (dx_{c-\e_i+\e_k})\\
=&(-1)^{|kc i|}dx_{(c-\e_i+\e_k)_{ev}}dx_ldx_{c_{od}}\\
=&dx_{c<i}dx_kdx_{c_{ev}>i}dx_ldx_{c_{od}},\\
\end{aligned}
$$
together with $(c-\e_i+\e_k)_{od}=c_{od}$, implying that
$$
\begin{aligned}
I_{3,\ k\leq m}=&c_i\sum_{k\leq m}\sum_{l=1}^{m+n}(-1)^{|a_{od}||b_{od}|+(|a_{od}|+|b_{od}|+1)\bar d_l+|c_{od}|}\\
&\cdot d_l(x^{(b)})d_k(x^{(a)})dx_{c<i}dx_kdx_{c_{ev}>i}dx_ldx_{c_{od}}.\\
\end{aligned}
$$
Meanwhile, we have
$$
\begin{aligned}
J_{3,\ k\leq m}=&c_i\sum_{k\leq m}\sum_{l=1}^{m+n}(-1)^{(|b_{od}|+1)\bar d_l+|c_{od}| +(|b_{od}|-\bar d_l)|a_{od}|}\\
&\cdot d_l(x^{(b)})d_k(x^{(a)})dx_{c_{ev}<i}dx_kdx_{c_{ev}>i}dx_ldx_{c_{od}}.\\
\end{aligned}
$$
Since the $(m+n)$-tuple $c<i$ is the same as the $(m+n)$-tuple $c_{ev}<i$,  we obtain $I_{3,\ k\leq m}=J_{3,\ k\leq m}$.\par
For $k>m$, since $dx_{c<i}dx_kdx_{c>i}=(-1)^{|c_{ev}>i|}dx_{c-\e_i+\e_k}$,
$(c-\e_i+\e_k)_{ev}=(c-\e_i)_{ev}$, and  $(c-\e_i+\e_k)_{od}=c_{od}+\e_k$, we have
$$
\begin{aligned}
\check{l}(dx_{c<i}dx_kdx_{c>i})=&(-1)^{|c_{ev}>i|}\check{l}(dx_{c-\e_i+\e_k})\\
=&(-1)^{|c_{ev}>i|}dx_{(c-\e_i)_{ev}}dx_ldx_{c_{od}+\e_k}\\
=&(-1)^{|c_{ev}>i|}dx_{(c-\e_i)_{ev}}dx_ldx_kdx_{c_{od}},\\
\end{aligned}
$$
which, together with $dx_ldx_k=(-1)^{\bar d_l+1}dx_kdx_l$ and $|(c-\e_i+\e_k)_{od}|=|c_{od}|+1$, implies that
$$
\begin{aligned}
I_{3,\ k>m}=&c_i\sum_{k>m}\sum_{l=1}^{m+n}(-1)^{|a_{od}|b_{od}|+|a_{od}|+1+(|a_{od}|+|b_{od}|)\bar d_l+|c_{od}|+1+|c_{ev}>i|}\\
&\cdot d_l(x^{(b)})d_k(x^{(a)})dx_{(c-\e_i)_{ev}}dx_ldx_kdx_{c_{od}}\\
=&c_i\sum_{k>m}\sum_{l=1}^{m+n}(-1)^{|a_{od}||b_{od}|+|a_{od}|+(|a_{od}|+|b_{od}|)\bar d_l+|c_{od}|+|c_{ev}>i|+\bar d_l+1}\\
&\cdot d_l(x^{(b)})d_k(x^{(a)})dx_{(c-\e_i)_{ev}}dx_kdx_ldx_{c_{od}}.
\end{aligned}
$$
Meanwhile, since $dx_kdx_{c_{ev}>i}=(-1)^{|c_{ev}>i|}dx_{c_{ev}>i}dx_k$ for $k>m$, we have
$$
\begin{aligned}
J_{3,\ k>m}=&c_i\sum_{k>m}\sum_{l=1}^{m+n}(-1)^{(|b_{od}|+1)\bar d_l+|c_{od}|+(|b_{od}|-\bar d_l)|a_{od}|+|a_{od}|+1+|c_{ev}>i|}\\
&\cdot d_l(x^{(b)})d_k(x^{(a)})dx_{c_{ev}-\e_i}dx_kdx_ldx_{c_{od}}.\\
\end{aligned}
$$
Since $(c-\e_i)_{ev}=c_{ev}-\e_i$, we obtain $I_{3, k>m}=J_{3, k>m}$, and hence $I_3=J_3$.\par  This completes the proof of the equation $(*)$, and the theorem follows.
\subsection{The reduced de Rham complex}
From above, we have a complex of $\bar W$-modules
$$
0\rightarrow \Omega_0\overset{\delta}{\rightarrow} \Omega_1\overset{\delta}{\rightarrow} \dots \overset{\delta}{\rightarrow} \Omega_s\overset{\delta}{\rightarrow} \Omega_{s+1}\overset{\delta}{\rightarrow} \cdots\ ,
$$
which is referred to as the {\sl de Rham complex}.\par
For every $s\geq p$, let  $I_s$ be the free $A$-submodule of $\Omega_s$ with  basis $$
B_s=:\{dx_c| c\in \Gamma_s,  c_i\geq p\  \text{for some} \ i>m\}.$$
\begin{lemma}For each $s\geq p$, $I_s$ is a $\bar W$--submodule of  $\Omega_s$.
\end{lemma}
\begin{proof} Since $\Omega_s$ is a restricted $\bar W$-module, it suffices to show that $I_s$ is a $W$-submodule of $\Omega_s$.\par
Let  $x^{(a)}d_j\in W$ and  $x^{(b)}dx_c\in I_s$ with $dx_c\in B_s$.  If $j\leq m$, then we have $$x^{(a)}d_j \cdot x^{(b)}dx_c=x^{(a)}d_j(x^{(b)}) dx_c+(-1)^{(|a_{od}|-\bar d_j)|b_{od}|} x^{(b)}(x^{(a)}d_j\cdot dx_c)\in I_s$$ by using Lemma 4.10(1).
Similarly, if $j>m$, then we get $x^{(a)}d_j \cdot x^{(b)}dx_c\in I_s$ by using Lemma 4.10 (3). This completes the proof.
\end{proof}
\begin{lemma} $\delta(I_s)\subseteq I_{s+1}$ for all $s\geq p$.
\end{lemma}
\begin{proof} Let $x^{(b)}dx_c\in I_s$. Then there exists $i>m$ with $c_i\geq p$. Since
$$\delta(x^{(b)}dx_c)=\sum_{l=1}^{m+n}(-1)^{(|b_{od}|+1)\bar d_l+|c_{od}|} d_l(x^{(b)})dx_{c_{ev}}dx_ldx_{c_{od}},
$$
 and the power of $dx_i$ in each nonzero monomial $$dx_{c_{ev}}dx_ldx_{c_{od}}=\begin{cases} (-1)^{|c_{ev}>l|}dx_{c+\e_l}, &\text{if $l\leq m$}\\
 dx_{c+\e_l}, &\text{if $l>m$}\\
 \end{cases}$$
  is $c_i+\delta_{li}\geq p$,   we obtain $\delta(x^{(b)}dx_c)\in I_{s+1}$. Then the lemma follows.
\end{proof}
 Set $$\Omega^{red}_s=:\begin{cases} \Omega_s, & \text{if $s<p$}\\
 \Omega_s/I_s, &\text{if $s\geq p$.}\\
 \end{cases}
 $$  Then we obtain an induced complex of $\bar W$-modules
$$
0\rightarrow \Omega^{red}_0\rightarrow \Omega^{red}_1\rightarrow \cdots \rightarrow \Omega^{red}_p\rightarrow \Omega^{red}_{p+1}\rightarrow \cdots \rightarrow \Omega^{red}_N\rightarrow 0,
$$
where $N=n(p-1)+m$.\par
 For each $0\leq s\leq N-1$, we denote the homomorphism $\Omega_s^{red}\rightarrow \Omega^{red}_{s+1}$, induced by $\delta$, also by $\delta$ for simplicity. The canonical image of every element $x^{(a)}dx_c$ in $\Omega^{red}_s$ is also denoted by  $x^{(a)}dx_c$.  We call this induced complex the {\sl reduced de Rham complex}.\par
\section{Simple $\bar W$-modules with atypical weights}
In this section, we construct restricted simple $\bar W$-modules with atypical weights  using the reduced de Rham complex.\par
Let $\bar W=\oplus_i \bar W_i$ (resp. $W=\oplus_i W_i$) be the standard grading on $\bar W$ (resp. $W$). Note that $\bar W_i=W_i$ for all $i\geq -1$. Put $\bar W^i=:\sum_{j\geq i} \bar W_i$(resp. $W^i=:\sum_{j\geq i} W_i$). Thus, we have $\bar W^i=W^i$ for all $i\geq -1$. \par

There are standard restricted subalgebras of $\bar W$ that will be referred to throughout the paper. They are
$$N_{0}^-=\sum _{i>j}\mathbb Fx_id_j, \ \mathfrak h=\sum_i \mathbb F x_id_i, \ N_0^+=\sum_{i<j}\mathbb Fx_id_j$$
$$N^+=N_0^++W^1, \ B=\mathfrak h+N^+.
$$
Let $M=M_{\0}\oplus M_{\1}$ be a $B$-module. Let $\l=(\l_1, \dots, \l_{m+n})\in \mathbb F^{m+n}$ and set $$M_{\l}=\{m\in M|x_id_i\cdot m=\l_im\ \text{for all}\ 1\leq i\leq m+n\}.$$ An element of $M_{\l}$ is a {\sl weight vector} ({\sl of weight $\l$}). A nonzero homogeneous element $m\in M_{\l}$ is a {\sl maximal vector} ({\sl of highest weight $\l$}) provided $N^+\cdot m=0$.\par
Let $L=L_{\0}\oplus L_{\1}$ be a restricted Lie superalgebra and let $V=V_{\0}\oplus V_{\1}$ be a $L$-module. If $(x^{[p]}-x^p)\cdot V=0$ for all $x\in L_{\0}$. Then we say that $V$ is a restricted $L$-module or, equivalently, a $u(L)$-module.\par
Now suppose $M$ is a restricted $\bar W$-module and let $0\neq m\in M_{\l}$. Then we have $$\l_i^pm-\l_im=(x_id_i)^p\cdot m-x_id_i\cdot m=0,$$ implying $\l_i\in \mathbb F_p$ for all $i$, where $\mathbb F_p$ is the prime subfield of $\mathbb F$.
In particular, if $M$ has a maximal vector of weight $\l$, then $\l\in \mathbb F_p^{m+n}$.\par
The following lemma follows from a similar argument as that used in \cite[Lemma 2.1]{hol}.
\begin{lemma} Let $M=M_{\0}\oplus M_{1}$ be a restricted $\bar W$-module. The following conditions are equivalent.\par
(1) $M$ is nonzero and is generated by each of its maximal vectors.\par
(2) $M$ is simple.
\end{lemma}

\subsection{Restricted simple $\text{gl}_{m|n}$-modules}
 In this subsection, we determine the restricted simple modules for the general linear Lie superalgebra $\text{gl}_{m|n}$.\par
 Let $V=V_{\0}\oplus V_{\1}$ be the natural $\text{gl}_{m|n}$-module
with basis $v_1, \dots, v_{m+n}$ such that $V_{\0}=\langle v_1,\dots, v_m\rangle$ and $V_{\1}=\langle v_{m+1}, \dots, v_{m+n}\rangle$. Then the Lie superalgebra $\text{gl}_{m|n}$ has a basis $\{e_{ij}, \  1\leq i,j\leq m+n\}$ such that $e_{ij}\cdot v_k=\delta_{jk} v_i$ for any $1\leq k\leq m+n$.\par
The Lie superalgebra $\text{gl}_{m|n}$ is restricted, with the $p$-mapping the $p$th power mapping on $(\text{gl}_{m|n})_{\0}$.
 Let $$H=:\langle e_{ii}|1\leq i\leq m+n\rangle\subseteq (\text{gl}_{m|n})_{\0}.$$ Then $H$ is a maximal torus of $\text{gl}_{m|n}$(Ref. \cite[2.4]{sf}), in which we have $e_{ii}^{[p]}=e_{ii}$, $1\leq i\leq m+n$.  \par
   Let $M=M_{\0}\oplus M_{\1}$ be a $\text{gl}_{m|n}$-module. For $\l=(\l_1,\dots, \l_{m+n})\in \mathbb F^{m+n}$, set $$M_{\l}=\{m\in M|e_{ii}\cdot m=\l_im \ \text{for}\ 1\leq i\leq m+n\}.$$ Then an element $v\in M_{\l}$ is called a weight vector of weight $\l$. A nonzero homogeneous weight vector $v\in M_{\l}$ is called a maximal vector (of highest weight $\l$) if  $e_{ij}\cdot v=0$ for all $i<j$.
\par
If $M$ is a restricted $\text{gl}_{m|n}$-module and $v\in M$ is a maximal vector of highest weight $\l$. By a similar discussion as that preceding Lemma 5.1,  we get $\l\in \mathbb F_p^{m+n}$.
The natural module $V=V_{\0}\oplus V_{\1}$ given above is  a restricted $\text{gl}_{m|n}$-module, in which $v_1\in V_{\0}$ is a maximal vector of weight $\l=(1,0, \dots, 0)\in \mathbb F_p^{m+n}$.\par
  Define the ($\mathbb Z$-graded) exterior superalgebra $\wedge_{\mathbb F}^s (V)$ as in Section 4. Let $I$ be the two-sided (super) ideal of $\wedge_{\mathbb F}^s (V)$ generated by $v^p_i,\ m+1\leq i\leq  m+n$. Then $I=\oplus _{k\geq p}I_k$ is also $\mathbb Z$-graded.   Define the quotient superalgebra $\bar\wedge_{\mathbb F} ^s (V)=:\wedge_{\mathbb F}^s (V)/I$. Then  $\bar\wedge_{\mathbb F}^s (V)=\oplus_{k=0}^N \bar\wedge_{\mathbb F}^s (V)_k$ is $\mathbb Z$-graded with $N=m+n(p-1)$.\par
 Recall the notation $\Gamma_k$. For each $k\geq 0$, set $$\bar\Gamma_k=:\{c\in \Gamma_k| c_{m+1}, \dots, c_{m+n}\leq p-1\}.$$ Let $\bar\Gamma=\cup_{k\geq 0} \bar\Gamma_k$. \par
 For simplicity, we denote the canonical image of each $v_i$ in  $\bar\wedge_{\mathbb F} ^s (V)$ also by $v_i$.
  Then $\bar\wedge_{\mathbb F}^s (V)$ has a basis $$\{v^c=\Pi_{i=1}^{m+n} v_i^{c_i}|\ \  c\in \bar\Gamma\}$$
  and, for each $0\leq k\leq N$, $\bar\wedge_{\mathbb F}^s (V)_k$ has a basis $\{v^c|\ c\in\bar\Gamma_k\}$.\par
  Remark: By definition, we have $v^c=0$ if $c\notin \bar\Gamma$. In particular, we have $v_i^{-1}=v^{-\e_i}=0$ for any $i$.\par
By an argument similar to that used in the proof of Lemma 4.12, we have each  $I_k$, and hence $I$ itself, is a (restricted) $\text{gl}_{m|n}$-submodule of $\wedge_{\mathbb F}^s (V)$; therefore,  each $\bar\wedge_{\mathbb F}^s (V)_k$ is a (restricted) $\text{gl}_{m|n}$-module.

\begin{lemma}For each $0<k\leq N$, $\bar\wedge_{\mathbb F}^s (V)_k$ has a unique maximal vector.
\end{lemma}
\begin{proof} Let $v^c\in \bar\wedge_{\mathbb F}^s (V)_k$ be a basis vector as above. We denote the natural image of $c$ in $\mathbb F_p^{m+n}$ also by $c$. Since $e_{ii}\cdot v^c=c_iv^c$ for each $i$,  the weight of the vector $v^c$ is $c$, implying that all basis vectors $v^c$ have distinct weights.\par
Let $v^+\in \bar\wedge_{\mathbb F}^s (V)_k$ be a maximal vector. Then we may assume  $v^+=v^c$ for some $c\in \bar\Gamma_k$.\par
For $i<j\leq m$,  since $e_{ij}\cdot v_j=v_i$, we have $e_{ij}\cdot v_j^l=lv_i$, for $l\in \{0, 1\}$,
using which  we have,

$$
\begin{aligned}
e_{ij}\cdot v^c=&e_{ij}\cdot v_1^{c_1}\cdots v_j^{c_j}\cdots v_{m+n}^{c_{m+n}}\\
&(\text{using $\bar e_{ij}=\0$})\\
=&v_1^{c_1}\cdots (e_{ij}\cdot v_j^{c_j})\cdots v_{m+n}^{c_{m+n}}\\
=&c_j v_1^{c_1}\cdots (v_i)\cdots v_{m+n}^{c_{m+n}}\\
=&c_j(-1)^{|icj|}v^{c+\e_i-\e_j}.\\
\end{aligned}
$$
Thus, if there exist $i<j\leq m$ such that $c_i=0$ and $c_j=1$, then we have $e_{ij}\cdot v^c\neq 0$, a contradiction. It follows that if $c_j=1$ for some $j\leq m$, then $c_i=1$ for all $i<j$.\par

For $i\leq m<j$, by induction on $l$, we obtain $e_{ij}\cdot v_j^l=l v_iv_j^{q-1},\ l\geq 0$, using which, together with $\overline{e_{ij}}=\1$,  we have $$
\begin{aligned}
e_{ij}\cdot v^c=&e_{ij}\cdot (v^{c<j}v_j^{c_j}v^{c>j})\\
=&(-1)^{|c_{od}<j|}v^{c<j}(e_{ij}\cdot v_j^{c_j})v^{c>j}\\
=&(-1)^{|c_{od}<j|}c_jv^{c<j}(v_iv_j^{c_j-1})v^{c>j}\\
&(\text{using $0=v_iv_k+(-1)^{\bar v_i\bar v_k}v_kv_i=v_iv_k+v_kv_i$ for all $k$})\\
=&(-1)^{|i<c<j|+|c_{od}<j|}c_j v^{c+\e_i-\e_j}\\
=&(-1)^{|c_{ev}>i|}c_j v^{c+\e_i-\e_j};\\
\end{aligned}
$$
for $m<i<j\leq m+n$, similarly we have $e_{ij}\cdot v_j^l=lv_iv_j^{l-1}$ for $l\geq 0$, using which, together with $\overline{e_{ij}}=\0$,  we have
$$
\begin{aligned}
e_{ij}\cdot v^c=&e_{ij}\cdot (v^{c<j}v_j^{c_j}v^{c>j})\\
=&v^{c<j}(e_{ij}\cdot v_j^{c_j})v^{c>j}\\
=&v^{c<j}(c_jv_iv_j^{c_j-1})v^{c>j}\\
=&c_j v^{c+\e_i-\e_j}.\\
\end{aligned}
$$
From above, we conclude that if $c_j\neq 0$ for some $j>m$,  using $e_{ij}\cdot v^c=0$ for all $i<j$,  then  $c_i=1$ for all $i\leq m$ and  $c_i=p-1$ for all $m<i<j$.\par
  Summarizing, the $\text{gl}_{m|n}$-module $\bar\wedge_{\mathbb F}^s (V)_k$ contains a unique maximal vector $v^+$ such that
$v^+=v_1\cdots v_k$ if $k\leq m$, and  $
v^+=v_1\cdots v_mv_{m+1}^{p-1}\cdots v_{m+q}^{p-1}v_{m+q+1}^{r}$ if $k>m$ and $k-m=q(p-1)+r$ with $0< r\leq p-1$.

\end{proof}
\begin{lemma}For each $0< k\leq N$, the $\text{gl}_{m|n}$-module $\bar\wedge_{\mathbb F}^s (V)_k$ is generated by $v^+$.
\end{lemma}
\begin{proof} Set $$\{0, 1\}^N=:\{(\l_1, \dots, \l_N)\in \mathbf N^N|\l_i\leq 1, \ \text{for all} \ 1\leq i\leq N\}.$$
For each $N$-tuple $\l\in \{0, 1\}^N$, the $N$-tuples $\l>i, i<\l\leq j,\  i\l j$, for  $1\leq i, j\leq N$, are defined similarly as those for $(m+n)$-tuples.\par
Let $u_i=:v_i$ for $i\leq m$; let  $$u_{m+1}=\cdots =u_{m+(p-1)}=:v_{m+1},\  u_{m+(p-1)+1}=\cdots =u_{m+2(p-1)}=:v_{m+2},$$
 and generally,  for any $0\leq l\leq n-1$, $$u_{m+l(p-1)+1}=\cdots=u_{m+(l+1)(p-1)}=:v_{m+l+1}.$$
 Then we can write each $v^c\in \bar\wedge_{\mathbb F}^s (V)_k$ as an ordered product  $$v^c=u^{\lambda}=:u_1^{\l_1}\cdots u_N^{\lambda_N},$$ with $N=m+n(p-1)$,
 such that the $N$-tuple
$\lambda=(\lambda_1, \dots, \lambda_N)\in \{0, 1\}^N$ is defined as follows:
 $$
 \begin{aligned}
 &\lambda_i=c_i\  \text{for}\  i\leq m, \ \text{and,}\\
 &\lambda_{m+1}=\cdots=\lambda_{m+c_{m+1}}=1,\ \lambda_{m+c_{m+1}+1}=\cdots =\lambda_{m+(p-1)}=0,\\
 &\cdots \ \cdots\\
 &\lambda_{m+(n-1)(p-1)+1}=\cdots=\lambda_{m+(n-1)(p-1)+c_{m+n}}=1,\  \lambda_i=0\\
   &\text{for}\ i>m+(n-1)(p-1)+c_{m+n}.\\
 \end{aligned}
 $$
 Then each $c\in \bar\Gamma_k$ corresponds to a unique $\l\in \{0, 1\}^N$ and all $c's$ in $\bar\Gamma_k$ correspond to distinct $N$-tuple $\l$'s in $\{0, 1\}^N$.\par
  For each $v^c\in \bar \wedge_{\mathbb F}^s (V)_k$, write $v^c=u^{\l}$ as above.  Define its {\sl depth}  by $$\text{dep}(v^c)=:|\l>k|=\sum_{i>k}\lambda_i.$$
  Then we see that $\text{dep}(v^c)=0$ if and only if $v^c$ equals $v^+$, the maximal vector in $\bar \wedge_{\mathbb F}^s (V)_k$.\par

  To prove the lemma, it suffices to show that, for each  $c\in \bar\Gamma_k$, $v^c$ is generated by $v^+$. We proceed with induction on $\text{dep}(v^c)$.\par
 If $\text{dep}(v^c)=0$, then $v^c=v^+$. Assume each $v^c$ with $\text{dep}(v^c)\leq l$, $l\geq 0$, is generated by $v^+$. Let $\text{dep}(v^c)=l+1$.
  Write $v^c=u^{\lambda}$ as above. Then there exists $i>k$ such that $\lambda_i=1$, and hence, there exists $j\leq k$ such that $\lambda_j=0$.\par
     Suppose $j\leq m$. Let $v'=u^{\lambda +\e_j-\e_i}$. Then  $\text{dep}(v')<\text{dep}(v^c)$ and hence, by induction hypothesis, $v'$ is generated by $v^+$. If $i\leq m$, let $i'=i$;  if $i>m$, let $m<i'\leq m+n$ be the unique integer  such that $u_i=v_{i'}$.  Then we have
 $$
 \begin{aligned}
 e_{i' j}\cdot v'=&e_{i' j}\cdot u_1^{\lambda_1}\cdots u_j^1\cdots u_i^{0}\cdots u^{\lambda_N}_N\\
 &(\text{using $\bar v_k=\0$ for $k\leq j$})\\
 =&u_1^{\lambda_1}\dots (e_{i' j}\cdot u_j)\cdots u_i^{0}\cdots u_N^{\lambda_N}\\
 &(\text{using $u_j=v_j$, since $j\leq m$})\\
 =&u_1^{\lambda_1}\dots (v_{i'})\cdots u_i^{0}\cdots u_N^{\lambda_N}\\
 =&\a u_1^{\lambda_1}\cdots u_j^0\cdots u_i^1\cdots u_N^{\lambda_N}\\
 =&\a u^{\lambda}\\
 =&\a v^c,\\
\end{aligned}
$$ where $$\a=\begin{cases} (-1)^{|i\lambda j|}, &\text{if $i\leq m$}\\
                     (-1)^{|j<\lambda \leq m|}, &\text{if $i>m$;}
                     \end{cases}$$
                      therefore, $v^c$ is generated by $v^+$.\par
  Suppose $j>m$. Write $v^c=u^{\lambda}$ as above. Then $$u^{\lambda}=u_1^{\lambda_1}\cdots u_m^{\lambda_m}\cdots u_j^0\cdots u_k^{\lambda_k}\cdots u_i^1\cdots u_N^{\lambda_N}.$$ Let $m< j'\leq m+n$ (resp. $m< i'\leq m+n$) be the unique integer such that $u_j=v_{j'}$ (resp. $u_i=v_{i'}$). Then we have $$v^c=v_1^{c_1}\cdots v_m^{c_m}\cdots v_{j'}^{c_{j'}}\cdots v_{i'}^{c_{i'}}\cdots v_{m+n}^{c_{m+n}}$$ such that $c_{j'}<p-1$ and $c_{i'}>0$. Put $v'=v^{c+\e_{j'}-\e_{i'}}$. Then we have $\text{dep}(v')<\text{dep}(v^c)$ and hence, by induction hypothesis, $v'$ is generated by $v^+$.\par
 Since $\overline{e_{i'j'}}=\0$,  we have
 $$
 \begin{aligned}
 e_{i'j'}\cdot v'=&e_{i'j'}\cdot v_1^{c_1}\cdots v_m^{c_m}\cdots v_{j'}^{c_{j'}+1}\cdots v_{i'}^{c_{i'}-1}\cdots v_{m+n}^{c_{m+n}}\\
 =&v_1^{c_1}\cdots v_m^{c_m}\cdots (e_{i'j'}\cdot v_{j'}^{c_{j'}+1})\cdots v_{i'}^{c_{i'}-1}\cdots v_{m+n}^{c_{m+n}}\\
 &(\text{using $\  e_{i'j'}\cdot v_{j'}^{c_{j'}+1}=(c_{j'}+1)v_{i'}v_{j'}^{c_{j'}}$})\\
 =&(c_{j'}+1)v_1^{c_1}\cdots v_m^{c_m}\cdots (v_{i'}v_{j'}^{c_{j'}})\cdots v_{i'}^{c_{i'}-1}\cdots v_{m+n}^{c_{m+n}}\\
 =&(c_{j'}+1)v^c\\
 \end{aligned}
 $$
 and hence $v^c$ is generated by $v^+$. Then the lemma follows.
\end{proof}
  A short computation shows that the weight of the maximal vector $v^+\in\bar \wedge_{\mathbb F}^s(V)_k$ is $$\theta_k=:\begin{cases}\e_1+\cdots +\e_k,\ \ \text{if $0<k\leq m$}\\
  \e_1+\cdots +\e_m+(p-1)\e_{m+1}+\cdots +(p-1)\e_{m+q}+r\e_{m+q+1}, \\
   \text{if $k>m$ and $k-m=q(p-1)+r$ with $0<r\leq p-1$.}\\
  \end{cases}$$
  Note that $\bar\wedge_{\mathbb F}^s (V)_0=\mathbb F$ is the trivial $\text{gl}_{m|n}$-module; therefore, it is simple with the highest weight $\theta_0=:(0, \dots, 0)\in\mathbb F^{m+n}$.\par
  Now applying Lemma 5.2, Lemma 5.3, and an analogue of Lemma 5.1 for $\text{gl}_{m|n}$-modules, we obtain the following theorem.
  \begin{theorem}Let $0\leq k\leq N$. Each  $\bar\wedge_{\mathbb F}^s (V)_k$ is a simple restricted  $\text{gl}_{m|n}$-module of highest weight $\theta_k$.
  \end{theorem}
\begin{definition} Let $V=V_{\0}\oplus V_{\1}$ be a $\mathbb Z_2$-graded vector space. Let $S\subseteq \text{End}_{\mathbb F}V$ be a  subset of homogeneous elements. $S$ is called strictly triangulable on $V$ if there exists a finite sequence $(V_i)_{0\leq i\leq n}$ of $\mathbb Z_2$-graded subspaces of $V$ such that
$$0=V_0\subset V_1\subset \cdots \subset V_n=V, \ f(V_i)\subset V_{i-1}\ \text{for all}\ f\in S.
$$
\end{definition}
Let $\g=\g_{\0}\oplus \g_{\1}$ be a Lie superalgebra. A nonempty set $S\subseteq \g_{\0}\cup \g_{\1}$ is called a Lie set if $S$ is closed under the Lie multiplication. Then the following lemma follows from a similar proof as that for \cite[Theorem 1.3.1]{sf} (Ref.\cite[Lemma 2.2]{zc}).
\begin{lemma} Let $V=V_{\0}\oplus V_{\1}$ be a $\mathbb Z_2$-graded space and $S\subset \text{End}(V)$ be a Lie set satisfying the following conditions.\par
(a) Every element in $S$ is nilpotent.\par
(b) $\langle S\rangle$ is finite dimensional.\par
Then $S$ is strictly triangulable on $V$.
\end{lemma}
A restricted Lie superalgebra $L=L_{\0}\oplus L_{\1}$ is called $p$-nilpotent if, for every $x\in L_{\0}$, there is $r>0$ such that $x^{[p]^r}=0$.
\begin{lemma} Let $L=L_{\0}\oplus L_{\1}$ be a finite dimensional $p$-nilpotent Lie superalgebra, and let $u(L)$ be the restricted enveloping superalgebra of $L$. Then $u(L)L$ is a nilpotent ideal of $u(L)$.
\end{lemma}
\begin{proof}For any $x\in L_{\0}$, we have $x^p=x^{[p]}$ in $u(L)$, hence $x$ is nilpotent. For any $x\in L_{\1}$, we have $[x, x]\in L_{\0}$, so that $2x^2\in L_{\0}$ in $u(L)$. Since $p>3$, we get $x^2\in L_{\0}$ and hence $x$ is nilpotent.
 By Lemma 5.6, the only simple $u(L)$-module, up to isomorphism, is the $1$-dimensional trivial module $M=M_{\0}=\mathbb Fv$.
 Then since $L\cdot v=0$,  $u(L)L$ is the annihilator of $M$.\par
Since $u(L)L$ is a submodule of the (left) regular $u(L)$-module, which is finite dimensional, it has a composition series
$$u(L)L=V_1\supset V_2\supset \cdots \supset V_n=0.$$ To see this, let $V_2$ be a proper $\mathbb Z_2$-graded submodule of $V_1$ with maximal dimension. Then either $V_2=0$, meaning $V_1$ is simple, or $V_2\neq 0$, meaning $V_1/V_2$ is simple. Since $V_1$ is finite dimensional, a composition series is obtained by repeating the process starting with $V_2$ if $V_2\neq 0$ and so on.\par
 Since $(u(L)L)V_i\subset V_{i+1}$ for all $1\leq i<n$, we obtain $(u(L)L)^n=0$,
which completes the proof.
\end{proof}
Let $L$ be a finite dimensional restricted Lie superalgebra such that $$L=\mathfrak n^-\oplus \mathfrak t\oplus \mathfrak n^+,$$ where $\mathfrak t\subseteq L_{\0}$ is a  torus (see \cite[p. 86]{sf}),  both $\mathfrak n^-$ and $\mathfrak n^+$ are  nilpotent and $p$-nilpotent Lie superalgebras. In addition, we assume $[\mathfrak t, \mathfrak n^-]\subseteq \mathfrak n^-$ and $[\mathfrak t, \mathfrak n^+]\subseteq \mathfrak n^+$. Then the subalgebras $\mathfrak b=\mathfrak t+\mathfrak n^+$ and $\mathfrak b^-=\mathfrak t+\mathfrak n^-$ are referred to as Borel subalgebras.\par

 Assume $\{h_1,\dots, h_s\}$ is a basis of $\mathfrak t$ such that $h_i^{[p]}=h_i$ for all $i$.
For each $s$-tuple $\l=(\l_1, \dots, \l_s)\in \mathbb F_p^s$, let $\mathbb Fv_{\l}$ be the $1$-dimensional restricted $\mathfrak b$-module  such that $$h_i\cdot v_{\l}=\l_iv_{\l},\  \mathfrak n^+\cdot v_{\l}=0.$$
Define the induced $u(L)$-module $Z(\l)=u(L)\otimes _{u(\mathfrak b)} \mathbb Fv_{\l}$.
\begin{lemma} $Z(\l)$ is an indecomposable $u(L)$-module  having a unique maximal $\mathbb Z_2$-graded submodule.
\end{lemma}
\begin{proof} By the PBW theorem for $u(L)$(\cite[Theorem 2.5]{bmz}), $u(L)$ is a free right $u(\mathfrak b)$-module having
basis the PBW basis of $u(\mathfrak n^-)$. Then each element of $Z(\l)$ is of the form $fv_{\l}$, $f\in u(\mathfrak n^-)$.\par
  By Lemma 5.7, there is an even  homomorphism of superalgebras $$\e: u(\mathfrak n^-)\longrightarrow \mathbb F (=\mathbb F_{\0})$$ such that $\text{ker}\e=u(\mathfrak n^-)\mathfrak n^-$. Then each $f\in u(\mathfrak n^-)$ can be written uniquely as $f=c+f'$ such that $c\in \mathbb F$, $f'\in \text{ker}\e$; therefore, $f'$ is nilpotent.\par
  Let $M$ be a proper $u(L)$-submodule of $Z(\l)$. Then any element $v\in M$, written as $$v=fv_{\l}=(c+f')v_{\l}, \ c\in \mathbb F, f'\in u(\mathfrak n^-)\mathfrak n^-,$$  must be of the form $f'v_{\l}$. Otherwise we have $v_{\l}\in M$, a contradiction. Thus, we have $M\subseteq u(\mathfrak n^-)\mathfrak n^- v_{\l}$.\par Let $\mathcal N$ denote the sum of all proper $\mathbb Z_2$-graded submodules of $Z(\l)$. Then we have $\mathcal N\subseteq u(\mathfrak n^-)\mathfrak n^- v_{\l}$, and hence $\mathcal N$ is   the unique maximal ($\mathbb Z_2$-graded) submodule of $Z(\l)$. It follows that $Z(\l)$ is indecomposable. This completes the proof.
\end{proof}
Denote the unique simple  quotient of $Z(\l)$  by $L(\l)$. Let $v\in L(\l)$ be the canonical image of $v_{\l}$.
\begin{lemma}$L(\l)$ has a unique maximal vector $v$.
\end{lemma}
\begin{proof} Let $v'\in L(\l)$ be another maximal vector. Since  $L(\l)=u(\mathfrak n^-)v$, there is $f\in u(\mathfrak n^-)$ such that $v'=fv$. Suppose $f\in u(\mathfrak n^-)\mathfrak n^-$. Since $v'$ is also maximal, there is $f'\in u(\mathfrak n^-)$ such that $v=f'v'$, so we have $v=f'fv$. But $f'f\in u(\mathfrak n^-)\mathfrak n^-$ is nilpotent, implying that $v=0$, a contradiction. Thus, we must have $f=c+f_1$ such that $f_1\in u(\mathfrak n^-)\mathfrak n^-$ and $c\in \mathbb F\setminus 0$.\par
 For any $x\in \mathfrak n^-_{\0}$, since $x^p-x^{[p]}$ is a central element of $U(L)$, we have $$[h, x^p-x^{[p]}]=0$$ for all $h\in \mathfrak t$. Thus, $u(\mathfrak n^-)$ is  a $\mathfrak t$-module with the adjoint action. So is $u(\mathfrak n^-)\mathfrak n^-$. For each $\a=(\a_1, \dots, \a_s)\in\mathbb F^s$, set
 $$u(\mathfrak n^-)_{\a}=:\{x\in u(\mathfrak n^-)|[h_i, x]=\a_i x, i=1, \dots, s\}.
 $$
 Let $(u(\mathfrak n^-)\mathfrak n^-)_{\a}=(u(\mathfrak n^-)\mathfrak n^-)\cap u(\mathfrak n^-)_{\a}$. Then we have
 $u(\mathfrak n^-)\mathfrak n^-=\sum_{\a}(u(\mathfrak n^-)\mathfrak n^-)_{\a}$. \par
 Write $f_1=f_1^{\a_1}+\cdots +f_1^{\a_k}$, $\a_1, \dots, \a_k\in\mathbb F^s$, such that $f_1^{\a_i}\in (u(\mathfrak n^-)\mathfrak n^-)_{\a_i}$ for all $i$ and $\a_i\neq \a_j$ for $i\neq j$. Since $v'=(c+f_1)v$, $c\in u(\mathfrak n^-)_0$,  and both $v'$ and $v$ are weight vectors with respect to $\mathfrak t$, we have $f_1^{\a_i}=0$ unless $\a_i=0$. If $\a_i\neq 0$ for all $i$, then $f_1=0$; hence $v'=cv$. If there exists $i$ such that $\a_i=0$, then  we get $(v'-cv)=f^{\a_i}_1v$.  Suppose $v'-cv\neq 0$. Then it is also a maximal vector. By a similar argument as that in the first paragraph of this proof we have a contradiction. Thus, we must have $v'=cv$. This completes the proof.
\end{proof}
Let $M=M_{\0}\oplus M_{\1}$ be a simple restricted $L$-module or, equivalently, a simple $u(L)$-module. Take a simple $u(\mathfrak b)$-submodule $\mathfrak N\subseteq M$, then $\mathfrak N$ is annihilated by $\mathfrak n^+$ by Lemma 5.6. Thus, $\mathfrak N$ is simply a simple $u(\mathfrak t)$-module, which is necessarily $1$-dimensional.\par  Assume $\mathfrak N=\mathbb F v$. We may assume $v$ is homogeneous.
 Since $h_i^{[p]}=h_i$ for all $i$, there is $\l=(\l_1, \dots, \l_s)\in \mathbb F_p^s$ such that $h_i\cdot v=\l_iv$ for all $i$. Then $v$ is a maximal vector of weight $\l$; hence the simple $u(\mathfrak b)$-module $\mathbb F v$ induces an even homomorphism of $u(L)$-modules from $Z(\l)$ to $M$, which induces an isomorphism $M\cong L(\l)$ by Lemma 5.8.
\begin{corollary}With assumptions on $L$ as above,
$\{L(\l)|\l\in\mathbb F_p^s\}$ is a complete set of simple $u(L)$-modules.
\end{corollary}

\subsection{$\bar W$-modules arising  from the reduced de Rham complex }

Recall that $W=\oplus_{i=-1}^s W_i$,  of which the $0$-th component  is  $$W_0=\langle x_id_j|1\leq i, j\leq m+n\rangle.$$ Let $\iota: W_0\longrightarrow \text{gl}_{m|n}$ be the linear mapping sending each $x_id_j$ to $e_{ij}$. Then $\iota$  is an isomorphism of Lie superalgebras, with which the $W_0$-submodule $$V=:\langle dx_1,\dots, dx_{m+n}\rangle \subseteq \Omega^{red}_1$$ in Section 4.1 is identified with the $\text{gl}_{m|n}$-module  $V$ in Section 5.1 by identifying $dx_i$ with $v_i$ for all $i$.  Accordingly, for $0\leq k\leq N$,  the $W_0$-submodule $$\langle dx_c|c\in \bar\Gamma_k\rangle \subseteq \Omega_k^{red}$$ is identified with $\bar\wedge_{\mathbb F}^s(V)_k$ in Section 5.1.\par
  Let $L_0(\lambda)$ be a simple $u(W_0)$-module of highest weight $\l$. Regarding $L_0(\lambda)$ as a simple $u(W^0)$-module annihilated by $W^1$,  we define the induced $u(\bar W)$-module
$$K(\lambda)=u(\bar W)\otimes _{u(W^0)}L_0(\l).$$
Recall the subalgebras $N_0^{\pm}$, $\mathfrak h$ of $W_0$. Put $B_0=:\mathfrak h +N_0^+$. Then $B_0$ is a restricted subalgebra of the Lie superalgebra $W_0$. Define the induced $u(W_0)$-module $$Z_0(\l)=u(W_0)\otimes _{u(B_0)}\mathbb Fv_{\l},$$ where $\mathbb Fv_{\l}$ is the $1$-dimensional $u(B_0)$-module such that $$N^+_0\cdot v_{\l}=0\  \text{and} \ x_id_i\cdot v_{\l}=\l_iv_{\l},\ 1\leq i\leq m+n.$$
Recall the restricted subalgebras  $B$ of $\bar W$. Then we have $$\bar W=\bar W_-+\mathfrak h +B,$$ where $\bar W_-=\sum_{i<0}\bar W_i+N^-_0$. Both $\bar W_-$ and $B$ are nilpotent and $p$-nilpotent subalgebras of $\bar W$. Then, following Section 5.1,  we define the induced $u(\bar W)$-module
$$Z(\l)=u(\bar W)\otimes_{u(B)} \mathbb Fv_{\l}$$ for each $\l\in \mathbb F_p^{m+n}$.\par
Let $\l\in \mathbb F_p^{m+n}$. Regarding $Z_0(\l)$ as a $u(W^0)$-module annihilated by $W^1$, we then obtain an isomorphism of $u(\bar W)$-modules
$$Z(\l)\cong u(\bar W)\otimes _{u(W^0)}Z_0(\l).$$
Since $L_0(\l)$ is a simple $u(W_0)$-module, there is an even epimorphism of $u(W_0)$-modules mapping $Z_0(\l)$ onto $L_0(\l)$, which induces an even epimorphism of $u(\bar W)$-modules $$\varphi: Z(\l)\longrightarrow K(\l).$$ Let $\mathfrak N_1$ and $\mathfrak N_2$ be two maximal $\mathbb Z_2$-graded submodules of $K(\l)$. Then $\varphi^{-1}(\mathfrak N_1)$ and $\varphi^{-1}(\mathfrak N_2)$ are both maximal $\mathbb Z_2$-graded submodules of $Z(\l)$ containing $\text{ker}\varphi$. By Lemma 5.8,  $Z(\l)$ has a unique maximal submodule; therefore, we must have $\varphi^{-1}(\mathfrak N_1)=\varphi^{-1}(\mathfrak N_2)$, implying that $\mathfrak N_1=\mathfrak N_2$. Thus, $K(\l)$ has a unique maximal $\mathbb Z_2$-graded submodule. It follows that $L(\l)$, the unique simple quotient of $L(\l)$, is also the unique simple quotient of $K(\l)$.\par
Recall the notation  $\tau=:(p^{t_1}-1, \dots, p^{t_m}-1, 1, \dots, 1)\in\mathbf N^{m+n}$. We denote the canonical image of $\tau$ in $\mathbb F^{m+n}$ also by $\tau$. For $0\leq k\leq N$, set $$
\begin{aligned}
\omega_k&=:\tau+\theta_k\\
&=\begin{cases} &-\e_{k+1}-\cdots -\e_m+\e_{m+1}+\cdots +\e_{m+n}, \text{if $k\leq m$}\\
                      &(r+1)\e_{m+q+1}+\cdots +\e_{m+n}, \text{if $k>m$}\\
                      &\text{ and $k-m=q(p-1)+r$, $0< r\leq p-1$.}\\
\end{cases}
\end{aligned}
                      $$
The weights $\omega_k$'s are referred to as atypical weights. A weight $\l\in \mathbb F^{m+n}_p$ is called typical if it is not atypical.
\begin{proposition} For each $0\leq k\leq N$, there is an isomorphism of $u(\bar W)$-modules $$\Omega^{red}_k\cong K(\omega_k).$$
\end{proposition}
\begin{proof}
   For $x^{(\tau)}\in A$,  it is easy to see that $x_id_i\cdot x^{(\tau)}=\tau_i x^{(\tau)}$ for all $i$
 and $x_id_j\cdot x^{(\tau)}=0$ for $i\neq j$. Therefore $\mathbb Fx^{(\tau)}$ is an one dimensional $W_0$-module with weight $\tau$.\par
Set $$M=:\langle x^{(\tau)}dx_c|c\in \bar\Gamma_k\rangle\subseteq \Omega^{red}_k.$$ Using Lemma 4.10 (1), (3) we have $W^1\cdot M=0$. Thus, $M$ is a $u(W^0)$-module annihilated by $W^1$. By the isomorphism  $\iota$ from $W_0$ to $\text{gl}_{m|n}$, the subspace $$\langle dx_c|c\in \bar\Gamma_k\rangle\subseteq \Omega^{red}_k$$ is isomorphic to $\bar \Lambda_{\mathbb F} ^s (V)_k$ as $u(\text{gl}_{m|n})$-modules. Recall that $\Lambda_{\mathbb F} ^s (V)_k$ contains a unique maximal vector $v^+$. For convenience, we denote the unique maximal vector in $\langle dx_c|c\in \bar\Gamma_k\rangle$ also by $v^+$.  Then  $M$ is a simple $u(W_0)$-module  with the unique maximal vector $x^{(\tau)}v^+$. Note that the weight of $x^{(\tau)}v^+$ is $\omega_k$.\par  By Corollary 5.10, we get $M\cong L_0(\omega_k)$, which induces a homomorphism of restricted $\bar W$-modules $$\varphi: K(\omega_k)\longrightarrow \Omega_k^{red}.$$
 Since $d_i\cdot dx_c=0$ for all $i$ and all $c\in \bar\Gamma_k$, we have $$d_i\cdot x^{(a)}dx_c=
 \begin{cases} x^{(a-\e_i)}dx_c, & \text{if $i\leq m$}\\
               (-1)^{|a>i|}x^{(a-\e_i)}dx_c, &\text{if $i>m$,}\\
               \end{cases}$$
  implying that the $\bar W$-module $\Omega^{red}_k$ is generated by $M$.\par Then we have
  $$
  \begin{aligned}
  \Omega^{red}_k&=u(\bar W)\cdot M\\
                &=u(\bar W)\cdot \varphi(L_0(\omega_k))\\
                &=\varphi(u(\bar W)\cdot L_0(\omega_k))\\
                &=\varphi (K(\omega_k));
  \end{aligned}
  $$ therefore, $\varphi$ is an epimorphism.\par

   Since $\bar W=W\oplus \sum_{i\leq m,\ 1\leq k_i<t_i}\mathbb F d_i^{p^{k_i}}$,  $u(\bar W)$ is a free right $u(W^0)$-module having basis $$\Pi_{i=1}^m d_i^{s_i}\Pi_{i=m+1}^{m+n}d_i^{l_i},\ 0\leq s_i\leq p^{t_i}-1 \ \text{for}\ 1\leq i\leq m,\ l_i=0, 1 \ \text{for}\  m+1\leq i\leq m+n.$$
  Then we have $$\text{dim} K(\omega_k)=p^{\sum_{i=1}^m t_i}2^n \text{dim}L_0(\omega_k)=\text{dim}A\ \text{dim} M=\text{dim} \Omega^{red}_k,$$  impling that
    $\varphi$ is an isomorphism. This completes the proof.
\end{proof}
\subsection{The simplicity of $\delta(\Omega^{red}_k)$, $0\leq k< N$}
In this subsection, we show that each $\delta(\Omega^{red}_k)$, $0\leq k< N$, is a simple $\bar W$-module ($W$-module).\par
  Set $$B_j=:\{x^{(a)}dx_c\in \Omega_k^{red}| c_j=0,\ a_j\neq 0; \ \text{for}\ i<j, a_i=0 \ \text{if}\ c_i=0\ \text{and}\ a_i=p^{t_i}-1\ \text{if}\ c_i=1\}$$ for $1\leq j\leq m$,
and,
$$
\begin{aligned}
B_j=:&\{x^{(a)}dx_c\in \Omega^{red}_k|a_j=1,\ c_j<p-1;\ \text{for}\ m<i<j, c_i=p-1\ \text{if}\ a_i=1\ \text{and}\\ &c_i=0\ \text{if}\ a_i=0;\  \text{for}\ i\leq m, a_i=0\ \text{if}\ c_i=0\ \text{and}\ a_i=p^{t_i}-1\ \text{if}\ c_i=1\}
\end{aligned}
$$ for $m<j\leq m+n$.
Let $B=:\cup_{j=1}^{m+n}B_j$.
\begin{lemma} $\delta (\Omega^{red}_k)$ is spanned by $\delta (B)$.
\end{lemma}
\begin{proof} For $1\leq i\leq m+n$, set $$
C_i=:\begin{cases} \{x^{(a)}dx_c\in \Omega^{red}_k| c_i=0\ \text{and}\ a_i\neq 0\}, &  \text{if \ $i\leq m$}\\
 \{x^{(a)}dx_c\in \Omega^{red}_k|  c_i<p-1\ \text{and}\  a_i=1\},& \text{if $i>m$.}\\
 \end{cases}
 $$ Let $C=:\cup_{i=1}^{m+n} C_i$. Then clearly $\delta (C)$ spans $\delta (\Omega^{red}_k)$.\par
We proceed with induction on $i$ to show that $\delta (C_i)\subseteq \langle \delta (B)\rangle$.\par  By definition, $C_1=B_1$, so that $\delta (C_1)\subseteq \delta (B)$.\par
Assume $\delta (C_i)\subseteq \langle \delta (B)\rangle$ for all $i\leq k$ with $k\leq m$. Let $u=:x^{(a)}dx_c\in C_{k+1}$. If there is $i\leq k$ such that $c_i=0$ and $a_i\neq 0$, then $u\in C_i$; hence $\delta (u)\in \langle \delta (B)\rangle $ by induction hypothesis. Thus, we may assume that, for all $i\leq k$, if $c_i=0$ then $a_i=0$. \par
If there is $i\leq k$ such that $c_i=1$ and $a_i<p^{t_i}-1$, let $i$ be the minimal such integer. Let $c'=c-\e_i$ and let $b=a+\e_i$. Then
$$
\begin{aligned}
\delta (x^{(b)}dx_{c'})=& \sum_{l=1}^{m+n}(-1)^{(|b_{od}|+1)\bar d_l+|c'_{od}|}d_l(x^{(b)})dx_{c'_{ev}} dx_ldx_{c'_{od}}\\
=&(-1)^{|c'_{od}|}d_i(x^{(b)})dx_{c'_{ev}}dx_idx_{c'_{od}}+\sum_{l>i}(-1)^{(|b_{od}|+1)\bar d_l+|c'_{od}|}d_l(x^{(b)})dx_{c'_{ev}}dx_ldx_{c'_{od}}\\
&(\text{using $dx_{c'_{ev}}dx_i=(-1)^{|c'_{ev}>i|}dx_{c'_{ev}+\e_i}=(-1)^{|c'_{ev}>i|}dx_{c_{ev}}$})\\
=&(-1)^{|c'_{ev}>i|+|c'_{od}|} x^{(a)}dx_c+\sum_{l>i}(-1)^{(|b_{od}|+1)\bar d_l+|c'_{od}|}d_l(x^{(b)})dx_{c'_{ev}}dx_ldx_{c'_{od}}.\\
\end{aligned}
$$

For $l>i$, note that $$dx_{c'_{ev}}dx_ldx_{c'_{od}}=\begin{cases}(-1)^{|c'_{ev}>l|}dx_{c'+\e_l}, &\text{if $l\leq m$}\\
dx_{c'+\e_l}, &\text{if $l>m$,}\\
\end{cases}
$$
  in which we have $(c'+\e_l)_i=c'_i=0$, implying that $x^{(b-\e_l)}dx_{c'+\e_l}\in C_i$ because $b_i\neq 0$. Then by induction hypothesis, together with $\delta ^2=0$, we get $\delta (u)\in \langle \delta (B)\rangle$.\par
Thus, we may assume that if $c_i=1$ for some $i\leq k$, then $a_i=p^{t_i}-1$, so that $u=x^{(a)}dx_c\in B_{k+1}$. Then we have completed the proof that $\delta(C_{k+1})\subseteq \langle \delta (B)\rangle$ for all $k\leq m$.\par
We continue the induction. Assume $k>m$ and assume that $\delta (C_i)\subseteq \langle \delta (B)\rangle$ for all $i\leq k$. Let $u=:x^{(a)}dx_c\in C_{k+1}$.\par  By a similar argument as above we may assume that, for $j\leq m$, $a_j=0$ if $c_j=0$ and $a_j=p^{t_j}-1$ if $c_j=1$.\par
For $m<j\leq k$, if $a_j=1$ and $c_j<p-1$, then $u\in C_j$ and hence $\delta(u)\in\langle \delta (B)\rangle $ by induction hypothesis. Thus we may assume that, for all $m<j\leq k$, if $a_j=1$ then $c_j=p-1$.\par
If $c_j\neq 0$ and $a_j=0$ for some $m<j\leq k$, let $j$ be the minimal such integer and let $$u=:x^{(a+\e_j)}dx_{c-\e_j}\in\Omega^{red}_{k-1}.$$ Then  we have $d_l(x^{(a+\e_j)})\check{l}(dx_{c-\e_j})=0$ for all $l<j$ and hence $$
\delta (u)=\alpha x^{(a)}dx_c +\sum_{l>j}(-1)^{|a_{od}|\bar d_l +|(c-\e_j)_{od}|} d_l(x^{(a+\e_j)})\check{l}(dx_{c-\e_j}),$$ where $\alpha=(-1)^{|a_{od}|\bar d_j+|(c-\e_j)_{od}|+|a>j|}$.\par
 For $l>j$, we have $\check{l}(dx_{c-\e_j})= dx_{c-\e_j+\e_l}$.
  Since $(c-\e_j+\e_l)_j=c_j-1<p-1$,  the term $d_l(x^{(a+\e_j)})\check{l}(dx_{c-\e_j})$, if nonzero,  is an element of $C_j$ up to a multiple of either 1 or $-1$. Then the fact $\delta^2=0$ shows that $$\delta (u)\in \langle \delta (C_j)\rangle \subseteq \langle \delta (B)\rangle .$$ Thus, we may assume that $c_j=0$ for all $m<j\leq k$ with $a_j=0$; therefore, we obtain $u\in B_{k+1}$ and hence $\delta (u)\in\langle \delta (B)\rangle$, as desired.
\end{proof}
\begin{lemma} The set $\delta (B)$ is linearly independent.
\end{lemma}
\begin{proof}Let $u=:x^{(a)}dx_c\in B_j$. Then the term $d_j(x^{(a)})\check{j}(dx_c)$ appears in $\delta (u)$ with nonzero coefficient. Now let $v=:x^{(b)}dx_{\eta}\in B_k$ with $k\geq j$. Assume $$d_i(x^{(b)})\check{i}(dx_{\eta})\neq 0$$ is a multiple of $d_j(x^{(a)})\check{j}(dx_c)$ for some $i$. We  show that this  occurs only when $i=j$ and $u=v$, which implies that $\delta (B)$ is linearly independent.\par
Case 1. $j\leq k\leq m$. Suppose $i>m$.  Since $d_i(x^{(b)})\check{i}(dx_{\eta})\neq 0$, we have $b_i=1$ and $\eta_i<p-1$. Since $\eta+\e_i=c+\e_j$ and $j\leq k\leq m<i$, we have $\eta_j=c_j+1=1$. Since $v\in B_k$, we must have $j<k$, implying that $b_j=p^{t_j}-1$. But we have $$b_j=(a-\e_j)_j=a_j-1<p^{t_j}-1,$$ a contradiction.
Thus, we must have $i\leq m$.\par  If $\eta_j=1$,   then, since $\check{i}(dx_{\eta})\neq 0$,  we must have $i\neq j$.  Since $v\in B_k$ and $\eta_j=1$, we have $j<k$ and hence
 $$(b-\e_i)_j=b_j=p^{t_j}-1.$$  Meanwhile, we have  $(a-\e_j)_j=a_j-1<p^{t_j}-1$, a contradiction.
Then we must have $\eta_j=0$.\par Since $$\check j(dx_c)=dx_{c_{ev}}dx_jdx_{c_{od}}=(-1)^{|c_{ev}>j|}dx_{c+\e_j}$$ and $(c+\e_j)_j\geq 1$, using $$d_i(x^{(b)})\check{i}(dx_{\eta})=\alpha d_j(x^{(a)})\check{j}(dx_c),\ 0\neq \alpha \in \mathbb F$$ and $\eta_j=0$, we must have $j=i$, implying that $\eta=c$ and $b=a$, and hence $u=v$.\par

Case 2. $j\leq m<k\leq m+n$. If $i\leq m$, then we have $a-\e_j=b-\e_i$ and $c+\e_j=\eta+\e_i$, implying that
$\eta_i=0$, which,  together with $i<k$, shows $b_i=0$ and hence $d_i(x^{(b)})=0$, a contradiction. If $i>m$,  then $i\neq j$ and hence $\eta_j=(c+\e_j)_j=1$, which, together with $v\in B_k$,  shows $b_j=p^{t_j}-1$. But we have $$b_j=a_j-1<p^{t_j}-1,$$ a contradiction. \par
Case 3. $m<j\leq k\leq m+n$. By assumption we have again $b-\e_i=a-\e_j$ and $\eta+\e_i=c+\e_j$. Suppose $i\leq m$. Since $i\neq j$,  we must have $c_i=1$ and hence $a_i=p^{t_i}-1$, contradicting with $a_i=b_i-1<p^{t_i}-1$. Thus, we must have $i>m$. \par
Suppose $i\neq j$. Then we have  $b_j=(a-\e_j)_j=0$. By the definition of $B_k$, we have $b_k=1$; therefore, we must have $j<k$ and hence $\eta_j=0$.  It follows that $(\eta+\e_i)_j=0$.
  But we also have $(c+\e_j)_j=c_j+1>0$,  a contradiction. Then we must have $i=j$, implying that $\eta=c$ and  hence $u=v$. This completes the proof.
\end{proof}

Recall the maximal torus $$\mathfrak h=\langle x_id_i|1\leq i\leq m+n\rangle\subseteq W_0=\bar W_0.$$
We now determine the weight of each vector $x^{(a)}dx_c\in \Omega^{red}$ with respect to $\mathfrak h$. For $i\leq m$, a short computation shows that
$x_id_i\cdot x^{(a)}dx_c=(a_i+c_i)x^{(a)}dx_c$.\par
Let $i>m$. If $a_i=1$, then
we have $$|a>i|+(\e_i, (a-\e_i)_{od})+|(a-\e_i)_{od}|=|a>i|+|a_{od}<i|+|a_{od}|-a_i=0,
 $$
using which we have
 $$
 \begin{aligned}
 x_id_i\cdot x^{(a)}=&a_i(-1)^{|a>i|}x_ix^{(a-\e_i)}\\
 &=a_i(-1)^{|a>i|+(\e_i, (a-\e_i)_{od})+|(a-\e_i)_{od}|}x^{(a)}\\
 &=a_i x^{(a)}.\\
 \end{aligned}
 $$
 If $a_i=0$, then it is clear that $x_id_i\cdot x^{(a)}=0=a_ix^{(a)}$.\par
 Meanwhile, we have $x_id_i\cdot dx_c=c_idx_c$
 from Lemma 4.10(3). Then we obtain $$x_id_i\cdot x^{(a)}dx_c=(a_i+c_i)x^{(a)}dx_c.$$ Thus, the weight of the vector
 $x^{(a)}dx_c$ is the canonical image of $a+c$ in $\mathbb F^{m+n}$.\par
Let $\delta (v^+)\in\delta (\Omega^{red}_k)$ be a maximal vector. Then we may write $v^+=\sum_{j=1}^{m+n}b_j$ such that $b_j\in\langle B_j\rangle$.
\begin{lemma} Let $j$ be  minimal such that $b_j\neq 0$. Then $v^+=b_j$.
\end{lemma}
\begin{proof}
 Let $b_j=\sum c^{\eta}_{a} x^{(a)}dx_{\eta}$ with each $x^{(a)}dx_{\eta}\in B_j$.\par
  First Assume $j\leq m$. We claim that $a_j=p^{t_j}-1$ if $c^{\eta}_{a}\neq 0$.\par
  Let $a_j'$ be minimal such that $a'_j<p^{t_j}-1$ with $c_{a}^{\eta}\neq 0$. Applying $x^{((p^{t_j}-a'_j)\e_j)}d_j$ to $\delta (v^+)$, we get
$$
0=x^{((p^{t_j}-a'_j)\e_j)}d_j\cdot\delta (v^+)=\delta (x^{((p^{t_j}-a_j')\e_j)}d_j\cdot v^+).$$
For each $x^{(a)}dx_{\eta}\in B_j$ with $a_j=a'_j$, since $\eta_j=0$, we have
$$x^{((p^{t_j}-a_j')\e_j)}d_j\cdot x^{(a)}dx_{\eta}=x^{((p^{t_j}-a'_j)\e_j)}x^{(a-\e_j)}dx_{\eta}=\binom{p^{t_j}-1}{a_j'-1}x^{(a+(p^{t_j}-a'_j-1)\e_j)}dx_{
\eta}.$$
It follows that $$x^{((p^{t_j}-a'_j)\e_j)}d_j \cdot b_j=\sum_{a_j=a'_j}c_{a}^{\eta}\binom{p^{t_j}-1}{a'_j-1}x^{(a+(p^{t_j}-a'_j-1)\e_j)}dx_{\eta}.$$
For each $u=x^{(a)}dx_{\eta}\in B_i$ with $i>j$, if $\eta_j=1$, then $a_j=p^{t_j}-1$, using $$x^{((p^{t_j}-a'_j)\e_j)}d_j \cdot dx_j=x^{((p^{t_j}-a'_j-1)\e_j)}dx_j$$ by Lemma 4.3 and $p^{t_j}-a'_j-1>0$,  we obtain $x^{((p^{t_j}-a'_j)\e_j)}d_j \cdot u=0$;  if $\eta_j=0$, then $a_j=0$,  using Lemma 4.3 we have $x^{((p^{t_j}-a'_j)\e_j)}d_j \cdot u=x^{((p^{t_j}-a'_j)\e_j)}d_j(x^{(a)})dx_{\eta}=0$.  Then we get
$$
\begin{aligned}
0=&\delta (x^{((p^{t_j}-a'_j)\e_j)} d_j \cdot v^+)\\
=&\delta (x^{((p^{t_j}-a'_j)\e_j)} d_j \cdot b_j)\\
=&\delta(\sum_{a_j=a'_j}c_{a}^{\eta}\binom{p^{t_j}-1}{a'_j-1}x^{(a+(p^{t_j}-1-a'_j)\e_j)}dx_{\eta}).
\end{aligned}
$$
Since $$p\nmid\binom{p^{t_j}-1}{a'_j-1}\  (\text{see \cite[Section 2.5]{kn}})$$ and each $x^{(a+(p^{t_j}-1-a'_j)\e_j)}dx_{\eta}$ is also an element in $B_j$, we have $c_a^{\eta}=0$. This establishes the claim.\par
Let $\l=(\l_1,\dots, \l_{m+n})$ be the weight of $\delta (v^+)$. For $x^{(a)}dx_{\eta}\in B_j$, since $a_j=p^{t_j}-1$ and $\eta_j=0$, we get $\l_j=a_j+\eta_j=-1$. Let $x^{(a)}dx_{\eta}\in B_k$ with $k>j$. Then we have either $\eta_j=0$ and $a_j=0$, or, $\eta_j=1$ and $a_j=p^{t_j}-1$. In either case we have $x_jd_j\cdot x^{(a)}dx_{\eta}=0$. Thus, we must have $b_k=0$ and hence $v^+=b_j$. \par
Next assume  $j>m$. Let $\l=(\l_1,\dots, \l_{m+n})\in \mathbb F^{m+n}$ be the weight of $\delta (v^+)$.\par
  Let $x^{(a)}dx_{\eta}\in B_j$. Since $a_j=1$ and $\eta_j<p-1$, we have $$x_jd_j\cdot x^{(a)}dx_{\eta}=\lambda_jx^{(a)}dx_{\eta}$$ with $\l_j=\eta_j+1\neq 0$. For $x^{(a)}dx_{\eta}\in B_k$ with $k>j$, we have either $a_j=1$ and $\eta_j=p-1$, or, $a_j=0$ and $\eta_j=0$.  In either case we have $$x_jd_j\cdot x^{(a)}dx_{\eta}=(\eta_j+a_j)x^{(a)}dx_{\eta}=0.$$ Then we must have $b_k=0$ and hence $v^+=b_j$. This completes the proof.
\end{proof}
\begin{lemma} For each $0\leq k<N-1$, the image of  the $\bar W$-module homomorphism $$\delta: \Omega^{red}_k\longrightarrow \Omega^{red}_{k+1}$$ contains a unique maximal vector.
\end{lemma}
\begin{proof}
Let $\delta (v^+)=\delta (b_j)\in \text{im} \delta $ be a maximal vector  with $$v^+=b_j=\sum c_a^{\eta} x^{(a)}dx_{\eta}\in \langle B_j\rangle.$$ \par
Step 1: If $c_a^{\eta}\neq 0$ and $i<j$, then $a_i=p^{t_i}-1$ for $i\leq m$ and $a_i=1$ for $i>m$.\par
Case 1. $j\leq m$. We have
$$
\begin{aligned}
0=& x_id_j\cdot \delta (v^+)\\
=&\delta (x_id_j\cdot v^+)\\
=&\delta (x_id_j\cdot \sum c_a^{\eta} x^{(a)}dx_{\eta})\\
=&\delta (\sum c_a^{\eta} x_ix^{(a-\e_j)}dx_{\eta})\\
=&\delta (\sum_{a_i=0} c_a^{\eta} (a_i+1)x^{(a+\e_i-\e_j)}dx_{\eta}).\\
\end{aligned}
$$
For each $x^{(a)}dx_{\eta}\in B_j$ with $a_i=0$, since $i<j$, we have $\eta_i=0$. Then the element $x^{(a+\e_i-\e_j)}dx_{\eta}$ is  in $B_i$. It follows that $c_a^{\eta}=0$ for $a_i=0$, implying that $a_i=p^{t_i}-1$ if $c_a^{\eta}\neq 0$.\par
Case 2. $j>m$.  First assume $i\leq m$. Let $D=:x^{(\e_i+\e_j)}d_j$. By Lemma 4.3 we have
$$
\begin{aligned}
D\cdot dx_j=& d_i(x^{(\e_i+\e_j)})dx_i+d_j(x^{(\e_i+\e_j)})dx_j\\
=&x_jdx_i+x_idx_j.\\
\end{aligned}
$$
Since $\bar D=\bar 0$, using $x^{(a)}dx_k=(-1)^{|a_{od}|\bar d_k}(dx_k) x^{(a)}$ for  $x^{(a)}\in A$ and $1\leq k\leq m+n$, together with induction on $l$, $0<l\leq p-1$, we have
$$
D\cdot dx_j^l=l(x_jdx_idx_j^{l-1}+x_idx_j^l).
$$
Let $x^{(a)}dx_{\eta}\in B_j$. Then we have
$$
\begin{aligned}
D\cdot x^{(a)}dx_{\eta}=&D(x^{(a)})dx_{\eta}+x^{(a)}(D\cdot dx_{\eta})\\
=&x^{(\e_i+\e_j)}d_j(x^{(a)})dx_{\eta}+x^{(a)}(D\cdot (dx_{\eta<j}dx_j^{\eta_j}dx_{\eta>j}))\\
=&(-1)^{|a>j|}x^{(\e_i+\e_j)}x^{(a-\e_j)}dx_{\eta}+\eta_jx^{(a)}dx_{\eta<j}(x_jdx_idx_j^{\eta_j-1}+x_idx_j^{\eta_j})
dx_{\eta>j}\\
&(\text{using $x^{(a)}x_j=0$, since $a_j=1$})\\
=&(-1)^{|a>j|+|(a-\e_j)_{od}|+(\e_j, (a-\e_j)_{od})}\binom{a_i+1}{a_i}x^{(a+\e_i)}dx_{\eta}+\eta_j\binom{a_i+1}{a_i}x^{(a+\e_i)}dx_{\eta}.\\
\end{aligned}
$$
Since $(\e_j, (a-\e_j)_{od})=|a_{od}<j|$ and $a_j=1$, we have
$$
\begin{aligned}
|a>j|+(\e_j, (a-\e_j)_{od})=&|a>j|+|a_{od}<j|\\
=&|a_{od}|-1\\
=&|(a-\e_j)_{od}|,\\
\end{aligned}
$$
implying that $(-1)^{|a>j|+|(a-\e_j)_{od}|+(\e_j, (a-\e_j)_{od})}=1$.
It follows that
$$
D\cdot x^{(a)}dx_{\eta}=(\eta_j+1)\binom{a_i+1}{a_i}x^{(a+\e_i)}dx_{\eta}.
$$
If $\eta_i=1$, then $a_i=p^{t_i}-1$; hence $x^{(a+\e_i)}=0$. Thus, we have
$$\begin{aligned}
D\cdot v^+=&D\cdot \sum c_a^{\eta}x^{(a)}dx_{\eta}\\
=&\sum c_a^{\eta} D\cdot x^{(a)}dx_{\eta}\\
=&\sum_{\eta_i=0}c_a^{\eta}(\eta_j+1)\binom{a_i+1}{a_i}x^{(a+\e_i)}dx_{\eta}\\
&(\text{using $a_i=0$ if $\eta_i=0$})\\
=&\sum_{\eta_i=0}c_a^{\eta}(\eta_j+1)x^{(a+\e_i)}dx_{\eta}.\\
\end{aligned}
$$
  Since $x^{(a+\e_i)}dx_{\eta}$ with $\eta_i=0$ is in $B_i$, by applying $\delta$ we obtain $c_a^{\eta}=0$ for $\eta_i=0$. So we have $\eta_i=1$ and $a_i=p^{t_i}-1$ for any $i\leq m$, if $c_a^{\eta}\neq 0$.\par
Now let $m<i<j$. Then $\overline{x_id_j}=\0$. Let $x^{(a)}dx_{\eta}\in B_j$. From Lemma 4.10 (3) we obtain $x_id_j\cdot dx_{\eta}=\eta_jdx_{\eta-\e_j+\e_i}$, using which we have
$$
\begin{aligned}
x_id_j\cdot x^{(a)}dx_{\eta}=&x_id_j(x^{(a)})dx_{\eta}+x^{(a)} (x_id_j\cdot dx_{\eta})\\
=&(-1)^{|a>j|+|(a-\e_j)_{od}|+(\e_i,(a-\e_j)_{od})}x^{(a-\e_j+\e_i)}dx_{\eta}+\eta_jx^{(a)}dx_{\eta-\e_j+\e_i}.\\
\end{aligned}
$$
Since $a_j=1$, we have $|(a-\e_j)_{od}|=|a_{od}|-1$; since $i<j$, we have $$(\e_i, (a-\e_j)_{od})=|a_{od}<i|.$$ Then we get
$$
\begin{aligned}
(-1)^{|a>j|+|(a-\e_j)_{od}|+(\e_i, (a-\e_j)_{od})}&=(-1)^{|a_{od}>j|+|a_{od}|-1+|a_{od}<i|}\\
&=(-1)^{|a_{od}<j|+|a_{od}<i|}\\
&=(-1)^{|i\leq a<j|},\\
\end{aligned}
$$
using which we obtain
$$
\begin{aligned}
x_id_j\cdot v^+=&x_id_j\cdot \sum c^{\eta}_a x^{(a)}dx_{\eta}\\
=&\sum c_a^{\eta}\ (x_id_j\cdot x^{(a)}dx_{\eta})\\
=&\sum c_a^{\eta}((-1)^{|i\leq a<j|}x^{(a-\e_j+\e_i)}dx_{\eta}+\eta_jx^{(a)}dx_{\eta-\e_j+\e_i}).\\
\end{aligned}
$$
If $a_i=1$, then $\eta_i=p-1$; hence we have $x^{(a-\e_j+\e_i)}dx_{\eta}=0$ and $x^{(a)}dx_{\eta-\e_j+\e_i}=0$. Thus, we obtain
$$
(1)\ \ x_id_j\cdot v^+=\sum_{a_i=0}c_a^{\eta}((-1)^{|i\leq a<j|}x^{(a-\e_j+\e_i)}dx_{\eta}+\eta_jx^{(a)}dx_{\eta-\e_j+\e_i}).
$$
By induction on $k$, we obtain, for $2\leq k<p$,
$$
\begin{aligned}
(x_id_j)^k\cdot v^+=&\sum_{a_i=0}c_a^{\eta}(-1)^{|i\leq a<j|}k \eta_j(\eta_j-1)\cdots (\eta_j-k+2)x^{(a-\e_j+\e_i)}dx_{\eta-(k-1)\e_j+(k-1)\e_i}\\
&+\sum_{a_i=0}c_a^{\eta}\eta_j(\eta_j-1)\cdots (\eta_j-k+1)x^{(a)}dx_{\eta-k\e_j+k\e_i}.\\
\end{aligned}
$$
Suppose $\eta_j\geq 1$ for some $\eta$. Let $\eta'_j$ be maximal such $\eta_j$,
and let $k=\eta'_j+1$. Since $\eta'_j<p-1$, we have $k<p$. Using the above formula we obtain
$$
(x_id_j)^k\cdot v^+=\sum_{a_i=0,\ \eta_j=\eta'_j}c_a^{\eta}(-1)^{|i\leq a<j|}(\eta'_j+1)!x^{(a-\e_j+\e_i)}dx_{\eta-\eta'_j\e_j+\eta'_j\e_i}.
$$
Since $(a-\e_j+\e_i)_i=1$ and $(\eta-\eta'_j\e_j+\eta'_j\e_i)_i=\eta'_j<p-1$,  we have $$x^{(a-\e_j+\e_i)}dx_{\eta-\eta'_j\e_j+\eta'_j\e_i}\in B_i.$$   By applying $\delta$ we obtain $c_a^{\eta}=0$ for all $x^{(a)}dx_{\eta}$ with $a_i=0$ and $\eta_j=\eta'_j$.\par
 By induction on $\eta'_j$, we obtain that $c_a^{\eta}=0$ for all $x^{(a)}dx_{\eta}$ in $v^+$ with $\eta_j>0$ and $a_i=0$. Thus, for $x^{(a)}dx_{\eta}$ in $v^+$, we may assume $\eta_j=0$ if $a_i=0$. Using this and the identity (1) above we obtain
 $$ (1)'\ \  x_id_j\cdot v^+=\sum_{a_i=0,\ \eta_j=0}c_a^{\eta} (-1)^{|i\leq a<j|}x^{(a-\e_j+\e_i)}dx_{\eta}.
 $$
  For $x^{(a)}dx_{\eta}\in B_j$ with $a_i=0$, we have $\eta_i=0$. Then we get $x^{(a-\e_j+\e_i)}dx_{\eta}\in B_i$ and distinct $x^{(a)}dx_{\eta}$ in $B_j$ corresponding to distinct $x^{(a-\e_j+\e_i)}dx_{\eta}$ in $B_i$.   By applying $\delta$ to the equation $(1)'$  we obtain $c_a^{\eta}=0$ for $a_i=0$. \par
   Summarizing, we have $c_a^{\eta}=0$ for all $x^{(a)}dx_{\eta}$ in $v^+$ with $a_i=0$, which implies that, if $c_a^{\eta}\neq 0$, then $a_i=1$ and hence $\eta_i=p-1$ for all  $m<i<j$. This completes Step 1.\par

Step 2 (Ref. \cite[Lemma 2.5.2]{kn}): If $j\leq m$, then $a_j=p^{t_j}-1$ for all $x^{(a)}dx_{\eta}$ in $v^+$ with $c_a^{\eta}\neq 0$.\par
This is given by the proof of Lemma 5.14.\par
Step 3: Let $k>j$.  If $c_a^{\eta}\neq 0$, then $a_k\neq 0$ for $k\leq m$, and $a_k=1$ for $k>m$.\par
Case 1. $j\leq m$. For $j<k\leq m$, to show that $a_k\neq 0$, we apply $x^{(2\e_k)}d_j$ to $v^+$. Then
$$
\begin{aligned}
x^{(2\e_k)}d_j\cdot v^+=&\sum c_a^{\eta} x^{(2\e_k)}d_j\cdot x^{(a)} dx_{\eta}\\
=&\sum c_a^{\eta}\binom{a_k+2}{2}x^{(a+2\e_k-\e_j)}dx_{\eta}.\\
\end{aligned}
$$
If $a_k=p^{t_k}-1$ or $p^{t_k}-2$, then $x^{(a+2\e_k-\e_j)}=0$. Otherwise we have $x^{(a+2\e_k-\e_j)}dx_{\eta}\in B_j$.
By applying $\delta$ we obtain $$c_a^{\eta}\binom{a_k+2}{2}=0.$$ Thus, if $c_a^{\eta}\neq 0$, we have $(a_k+2)(a_k+1)=0$, and hence $a_k\neq 0$.\par
For $k>m$, by applying $x^{(\e_j+\e_k)}d_j$ to $v^+$ we have
$$
\begin{aligned}
x^{(\e_j+\e_k)}d_j\cdot v^+=&\sum c_a^{\eta} x^{(\e_j+\e_k)}x^{(a-\e_j)}dx_{\eta}\\
&(\text{using $x^{(\e_j+\e_k)}x^{(a-\e_j)}=0$ if $a_k=1$})\\
=&\sum_{a_k=0} c_a^{\eta}a_j(-1)^{|a_{od}|+(\e_k, a_{od})}x^{(a+\e_k)}dx_{\eta}.\\
\end{aligned}
$$
Note that $x^{(a+\e_k)}dx_{\eta}\in B_j$ for $a_k=0$. By applying $\delta$ and using $a_j=p^{t_j}-1$,  we obtain $c_a^{\eta}=0$ for $a_k=0$.  Thus, if $c_a^{\eta}\neq 0$, then $a_k=1$.\par
Case 2. $j>m$. Let $k>j$. By Lemma 4.10 (2), we have
 $$
 \begin{aligned}
 x^{(\e_j+\e_k)}d_j\cdot dx_j^{\eta_j}=&\eta_j(-d_j(x^{(\e_j+\e_k)})dx_jdx_j^{\eta_j-1}-d_k(x^{(\e_j+\e_k)})dx_kdx_j^{\eta_j-1})\\
 =&\eta_j(x_kdx_j^{\eta_j}-x_jdx_kdx_j^{\eta_j-1}),\\
 \end{aligned}
 $$
 using which we have
 $$
 \begin{aligned}
 x^{(\e_j+\e_k)}d_j\cdot dx_{\eta}=&x^{(\e_j+\e_k)}d_j\cdot(dx_{\eta<j}dx_j^{\eta_j}dx_{\eta>j})\\
 &(\text{using $\overline{x^{(\e_j+\e_k)}d_j}=\1$\ and\ $\overline{dx_{\eta<j}}=\overline{|\eta_{od}<j|}\in\mathbb Z_2$})\\
 =&(-1)^{|\eta_{od}<j|}dx_{\eta<j}(x^{(\e_j+\e_k)}d_j\cdot dx_j^{\eta_j})dx_{\eta>j}\\
 =&\eta_j(-1)^{|\eta_{od}<j|}dx_{\eta<j}(x_kdx_j^{\eta_j}-x_jdx_kdx_j^{\eta_j-1})dx_{\eta>j}\\
 =&\eta_j(x_kdx_{\eta}-x_jdx_{\eta-\e_j+\e_k}).\\
 \end{aligned}
 $$
 Then we have, for $x^{(a)}dx_{\eta}\in B_j$,
 $$
 \begin{aligned}
 x^{(\e_j+\e_k)}d_j\cdot x^{(a)}dx_{\eta}=&x^{(\e_j+\e_k)}d_j(x^{(a)})dx_{\eta}+(-1)^{|a_{od}|}x^{(a)}(x^{(\e_j+\e_k)}d_j\cdot dx_{\eta})\\
 =&x^{(\e_j+\e_k)}((-1)^{|a>j|}x^{(a-\e_j)})dx_{\eta}+\eta_j(-1)^{|a_{od}|}x^{(a)}(x_kdx_{\eta}-x_jdx_{\eta-\e_j+\e_k})\\
 &(\text{using $x^{(a)}x_j=0$, since $a_j=1$})\\
 =&(-1)^{|a>j|}x^{(\e_j+\e_k)}x^{(a-\e_j)}dx_{\eta}+\eta_j(-1)^{|a_{od}|}x^{(a)}x_kdx_{\eta}\\
 =&(-1)^{|a>j|+(\e_j+\e_k, (a-\e_j)_{od})}x^{(a+\e_k)}dx_{\eta}+\eta_j(-1)^{|a_{od}|+(a_{od}, \e_k)+|a_{od}|}x^{(a+\e_k)}dx_{\eta}.\\
 \end{aligned}
 $$
 If $a_k=1$, then $x^{(a+\e_k)}=0$. If $a_k=0$, since
 $$(\e_j+\e_k, (a-\e_j)_{od})=|a_{od}<j|+|a_{od}<k|-1,$$ we have
 $$
 \begin{aligned}
 (-1)^{|a>j|+(\e_j+\e_k, (a-\e_j)_{od})}=&(-1)^{|a>j|+|a_{od}<j|+|a_{od}<k|-1}\\
 &(\text{using $|a>j|=|a_{od}>j|$ and $a_j=1$})\\
 =&(-1)^{|a_{od}|+|a_{od}<k|}\\
 =&(-1)^{|a>k|}.\\
 \end{aligned}
 $$
 Meanwhile, we have $$(-1)^{2|a_{od}|+(a_{od}, \e_k)}=(-1)^{(a_{od}, \e_k)}=(-1)^{|a>k|}.$$ Then we obtain
 $x^{(\e_j+\e_k)}d_j\cdot x^{(a)}dx_{\eta}=(-1)^{|a>k|}(\eta_j+1)x^{(a+\e_k)}dx_{\eta}$ for $x^{(a)}dx_{\eta}\in B_j$. It follows that
 $$
 x^{(\e_j+\e_k)}d_j\cdot v^+=\sum_{a_k=0}c_a^{\eta}(-1)^{|a>k|}(\eta_j+1)x^{(a+\e_k)}dx_{\eta}.
 $$
 Note that $x^{(a+\e_k)}dx_{\eta}\in B_j$ for $x^{(a)}dx_{\eta}\in B_j$ with $a_k=0$.
 By applying $\delta$ we obtain that, if $a_k=0$, $c_a^{\eta}(\eta_j+1)=0$ and hence $c_a^{\eta}=0$, since $\eta_j<p-1$. Thus, for any $k>j$, we have $a_k=1$ if $c_a^{\eta}\neq 0$.\par
 Step 4: Assume $j\leq m$. If $c_a^{\eta}\neq 0$ and $j<k\leq m$, then $a_k=p^{t_k}-1$.\par
  Let $j<k\leq m$.  Pick $a_k'$ minimal such that $c_a^{\eta}\neq 0$ and assume $a_k'<p^{t_k}-1$. Applying $x^{((p^{t_k}-a'_k)\e_k)}d_k$ to $v^+$, by a similar argument as that used in the proof of Lemma 5.14, we obtain that $c_a^{\eta}=0$ for any $x^{(a)}dx_{\eta}$ in $v^+$ with $a_k=a'_k$, a contradiction. It follows that, if $c_a^{\eta}\neq 0$, $a_k=p^{t_k}-1$. \par
 Summarizing, we have $a=\tau$ for any $x^{(a)}dx_{\eta}$ in $v^+$ with $c_a^{\eta}\neq 0$; that is, $$v^+=\sum c_{\tau}^{\eta}x^{(\tau)}dx_{\eta}, \ x^{(\tau)}dx_{\eta}\in B_j.$$
 Step 5: If $k>j$, then $\eta_k=0$.\par
  Case 1. $j\leq m$ and $j<k\leq m$. Let $k$ be the minimal such that $$\eta_j=\eta_{j+1}=\cdots=\eta_{k-1}=0\  \text{and}\ \eta_k=1.$$
 For an $\eta$ with this minimal $k$ we have, by Lemma 4.10 (1),
 $$x_{k-1}d_k\cdot dx_{\eta}=dx_{\eta<k}dx_{k-1}dx_{\eta>k}=dx_{\eta+\e_{k-1}-\e_k},
 $$
 and hence $x_{k-1}d_k\cdot x^{(\tau)}dx_{\eta}=x^{(\tau)}(x_{k-1}d_k\cdot dx_{\eta})=x^{(\tau)}dx_{\eta+\e_{k-1}-\e_k}$. If $k=j+1$, then
 $x^{(\tau)}dx_{\eta+\e_{k-1}-\e_k} \in B_k$. But, if $k>j+1$, then $x^{(\tau)}dx_{\eta+\e_{k-1}-\e_k} \in B_j$.\par
 For an $\eta$ with $\eta_j=\cdots=\eta_k=0$, we simply have $$x_{k-1}d_k\cdot x^{(\tau)}dx_{\eta}=x^{(\tau)}(x_{k-1}d_k\cdot dx_{\eta})=0.$$
  Thus, we have $$x_{k-1}d_k\cdot v^+=\sum_{\eta_k=1} c_{\tau}^{\eta}x^{(\tau)}dx_{\eta+\e_{k-1}-\e_k}.$$  By applying $\delta$ we obtain $c_{\tau}^{\eta}=0$ for all $\eta$ with $\eta_k=1$. Thus, if $c_a^{\eta}\neq 0$, then $\eta_k=0$ for any $j<k\leq m$.\par
 Case 2. $j\leq m$ and $k>m$. Using Lemma 4.10 (2) we have
 $$x_{k-1}d_k\cdot dx_k^{\eta_k}=\eta_k (-1)^{(|(\e_{k-1})_{od}|+1)\bar d_{k-1}}dx_{k-1}dx_k^{\eta_k-1},
 $$
 in which we have $$(\e_{k-1})_{od}=\begin{cases} \e_{k-1}, &\text{if $k-1>m$}\\
                                                  0, &\text{if $k-1=m$,}\\
                                    \end{cases}$$
 and hence $(-1)^{(|(\e_{k-1})_{od}|+1)\bar d_{k-1}}=1$. It follows that
 $$x_{k-1}d_k\cdot dx_k^{\eta_k}=\eta_k dx_{k-1}dx_k^{\eta_k-1},
 $$
 using which, together with $\overline{x_{k-1}d_k}=\bar d_{k-1}+\bar d_k$, we obtain
 $$
 \begin{aligned}
 x_{k-1}d_k\cdot dx_{\eta}=&x_{k-1}d_k\cdot (dx_{\eta<k}dx_k^{\eta_k} dx_{\eta>k})\\
 =&(-1)^{(\bar d_{k-1}+\bar d_k)|\eta_{od}<k|}dx_{\eta<k}(x_{k-1}d_k\cdot dx_k^{\eta_k})dx_{\eta>k}\\
 =&(-1)^{(\bar d_{k-1}+\bar d_k) |\eta_{od}<k|}\eta_kdx_{\eta+\e_{k-1}-\e_k}.\\
 \end{aligned}
 $$  It follows that
 $$
 \begin{aligned}
 0=&x_{k-1}d_k \cdot \delta (v^+)\\
 =&\delta (x_{k-1}d_k\cdot \sum c_{\tau}^{\eta}x^{(\tau)}dx_{\eta})\\
 &(\text{using $x_{k-1}d_k\cdot x^{(\tau)}=0$})\\
 =&\delta(\sum c_{\tau}^{\eta}(-1)^{(\bar d_{k-1}+\bar d_k)|\tau_{od}|}x^{(\tau)}(x_{k-1}d_k\cdot dx_{\eta}))\\
 =&\delta (\sum c_{\tau}^{\eta}(-1)^{(\bar d_{k-1}+\bar d_k)(|\tau_{od}|+|\eta_{od}<k|)}\eta_kx^{(\tau)}dx_{\eta+\e_{k-1}-\e_k}).\\
 \end{aligned}
 $$
  Assume $j=m$ and $k=m+1$. If $\eta_k\neq 0$,  since $\tau_k=1$ and $\eta_k-1<p-1$, then, using $\eta_{k-1}=\eta_j=0$, we have $x^{(\tau)}dx_{\eta+\e_{k-1}-\e_k}\in B_k$. Then we get $c_{\tau}^{\eta}=0$. Thus, if $c_{\tau}^{\eta}\neq 0$, the $\eta_k=0$.\par

 Assume $j<m$ and $k=m+1$. Since $k-1=m$,  we have $\eta_{k-1}=0$ from Case 1. Thus, if $\eta_k\neq 0$, we have
 $x^{(\tau)}dx_{\eta+\e_{k-1}-\e_k}\in B_j$. Then we get $c_{\tau}^{\eta}=0$. Thus, if $c_{\tau}^{\eta}\neq 0$, then $\eta_k=0$.\par
 Suppose there exists $k>m+1$ such that $\eta_k\neq 0$ for some $\eta$.  Let $k'$ be the minimal such $k$.  Then, for all $\eta$ with $\eta_{k'}\neq 0$, we have $\eta_{k'-1}=0$ and hence
 $x^{(\tau)}dx_{\eta+\e_{k'-1}-\e_{k'}}\in B_j$; for an $\eta$ with $\eta_{k'}=0$, we have $x_{k'-1}d_{k'}\cdot dx_{\eta}=0$. Thus, we obtain, using $\bar d_{k'-1}=\bar d_{k'}=\1$,
 $$0=x_{k'-1}d_{k'}\cdot \delta (v^+)=\delta (\sum_{\eta_{k'}\neq 0}c_{\tau}^{\eta}\eta_{k'}x^{(\tau)}dx_{\eta+\e_{k'-1}+\e_{k'}}),
 $$
  implying that $c_{\tau}^{\eta}=0$. Thus,  if $c_{\tau}^{\eta}\neq 0$,
 then $\eta_k=0$ for all $k>m+1$.\par
 Case 3. $j>m$. By Lemma 4.10 (2), we have
 $$
 \begin{aligned}
 x_jd_k\cdot dx_k^{\eta_k}=&\eta_k (-1)^{(|\e_j|+1)\bar d_j}d_j(x_j)dx_jdx_k^{\eta_k-1}\\
 =&\eta_kdx_jdx_k^{\eta_k-1},\\
 \end{aligned}
 $$
 using which, together with $\overline{x_jd_k}=\0$, we obtain
 $$
 \begin{aligned}
 x_jd_k\cdot dx_{\eta}=&x_jd_k\cdot (dx_{\eta<k} dx_k^{\eta_k} dx_{\eta>k})\\
 =&dx_{\eta<k}(x_jd_k\cdot dx_k^{\eta_k})dx_{\eta>k}\\
 =&\eta_k dx_{\eta<k}(dx_jdx_k^{\eta_k-1})dx_{\eta>k}\\
 =&\eta_k dx_{\eta+\e_j-\e_k}.
 \end{aligned}
 $$
 Then we have
 $$
 \begin{aligned}
 0=&x_jd_k\cdot \delta (v^+)\\
 =&\delta (\sum c_{\tau}^{\eta} x_jd_k\cdot  x^{(\tau)}dx_{\eta})\\
 &(\text{using $\overline{x_jd_k}=\0$})\\
 =&\delta (\sum c_{\tau}^{\eta} x^{(\tau)} (x_jd_k\cdot dx_{\eta}))\\
 =&\delta (\sum c_{\tau}^{\eta} \eta_k x^{(\tau)}dx_{\eta+\e_j-\e_k}).\\
 \end{aligned}
 $$
 If $\eta_k\neq 0$ and $\eta_j<p-2$, then $x^{(\tau)}dx_{\eta+\e_j-\e_k}\in B_j$. If $\eta_k\neq 0$ and $\eta_j=p-2$, since $(\eta+\e_j-\e_k)_j=p-1$ and $(\eta+\e_j-\e_k)_k<p-1$,  picking $k'\leq k$ be  minimal such that $(\eta+\e_j-\e_k)_{k'}<p-1$, then $x^{(\tau)}dx_{\eta+\e_j-\e_k}\in B_{k'}$. Thus, we obtain $c_{\tau}^{\eta} \eta_k=0$; therefore, we have $\eta_k=0$ if $c_{\tau}^{\eta}\neq 0$.\par
  Summarizing, we conclude that $\text{im}\delta$  contains the unique (up to scalar multiple) maximal vector $\delta (v^+)$,  where $v^+=x^{(\tau)}dx_1\cdots dx_k$ if $k\leq m$ and $$v^+=x^{(\tau)}dx_1\cdots dx_mdx_{m+1}^{p-1}\cdots dx_{m+s}^{p-1}dx_{m+s+1}^r,\ \  0\leq r<p-1,$$ if $k>m$ and $k-m=s(p-1)+r$. This completes the proof.
\end{proof}

\begin{theorem}Let $N=m+n(p-1)$. For $0\leq k< N$,  $\delta(\Omega^{red}_k)$ is a simple $\bar W$-module (and $W$-module) of highest $\omega_k$.
\end{theorem}
\begin{proof} By above lemma, $\delta(\Omega^{red}_k)$ contains a unique maximal vector $\delta (v^+)$. Then by Lemma 5.1, it suffices to show that the $\bar W$-module  $\delta(\Omega^{red}_k)$ is generated  by $\delta (v^+)$. Since $\delta$ is a $\bar W$-module homomorphism,  we need only show that $\Omega^{red}_k$ is generated by $v^+$. \par
   Let $0< k< N$. By the proof of Proposition 5.11, the subspace $$\langle x^{(\tau)}dx_{\eta}|\eta\in\bar \Gamma_k\rangle \subseteq \Omega^{red}_k$$ is a simple $W_0$-module, and hence generated by the maximal vector $v^+$.  let $\eta\in \bar\Gamma_k$ and $1\leq i\leq m+n$. Then we have $d_i\cdot dx_{\eta}=0$ by Lemma 4.10 (1), (3). It follows that $$d_i\cdot x^{(a)}dx_{\eta}=d_i(x^{(a)})dx_{\eta}$$ for any $x^{(a)}dx_{\eta}\in \Omega^{red}_k$, implying that $v^+$ generates the $\bar W$-module $\Omega^{red}_k$.\par For $k=0$, we have $\Omega^{red}_0=\Omega_0=A$ and $v^+=x^{(\tau)}$. Then clearly we have  $v^+$ generates the $\bar W$-module $\Omega^{red}_0$.\par
  For each $0\leq k<N$, since  $\delta(\Omega^{red}_k)$ is a restricted simple $\bar W$-module, it is also simple as $W$-module.
  Since $v^+\in \Omega^{red}_k$ has weight $\omega_k$, so does $\delta(v^+)$. This completes the proof.
\end{proof}

\section{Simple modules with typical weights}
In this section, we construct simple $u(\bar W)$-modules with typical weights, and classify all simple $u(\bar W)$-modules.\par

Let $L_0(\l)=L_0(\l)_{\0}\oplus L_{\1}(\l)_{\1}$ be the simple $u(W_0)$-module of highest weight $\l=(\l_1, \dots, \l_{m+n})\in \mathbb F_p^{m+n}$. By Lemma 5.9,  $L_0(\l)$ contains a unique maximal vector of highest weight $\l$.\par
 Recall the induced $u(\bar W)$-module $K(\l)=u(\bar W)\otimes _{u(W^0)}L_0(\l)$. For each $a\in\mathbf N^{m+n}$, let $$d^a=:d_1^{a_1}\cdots d_m^{a_m}d_{m+1}^{a_{m+1}}\cdots d_{m+n}^{a_{m+n}}\in u(\bar W).$$ Then $d^a=0$ unless $a\leq \tau$. Since  $u(\bar W)$ is a free right $u(W^0)$-module having basis $d^a, a\leq \tau$, $K(\l)$ is spanned by elements of the form $d^a\otimes m$, $m\in L_0(\l)$, $a\leq \tau$. \par

\begin{theorem} If $\l$ is typical, then $K(\l)$ is a simple $u(\bar W)$-module ($W$-module).
\end{theorem}
\begin{proof} Let $v=\sum_a d^a\otimes m_a\in K(\l)$ be a maximal vector of weight $\l$.
Then $$x_id_i\cdot v=\l_i v=\sum_a d^a\otimes \l_i m_a=\sum_a d^a\otimes (x_id_i\cdot m_a-a_im_a).$$ Thus we have $x_id_i \cdot m_a=\l(a)_i m_a$ such that $\l(a)_i=\l_i+a_i$, $1\leq i\leq m+n$.\par
Step 1: For $i\leq m$, if $m_a\neq 0$, then $a_i\in\{0,1\}\cup\{pk-1|k\geq 1\}$ and the maximal $a_i$ of the form $pk-1$ is $p^{t_i}-1$. Moreover,  $\l (a)_i=(a_i-1)/2$ if $a_i\neq 0$.\par
By \cite[Lemma 2.3]{hol} or \cite[Proposition 1.1.3 (4)]{sf}, we have
$$(1) \ \ (x^{(s\e_i)}d_j) d_i^t=\sum_{l=0}^s (-1)^l\binom{t}{l} d_i^{t-l} (x^{((s-l)\e_i)}d_j)\ (s, t\in \mathbb Z^+, 1\leq i,j\leq m).
$$
It follows that $$
\begin{aligned}
0=&x^{(2\e_i)}d_i\cdot \sum_a d^a\otimes m_a\\
=&\sum _a(-a_i d^{a-\e_i}\otimes x_id_i\cdot m_a+\binom{a_i}{2} d^{a-\e_i}\otimes m_a)\\
=& \sum_a [\binom{a_i}{2}-a_i\l(a)_i] d^{a-\e_i}\otimes m_a.\\
\end{aligned}
$$
Thus, if $m_a\neq 0$, then either $a_i=0$ or $\l (a)_i=(a_i-1)/2$.\par
Similarly, using $$0=x^{(3\e_i)}d_i\cdot v=\sum _a[-\binom{a_i}{3}+\binom{a_i}{2}\l (a)_i] d^{a-2\e_i}\otimes m_a,$$ we get if $m_a\neq 0$, then either $a_i=0,1$ or $\l (a)_i=(a_i-2)/3$; therefore, if $a_i\neq 0, 1$, we must have $(a_i-1)/2=(a_i-2)/3$ (in $\mathbb F$) and hence $a_i+1=0$, which implies that $a_i=pk-1$ for some $1\leq k\leq p^{t_i-1}$.\par
If $a_i=pk-1$, $1\leq k\leq p^{t_i-1}$, let $k$ be the maximal such that $m_a\neq 0$. Suppose $k<p^{t_i-1}$. By the formula $(1)$ above, we have, for $s\geq 2$,
$$
x^{(s\e_i)}d_i \cdot d^a\otimes m_a=\sum_{l=0}^s (-1)^l\binom{a_i}{l} d^{a-l\e_i}\otimes x^{((s-l)\e_i)}d_i \cdot m_a,
$$
in which we have $x^{((s-l)\e_i)}d_i\cdot m_a= 0$ unless $l=s, s-1$.\par
 Let $s=pk$. Then we have
$$0=x^{(pk\e_i)} d_i\cdot v=\sum_{a}(-1)^{pk}[\binom{a_i}{pk}-\binom{a_i}{pk-1}\l (a)_i]d^{a-(pk-1)\e_i}\otimes m_a,$$
 which implies $\l (a)_i=0$ for $a_i=pk-1$ if $m_a\neq 0$. But we also have $\l (a)_i=(a_i-1)/2$ if $a_i\neq 0$, contrary to the assumption that $p>3$. Thus, if $a_i=pk-1$ for some $k\geq 1$, then the maximal such $k$ should be $p^{t_i-1}$; that is, $a_i=p^{t_i}-1$.  \par
Step 2: Assume $m_a\neq 0$. If $a_i=p^{t_i}-1$ for some $i\leq m$. Then $a=\tau$.\par
For $j\leq m$ and $j\neq i$, using the formula $(1)$ above, we have
$$
0=x^{(2\e_i)}d_j\cdot v=-\sum_a a_i d^{a-\e_i}\otimes x_id_j\cdot m_a+\sum_a \binom{a_i}{2}d^{a-2\e_i+\e_j}\otimes m_a.
$$
Let  $a_i=p^{t_i}-1$. Assume $a_j< p^{t_j}-1$. Then $\binom{a_i}{2}d^{a-2\e_i+\e_j}\neq 0$. If $d^{a-2\e_i+\e_j}=d^{b-\e_i}$, then  $a-2\e_i+\e_j=b-\e_i$, so that $a_i-2=b_i-1$ and hence $b_i=a_i-1=p^{t_i}-2$. Since $p>3$, we get $b_i\notin \{0, 1\}\cup\{pk-1|k\geq 1\}$, a contradiction. Thus we have $m_b=0$. Then the term $\binom{a_i}{2}d^{a-2\e_i+\e_j}\otimes m_a$ in the above expression does not cancel with any other terms, forcing $m_a=0$.  Thus, if $m_a\neq 0$,  then $a_j=p^{t_j}-1$ for all $j\leq m$. \par
Let $i\leq m<j$. Then we have $\overline{x_id_j}=\1$ and hence $[x_id_j, d_i]=-d_j$, which implies that, for any $l\geq 1$,
$$[x_id_j, d_i^l]=[x_id_j, d_i]d_i^{l-1}+\cdots +d_i^{l-1}[x_id_j, d_i]=-ld_jd_i^{l-1},
$$
since $d_jd_i-d_id_j=[d_j, d_i]=0$ in $u(\bar W)$. \par
For any $k\neq i$, we have $[x_id_j,  d_k]=0$, using which and above identity we have, for any $a\leq \tau$,
$$\begin{aligned}
(x_id_j)d^a&=(-1)^{|a_{od}|}d^a (x_id_j)+[x_id_j, d^a]\\
&=(-1)^{|a_{od}|}d^a (x_id_j)+[x_id_j, d^{a<i}d_i^{a_i}d^{a>i}]\\
&=(-1)^{|a_{od}|}d^a (x_id_j)+d^{a<i}[x_id_j, d_i^{a_i}]d^{a>i}\\
&=(-1)^{|a_{od}|}d^a (x_id_j)+d^{a<i}(-a_id_jd_i^{a_i-1})d^{a>i}\\
&=(-1)^{|a_{od}|}d^a (x_id_j)-a_i(-1)^{|a_{od}<j|}d^{a-\e_i+\e_j},\\
\end{aligned}$$
from which we obtain $$(2)\ \ \ \ \
\begin{aligned}
0=&x_id_j\cdot \sum_a d^a\otimes  m_a\\
=&\sum_a (-1)^{|a_{od}|} d^a\otimes x_id_j\cdot m_a-\sum_a a_i(-1)^{|a_{od}<j|}d^{a-\e_i+\e_j}\otimes m_a.\\
\end{aligned}
$$
If $a_i=p^{t_i}-1$ and $a_j=0$, then $d^{a-\e_i+\e_j}\neq 0$. Assume $a-\e_i+\e_j=b$. Then $b_i=a_i-1=p^{t_i}-2\notin \{0, 1\}\cup\{pk-1|k\geq 1\}$, forcing $m_b=0$. It follows that the term $a_i(-1)^{|a_{\1}<j|}d^{a-\e_i+\e_j}\otimes m_a$ does not cancel with any other terms, forcing $m_a=0$. Thus, if $m_a\neq 0$ such that $a_i=p^{t_i}-1$ for some $i\leq m$, then $a=\tau$.\par
Step 3: If $m_a\neq 0$, then $a_i\in \{0,1\}$ for all $1\leq i\leq m+n$.\par
First we show that $m_{\tau}$, if nonzero, is a maximal vector. For $i\leq m<j$, apply the formula (2) above. If $d^{\tau}=d^{b-\e_i+\e_j}$, then $\tau=b-\e_i+\e_j$, and hence $b_i=p^{t_i}$, forcing $m_b=0$, which implies  that $x_id_j\cdot m_{\tau}=0$.\par
For $m<i<j$, since $\overline{x_id_j}=\0$, we have $[x_id_j, d_s]=-\delta_{is}d_j$. In particular, we have
$[x_id_j, d_i^l]=-ld_j$ for $l=0,1$.
It follows that $$
\begin{aligned}(x_id_j) d^a=&d^a(x_i d_j)+[x_id_j, d^a]\\
=&d^a(x_i d_j)+[x_id_j, d^{a<i}d_i^{a_i}d^{a>i}]\\
=&d^a(x_i d_j)+d^{a<i}[x_id_j, d_i^{a_i}]d^{a>i}\\
=&d^a(x_i d_j)+d^{a<i}(-a_id_j)d^{a>i}\\
=&d^a(x_i d_j)-(-1)^{|i<a<j|}a_id^{a-\e_i+\e_j},
\end{aligned}
$$ which implies that
$$
0=x_i d_j\cdot v=\sum_a d^a\otimes x_id_j\cdot m_a-\sum_a (-1)^{|i<a<j|}a_i d^{a-\e_i+\e_j}\otimes m_a.
$$
 If $d^{\tau}=d^{b-\e_i+\e_j}$, then $\tau=b-\e_i+\e_j$; hence $b_i-1=\tau_i=1$, implying that $b_i=2$, and whence $m_b=0$.  This shows that the term $d^{\tau}\otimes x_id_j\cdot m_{\tau}$ does not cancel with any other terms in the expression above, forcing $x_id_j\cdot m_{\tau}=0$.\par
For $i<j\leq m$, using the formula (1) we obtain the identity  $$0=x_id_j\cdot v=\sum_a d^a\otimes x_id_j\cdot m_a-\sum_aa_id^{a-\e_i+\e_j}\otimes m_a,$$ using which  and a similar argument as bove one obtains $x_id_j\cdot m_{\tau}=0$. Thus, $m_{\tau}$ is a maximal vector.\par
 Next we determine the weight of $m_{\tau}$. By Step 1, we have $\l (a)_i=(a_i-1)/2$ if $a_i\neq 0$ and $i\leq m$; therefore,  we obtain that $\l(\tau)_i=-1$ for all $1\leq i\leq m$. \par
Let $i\leq m<j$. Using $[x^{(\e_i+\e_j)}d_j, d_i]=-x_jd_j$,  we have, for $l\geq 0$,
$$
(3)\ \ \
\begin{aligned}
&[x^{(\e_i+\e_j)}d_j,  d_i^l]&=&[x^{(\e_i+\e_j)}d_j, d_i]d_i^{l-1}+\cdots +d_i^{l-1}[x^{(\e_i+\e_j)}d_j, d_i]\\
&                            &=&-(x_jd_j)d_i^{l-1}-\cdots -d_i^{l-1}(x_jd_j)\\
&                            &=&-l d_i^{l-1} (x_jd_j).\\
\end{aligned}
$$
Since $[x^{(\e_i+\e_j)}d_j, d_j]=-x_id_j$, we have
$$(4)\ \ [x^{(\e_i+\e_j)}d_j, d_j^l]=-l(x_i d_j), \ l=0,1.
$$
 Using the formulas (3) and (4), together with $\overline{x^{(\e_i+\e_j)}d_j}=\0$,  we obtain
$$
\begin{aligned}
&[x^{(\e_i+\e_j)}d_j, d^a]&=&d^{a<i}[x^{(\e_i+\e_j)}d_j, d_i^{a_i}]d^{a>i}+d^{a<j}[x^{(\e_i+\e_j)}d_j, d_j^{a_j}]d^{a>j}\\
&                  &=&d^{a<i}(-a_id_i^{a_i-1}(x_jd_j))d^{a>i}+d^{a<j}(-a_j(x_id_j))d^{a>j}\\
&         &=&-a_id^{a<i}d_i^{a_i-1}(x_jd_j)d^{a>i}-a_jd^{a<j}(x_id_j)d^{a>j}\\
&         &=&-a_i(d^{a-\e_i} (x_jd_j) -a_jd^{a-\e_i})-(-1)^{|a>j|}a_j d^{a-\e_j}(x_id_j),\\
\end{aligned}
$$
using which we have
$$
\begin{aligned}
0=&x^{(\e_i+\e_j)}d_j\cdot v\\
=&\sum_a x^{(\e_i+\e_j)}d_j\cdot d^a\otimes m_a\\
=&\sum_a [x^{(\e_i+\e_j)}d_j, d^a]\otimes m_a\\
=&-\sum_a a_i(\l (a)_j-a_j)d^{a-\e_i}\otimes m_a-\sum_a a_j(-1)^{|a>j|}d^{a-\e_j}\otimes x_id_j\cdot m_a.\\
\end{aligned}
$$
If $d^{\tau-\e_i}=d^{b-\e_j}$, then $\tau-\e_i=b-\e_j$; hence $b_j=\tau_j+1=2$, forcing $m_b=0$. Thus, the term
$\tau_i(\l (\tau)_j-\tau_j)d^{\tau-\e_i}\otimes m_\tau$ cancel with no other terms. It follows that $\tau_i(\l(\tau)_j-\tau_j)=0$, so that $\l(\tau)_j=\tau_j=1$. Thus, the maximal vector $m_{\tau}$ has weight $$\omega_0=(-1,\dots, \underset{(m)}{-1}, \underset{(m+1)}{1}, \dots, 1).$$ Since $L_0(\l)$ contains a unique maximal vector of typical weight, we obtain $m_{\tau}=0$.\par
Summarizing, we have $v=\sum_a d^a\otimes m_a$ such that, if $m_a\neq 0$, $a_i\in\{0, 1\}$ for all $i\leq m$. Since $a_i\in\{0, 1\}$ for all $m< i\leq m+n$,  Step 3 is completed.\par
Step 4: If $m_a\neq 0$, then $a\in \{0\}\cup \{\e_k|1\leq k\leq m+n\}$.\par
Assume $a_i=a_j=1$ for some $i<j$.\par
Case 1. $i<j\leq m$. Recall  the identity
$$0=x_id_j\cdot v=\sum_a d^a\otimes x_id_j\cdot m_a-\sum_a a_id^{a-\e_i+\e_j}\otimes m_a.$$ Since $a_i=a_j=1$, $d^{a-\e_i+\e_j}\neq 0$. If $d^{a-\e_i+\e_j}=d^b$, then $b=a-\e_i+\e_j$ and hence $b_j=a_j+1=2$, forcing $m_b=0$. Thus, the term $a_id^{a-\e_i+\e_j}\otimes m_a$ does not cancel with any other terms, implying that $m_a=0$.\par
Case 2. $i\leq m<j$. Since $\overline{x^{(\e_i+\e_j)}d_i}=\1$, by induction on $l\geq 0$ we have
$$(5) \ \ \ [x^{(\e_i+\e_j)}d_i, d_i^l]=-ld_i^{l-1}(x_jd_i).
$$
Since $[x^{(\e_i+\e_j)}d_i, d_j]=x_id_i$, we have
$$(6)\ \ [x^{(\e_i+\e_j)}d_i, d_j^l]=l (x_id_i), \ l=0,1.$$ Using the formulas (5) and (6), together with $\overline{d^{a<i}}=\0$, $\overline{x^{(\e_i+\e_j)}d_i}=\1$, and $$\overline{d^{a<j}}=\overline{|a_{od}<j|}\in \mathbb Z_2,$$  we obtain
$$
\begin{aligned}
&[x^{(\e_i+\e_j)}d_i,d^a]&=&d^{a<i}[x^{(\e_i+\e_j)}d_i, d_i^{a_i}]d^{a>i}+(-1)^{|a_{od}<j|}d^{a<j}[x^{(\e_i+\e_j)}d_i, d_j^{a_j}]d^{a>j}\\
&   &=&d^{a<i}(-a_id_i^{a_i-1}(x_jd_i))d^{a>i}
+(-1)^{|a_{od}<j|}a_jd^{a<j}(x_id_i)d^{a>j}\\
&   &=&-a_id^{a<i}d_i^{a_i-1}(x_jd_i)d^{a>i}+(-1)^{|a_{od}<j|}a_jd^{a-\e_j}(x_id_i).\\
\end{aligned}
$$
Since $\overline{d^{a>i}}=\overline{|a_{od}|}\in\mathbb Z_2$ and $\overline{x_jd_i}=\1$, we have
$$
\begin{aligned}
(x_jd_i)d^{a>i}=&(-1)^{|a_{od}|}d^{a>i}(x_jd_i)+[x_jd_i, d^{a>i}]\\
=&(-1)^{|a_{od}|}d^{a>i}(x_jd_i)+[x_jd_i, d^{i<a<j} d_j^{a_j}d^{a>j}]\\
&(\text{using $\overline{d^{i<a<j}}=\overline{|a_{od}<j|}\in \mathbb Z_2$})\\
=&(-1)^{|a_{od}|}d^{a>i}(x_jd_i)+(-1)^{|a_{od}<j|}d^{i<a<j}[x_jd_i, d_j^{a_j}]d^{a>j}\\
&(\text{using $[x_jd_i, d_j^l]=ld_i$ for $l=0,1$})\\
=&(-1)^{|a_{od}|}d^{a>i}(x_jd_i)+(-1)^{|a_{od}<j|}a_jd^{i<a<j}d_id^{a>j},\\
\end{aligned}
$$
using which we obtain
$$
\begin{aligned}
&[x^{(\e_i+\e_j)}d_i, d^a]=-a_i(-1)^{|a_{od}|}d^{a-\e_i}(x_jd_i)-a_ia_j(-1)^{|a_{od}<j|}d^{a-\e_j}\\
&+(-1)^{|a_{od}<j|}a_jd^{a-\e_j}(x_id_i),\\
\end{aligned}
$$
which implies that
$$
\begin{aligned}
0=&x^{(\e_i+\e_j)}d_i\cdot v\\
=&-\sum_a a_i(-1)^{|a_{od}|}d^{a-\e_i}\otimes x_jd_i\cdot m_a+\sum_a a_j(-1)^{|a_{od}<j|}d^{a-\e_j}\otimes (x_id_i-a_i) \cdot m_a.\\
\end{aligned}
$$
 Since $a_i=a_j=1$, we have $d^{a-\e_j}\neq 0$. If $d^{a-\e_j}=d^{b-\e_i}$, then $a-\e_j=b-\e_i$, so that $b_i=a_i+1=2$, whence $m_b=0$. Thus, the term $a_j(-1)^{|a_{od}<j|}d^{a-\e_j}\otimes (x_id_i-a_i)\cdot m_a$ dos not cancel with any other terms in the above expression, forcing $$(x_id_i-a_i)\cdot m_a=0.$$ Suppose $m_a\neq 0$. Then we obtain $\l(a)_i=a_i=1$. From step 1 we also have $\l (a)_i=(a_i-1)/2=0$, a contradiction.  Thus, we must have $m_a=0$. \par
Case 3. $m<i<j$. Pick $k\leq m$. Since $\overline{x^{(\e_i+\e_j)}d_k}=\0$ and $\overline{x_jd_k}=\1$,  we have
$[x^{(\e_i+\e_j)}d_k, d_i]=x_jd_k$, $[x^{(\e_i+\e_j)}d_k, d_j]=-x_id_k$, and $[x_jd_k, d_j]=d_k$. Then we obtain
$$(7)\ \ \
\begin{aligned}
&[x^{(\e_i+\e_j)}d_k, d_i^l]=l(x_jd_k),\\
&[x^{(\e_i+\e_j)}d_k, d_j^l]=-l(x_id_k),\\
&[x_jd_k, d_j^l]=ld_k, \\
\end{aligned}
$$
for $l=0,1$.\par
Using the formulas (7) we obtain
$$
\begin{aligned}
0=&x^{(\e_i+\e_j)}d_k\cdot \sum_a d^a\otimes m_a\\
=&\sum_a d^{a<i}[x^{(\e_i+\e_j)}d_k, d_i^{a_i}]d^{a>i}\otimes m_a+\sum_a d^{a<j}[x^{(\e_i+\e_j)}d_k, d_j^{a_j}]d^{a>j}\otimes m_a\\
=&\sum_a a_id^{a<i}(x_jd_k)d^{a>i}\otimes m_a-\sum_a a_jd^{a<j}(x_id_k)d^{a>j}\otimes m_a\\
&(\text{using $\overline{d^{a>i}}=\overline{|a>i|}\in \mathbb Z_2$, $\overline{d^{a>j}}=\overline{|a>j|}\in \mathbb Z_2$, and $\overline{x_id_k}=\1\in\mathbb Z_2$})\\
=&\sum_a(-1)^{|a>i|}a_id^{a-\e_i}\otimes x_jd_k\cdot m_a+\sum_a a_id^{a<i}[x_jd_k, d^{a>i}]\otimes m_a\\
&-\sum_a(-1)^{|a>j|}a_jd^{a-\e_j}\otimes x_id_k\cdot m_a.\\
\end{aligned}
$$
Since $[x_jd_k, d_j^l]=ld_k$ for $l=0,1$, we have
$$
\begin{aligned}
&[x_jd_k, d^{a>i}]&=&[x_jd_k, d^{i<a<j}d_j^{a_j}d^{a>j}]\\
&                 &=&(-1)^{|i<a<j|}d^{i<a<j}[x_jd_k, d_j^{a_j}]d^{a>j}\\
&                 &=&(-1)^{|i<a<j|}a_jd^{i<a<j}d_kd^{a>j}\\
&                 &=&(-1)^{|i<a<j|}a_jd_kd^{i<a<j}d^{a>j},\\
\end{aligned}
$$
using which we obtain
$$
\begin{aligned}
0=&x^{(\e_i+\e_j)}d_k\cdot \sum_a d^a\otimes m_a\\
=&\sum_a(-1)^{|a>i|}a_id^{a-\e_i}\otimes x_jd_k\cdot m_a+\sum_a(-1)^{|i<a<j|}a_ia_jd^{a-\e_i-\e_j+\e_k}\otimes m_a\\
&-\sum_a(-1)^{|a>j|}a_jd^{a-\e_j}\otimes x_id_k\cdot m_a.\\
\end{aligned}
$$
 Since $a_i=a_j=1$, by Case 2 we have $a_k=0$, implying that $a_ia_jd^{a-\e_i-\e_j+\e_k}\neq 0$. If $d^{a-\e_i-\e_j+\e_k}=d^{b-\e_i}$, then $a-\e_i-\e_j+\e_k=b-\e_i$; hence $b_k=b_i=1$, implying that $m_b=0$ by Case 2. Similarly,  if $d^{a-\e_i-\e_j+\e_k}=d^{b-\e_j}$, we also have $m_b=0$.
Thus, the term $(-1)^{|i<a<j|}a_ia_jd^{a-\e_i-\e_j+\e_k}\otimes m_a$ does not cancel with any other terms in the above expression, forcing $m_a=0$.\par Summarizing, if $m_a\neq 0$, then $a_s=0$ or $1$, for all $1\leq s\leq m+n$, and $a_s=1$ for at most one $s$.
This completes Step 4.\par
Step 5: {\sl The proof of the theorem.} \par
We now write $v=1\otimes m_0+\sum_{i=1}^{m+n}d_i\otimes m_{\e_i}$. If $m_{\e_i}=0$ for all $1\leq i\leq m+n$, then $m_0$ is a maximal vector. Assume $m_{\e_i}\neq 0$ for some $1\leq i\leq m+n$ and let $l$ be the minimal integer such that $m_{\e_l}\neq 0$. \par
Let $j<i$. Then we have $(8)$
$$
\begin{aligned}
0=&x_j d_i\cdot v\\
=&1\otimes x_jd_i\cdot m_0+\sum _{k\geq l}(x_jd_i)d_k\otimes m_{\e_k}\\
=&1\otimes x_jd_i\cdot m_0+\sum_{k\geq l}(-1)^{\overline{x_jd_i}\bar d_k} d_k\otimes x_jd_i\cdot m_{\e_k}+\sum_{k\geq l}[x_jd_i, d_k]\otimes m_{\e_k}\\
=&1\otimes x_jd_i\cdot m_0+\sum_{k\geq l}(-1)^{\overline{x_jd_i}\bar d_k} d_k\otimes x_jd_i\cdot m_{\e_k}+\begin{cases}
0, &\text{if $j<l$}\\
-(-1)^{\overline{x_jd_i}\bar d_j}d_i\otimes m_{\e_j}, &\text{if $j\geq l$,}
\end{cases}
\end{aligned}
$$
from which we obtain $x_jd_i\cdot m_{\e_l}=0$ whenever $j<i$, so that $m_{\e_l}$ is a maximal vector.\par
Case 1. $l>m$. For $i<l$, since $\overline{x^{(\e_i+\e_l)}d_i}=\1$, we have
$$
\begin{aligned}
0=&x^{(\e_i+\e_l)}d_i\cdot v\\
=&\sum_{k\geq l}(x^{(\e_i+\e_l)}d_i) d_k\otimes m_{\e_k}\\
=&\sum_{k\geq l}[x^{(\e_i+\e_l)}d_i, d_k]\otimes m_{\e_k}\\
=&[x^{(\e_i+\e_l)}d_i, d_l]\otimes m_{\e_l}\\
=&x_id_i\otimes m_{\e_l}\\
=&\l(\e_l)_i \otimes m_{\e_l},\\
\end{aligned}
$$
implying that $\l(\e_l)_i=0$ for all $i<l$.\par
In the formula $(8)$ above, let $j=l$. Then $\overline{x_jd_i}=\0$ and hence we obtain $x_ld_i\cdot m_{\e_i}=m_{\e_l}$ for all $i>l$. \par
Let $j>l$. Then we have
$$
\begin{aligned}
0=& x^{(\e_l+\e_j)}d_j\cdot v\\
=&\sum_{k\geq l} (x^{(\e_l+\e_j)}d_j) d_k\otimes m_{\e_k}\\
=&\sum_{k\geq l}[x^{(\e_l+\e_j)}d_j, d_k]\otimes m_{\e_k}\\
=&[x^{(\e_l+\e_j)}d_j, d_l]\otimes m_{\e_l}+[x^{(\e_l+\e_j)}d_j, d_j]\otimes m_{\e_j}\\
&(\text{using $\overline{x^{(\e_l+\e_j)}d_j}=\bar d_l=\bar d_j=\1$})\\
=&d_l(x^{(\e_l+\e_j)})d_j\otimes m_{\e_l}+d_j(x^{(\e_l+\e_j)})d_j\otimes m_{\e_j}\\
=&-x_jd_j\otimes m_{\e_l}+x_ld_j\otimes m_{\e_j}\\
=&-1\otimes x_jd_j\cdot m_{\e_l}+1\otimes x_ld_j\cdot m_{\e_j}\\
=&-(\l(\e_l)_j-1)\otimes m_{\e_l}.\\
\end{aligned}
$$
Thus, we obtain $\l(\e_l)_j=1$ for all $j>l$.\par
 Since $K(\l)$ is a restricted $\bar W$-module, we have $\l (\e_l)_l\in \mathbb F_p$. Let $\l (\e_l)_l=a$. Then the maximal vector $m_{\e_l}$ has weight $a\e_l+\e_{l+1}+\cdots +\e_{m+n}$, which is atypical, contrary to the fact that  $L_0(\l)$ contains a unique maximal vector of typical weight. \par

Case 2. $l\leq m$. For $i\leq l$, we have
$$
\begin{aligned}
0=&x^{(\e_i+\e_l)}d_i\cdot v\\
=&\sum_{k\geq l}(x^{(\e_i+\e_l)}d_i) d_k\otimes m_{\e_k}\\
=&\sum_{k\geq l}[x^{(\e_i+\e_l)}d_i, d_k]\otimes m_{\e_k}\\
=&[x^{(\e_i+\e_l)}d_i, d_l]\otimes m_{\e_l}\\
=&-x_id_i\otimes m_{\e_l}\\
=&-\l(\e_l)_i\otimes m_{\e_l},\\
\end{aligned}
$$
implying that $\l(\e_l)_i=0$ for all $i\leq l$.\par
For $i>l$, we have
$$
\begin{aligned}
0=&x_ld_i\cdot v\\
=&1\otimes x_ld_i\cdot m_0+\sum_{k\geq l}(x_ld_i) d_k\otimes m_{\e_k}\\
=&1\otimes x_ld_i\cdot m_0+\sum_{k\geq l}(-1)^{\overline{x_ld_i}\bar d_k}d_k\otimes x_ld_i\cdot m_{\e_k}+\sum_{k\geq l}[x_ld_i, d_k]\otimes m_{\e_k}\\
=&1\otimes x_ld_i\cdot m_0+\sum_{k\geq l}(-1)^{\overline{x_ld_i}\bar d_k}d_k\otimes x_ld_i\cdot m_{\e_k}-d_i\otimes m_{\e_l}.\\
\end{aligned}
$$
If $i\leq m$, since $\overline{x_ld_i}=\bar d_i=\0$, we obtain $x_ld_i\cdot m_{\e_i}=m_{\e_l}$. But if $i>m$, since $\overline{x_ld_i}=\bar d_i=\1$, we obtain $x_ld_i\cdot m_{\e_i}=-m_{\e_l}$. Anyway, we have $m_{\e_i}\neq 0$ for all $i>l$. \par
For $l<i\leq m$, using $\l(\e_i)_i=(a_i-1)/2=0$ ($a=\e_i$), we get
$$
\begin{aligned}
x_id_i\cdot m_{\e_l}=&x_id_i\cdot ( x_ld_i\cdot m_{\e_i})\\
=&x_ld_i\cdot (x_id_i\cdot m_{\e_i})+[x_id_i, x_ld_i]\cdot m_{\e_i}\\
=&[x_id_i, x_ld_i]\cdot m_{\e_i}\\
=&-x_ld_i\cdot m_{\e_i}\\
=&-m_{\e_l},\\
\end{aligned}
$$
which gives $\l(\e_l)_i=-1$.\par
For $i>m$,  we have
$$
\begin{aligned}
0=&x^{(\e_l+\e_i)}d_i\cdot v\\
=&x^{(\e_l+\e_i)}d_i\cdot (1\otimes m_0+\sum_{k\geq l} d_k\otimes m_{\e_k})\\
=&\sum_{k\geq l}[x^{(\e_l+\e_i)}d_i, d_k]\otimes m_{\e_k}\\
=&[x^{(\e_l+\e_i)}d_i, d_l]\otimes m_{\e_l}+[x^{(\e_l+\e_i)}d_i, d_i]\otimes m_{\e_i}\\
&(\text{using $\overline{x^{(\e_l+\e_i)}d_i}=\0$})\\
=&-x_id_i\otimes m_{\e_l}-x_ld_i\otimes m_{\e_i}\\
=&-1\otimes x_id_i\cdot m_{\e_l}-1\otimes x_ld_i\cdot m_{\e_i}\\
=&-\l(\e_l)_i \otimes m_{\e_l}+1\otimes m_{\e_l},\\
\end{aligned}
$$
which gives $\l(\e_l)_i=1$. \par
Thus, the maximal vector $m_{\e_l}$ has atypical weight $$-\e_{l+1}+\cdots +\e_m+\e_{m+1}+\cdots +\e_{m+n},$$
contrary to the fact that  $L_0(\l)$ has the unique maximal vector of typical weight $\l$. \par Summarizing from the two cases above, we have that the only maximal vector in $K(\l)$ must be of the form $v=1\otimes m_0$, where  $m_0\in L_0(\l)$ is the unique maximal vector of weight $\l$. Clearly $v$ generates $K(\l)$.  By Lemma 5.1, the $u(\bar W)$-module $K(\l)$ is simple.\par
 Since  $K(\l)$ is  a  restricted simple $\bar W$-submodule, it is also simple as a $W$-module.  This completes the proof.
\end{proof}

\begin{theorem}
(1) There are totally $p^{m+n}$ distinct (up to isomorphism) simple $u(\bar W)$-modules. They are represented by $\{L(\l)|\l\in \mathbb F_p^{m+n}\}$.\par
(2) $L(\l)\cong K(\l)$ if and only if $\l$ is typical. Let $N=m+n(p-1)$.  For $0\leq k <N$, we have $L(\omega_k)\cong \delta (\Omega^{red}_k)$. For $k=N$, $L(\omega _N)$ is isomorphic to the unique simple quotient of $\Omega^{red}_N$, which is the $1$-dimensional trivial $\bar W$-module.\par
\end{theorem}
\begin{proof} (1) is given by Corollary 5.10.\par
(2) If $\l$ is typical, by Theorem 6.1 $K(\l)$ is simple. By the discussion preceding Proposition 5.11, $L(\l)$ is the unique simple quotient of $K(\l)$; hence $K(\l)\cong L(\l)$.\par
Suppose $\l$ is atypical. Then $\l=\omega_k$ for some $0\leq k\leq N$.
 If $0\leq k<N$, by Theorem 5.16 we have
 $$
 L(\omega_k)\cong  \delta(\Omega_k^{red})\cong  \Omega_k^{red}/\text{ker}\delta_k,
 $$
where $\delta_k$ is short for the restriction of $\delta$ to $\Omega_k^{red}$.
By the definition of $\delta$, we see that $dx_c\in \text{ker}\delta_k$ for any $c\in \bar\Gamma_k$; therefore, we have
$\text{ker}\delta_k\neq 0$, implying that $\Omega_k^{red}$ is not simple. Then we have $K(\omega_k)$ is not simple by Proposition 5.11.\par
   If $k=N$, we have by definition that $\omega_N=0\in \mathbb F_p^{m+n}$. \par Set $$\tau'=(1, \dots, \underset{(m)}{1}, \underset{(m+1)}{p-1}, \dots, p-1)\in \mathbf N^{m+n}.$$ Then we see that $\Omega^{red}_N=\langle x^{(a)}dx_{\tau'}|0\leq a\leq \tau\rangle$.
By Proposition 5.11, we have  $\Omega^{red}_N\cong K(\omega_N)$. It is easy to see that  $x^{(\tau)}dx_{\tau'}\in \Omega^{red}_N$ is a maximal vector of weight $\omega_N$. By Lemma 4.10, we have $d_i\cdot dx_c=0$ for all $c\in \bar\Gamma$. Then the vector $x^{(\tau)}dx_{\tau'}$ generates the $u(\bar W)$-module $\Omega^{red}_N$.\par
 Note that, for each $1\leq i\leq m+n$, $x^{(\tau-\e_i)}dx_{\tau'}\in \text{im}\delta_{N-1} \subseteq \Omega^{red}_N$. By the definition of $\delta$, we see that  $x^{(\tau)}dx_{\tau'}\notin \text{im}\delta$. Let $V\subseteq \Omega_N^{red}$ be the maximal submodule containing $\text{im}\delta_{N-1}$. Then $\Omega^{red}_N/V$ is a simple $u(\bar W)$-module and we have $$d_i\cdot \overline{x^{(\tau)}dx_{\tau'}}=0\in \Omega^{red}_N/V,$$ implying that $W_{-1}\cdot \overline{x^{(\tau)}dx_{\tau'}}=0\in \Omega^{red}_N/V$.\par
 By Lemma 4.10, we obtain $x^{(a)}d_i\cdot \overline{x^{(\tau)}dx_{\tau'}}=0$ if $|a|>1$. By Lemma 3.10, $W$ is generated by $W_{-1}\oplus W_1$. It follows that $\mathbb F \overline{x^{(\tau)}dx_{\tau'}}\subseteq \Omega^{red}_N/V$ is a trivial $W$-submodule and hence a trivial $\bar W$-submodule. Then we get $\Omega^{red}_N/V=\mathbb F\overline{x^{(\tau)}dx_{\tau'}}$, implying that $K(\omega_N)$ is not simple.\par
  By the discussion before Proposition 5.11, $V$ is the unique maximal submodule of $\Omega^{red}_N$; therefore, we have $L(\omega_N)\cong \Omega^{red}_N/V$,   which completes the proof.
\end{proof}

\def\refname{
\end{document}